\pdfoutput=1
\RequirePackage{fix-cm}
\documentclass[smallextended,envcountsect,envcountsame]{svjour3}
\journalname{}

\smartqed

\usepackage[T1]{fontenc}
\usepackage[utf8]{inputenc}

\usepackage{etoolbox}
\usepackage{amsfonts,amsmath,amssymb,mathrsfs,mathtools}
\usepackage{graphicx}
\usepackage[subrefformat=parens]{subcaption}
\DeclareCaptionLabelSeparator{svenspace}{\enspace}
\usepackage{placeins}
\usepackage{algorithm}
\usepackage{algorithmic}
\usepackage{array,booktabs,tabularx}
\usepackage{multirow}
\usepackage{cite}
\usepackage[table]{xcolor}
\usepackage{tikz}
\usetikzlibrary{arrows.meta,calc}
\usepackage{xurl}
\usepackage[colorlinks=true,allcolors=linkcolor]{hyperref}
\hypersetup{bookmarksdepth=2}
\makeatletter
\@ifundefined{c@chapter}{\let\cl@chapter\@empty}{}
\renewcommand{\tableofcontents}{%
  \section*{\contentsname}%
  \begingroup
    \small
    \@starttoc{toc}%
  \endgroup
}
\makeatother
\usepackage[nameinlink,capitalise,sort]{cleveref}
\makeatletter
\newcommand{\doi}{\begingroup\urlstyle{rm}\hyper@normalise\doi@}
\newcommand{\doi@}[1]{\href{https://doi.org/#1}{\nolinkurl{https://doi.org/#1}}\endgroup}
\makeatother
\AtEndEnvironment{proof}{\qed}

\newcolumntype{Y}[1]{%
  >{\hsize=#1\hsize\linewidth=\hsize\centering\arraybackslash}X}
\newcolumntype{L}[1]{%
  >{\hsize=#1\hsize\linewidth=\hsize\raggedright\arraybackslash}X}

\Crefname{ALC@unique}{Line}{Lines}
\makeatletter
\@ifundefined{creflastconjunction}
  {}
  {}
\makeatother

\spnewtheorem{assumption}[theorem]{Assumption}{\bfseries}{\itshape}
\spnewtheorem{hypothesis}[theorem]{Hypothesis}{\bfseries}{\itshape}
\numberwithin{equation}{section}

\crefname{section}{Section}{Sections}
\Crefname{section}{Section}{Sections}
\crefname{appendix}{Appendix}{Appendices}
\Crefname{appendix}{Appendix}{Appendices}
\crefname{subsection}{Subsection}{Subsections}
\Crefname{subsection}{Subsection}{Subsections}
\crefname{definition}{Definition}{Definitions}
\Crefname{definition}{Definition}{Definitions}
\crefname{theorem}{Theorem}{Theorems}
\Crefname{theorem}{Theorem}{Theorems}
\crefname{proposition}{Proposition}{Propositions}
\Crefname{proposition}{Proposition}{Propositions}
\crefname{lemma}{Lemma}{Lemmas}
\Crefname{lemma}{Lemma}{Lemmas}
\crefname{corollary}{Corollary}{Corollaries}
\Crefname{corollary}{Corollary}{Corollaries}
\crefname{assumption}{Assumption}{Assumptions}
\Crefname{assumption}{Assumption}{Assumptions}
\crefname{remark}{Remark}{Remarks}
\Crefname{remark}{Remark}{Remarks}

\definecolor{ccInk}{HTML}{203B3B}
\definecolor{ccBlue}{HTML}{2E7198}
\definecolor{ccOrange}{HTML}{DF7E32}
\definecolor{ccPurple}{HTML}{A05F83}
\definecolor{ccMuted}{HTML}{6E7D7F}
\definecolor{ccTeal}{HTML}{5DB5AA}
\definecolor{ccTealDark}{HTML}{2F6F69}
\definecolor{ccGreen}{HTML}{4F8468}
\definecolor{ccRed}{HTML}{C95151}
\definecolor{linkcolor}{rgb}{0.24,0.51,0.84}

\DeclareRobustCommand{\ThreeCSearch}{%
  \texorpdfstring{\mbox{3C-Search}}{3C-Search}}

\newcommand{\R}{\mathbb{R}}
\newcommand{\T}{\mathrm{T}}
\newcommand{\N}{\mathrm{N}}
\newcommand{\II}{\mathrm{I\!I}}

\newcommand{\subjectto}{\mathrm{s.\,t.}}
\newcommand{\St}{\mathrm{St}}
\newcommand{\ip}[2]{\left\langle #1,#2\right\rangle}
\newcommand{\tr}{\mathrm{tr}}
\newcommand{\norm}[1]{\left\lVert #1\right\rVert}
\newcommand{\normF}[1]{\left\lVert #1\right\rVert_{\mathrm{F}}}
\newcommand{\normop}[1]{\left\lVert #1\right\rVert_2}
\DeclareMathOperator{\grad}{grad}
\DeclareMathOperator{\sym}{sym}
\DeclareMathOperator{\myskew}{skew}
\DeclareMathOperator{\diag}{diag}
\DeclareMathOperator{\Diag}{Diag}
\DeclareMathOperator{\dist}{dist}
\DeclareMathOperator{\Id}{Id}

\begin{document}

\title{Curvilinear search via constraint curvature\thanks{This work was supported by the National Key R\&D Program of China (grant 2023YFA1009300). BG was supported by the National Natural Science Foundation of China (grant No.~12288201). PA was supported by the Fonds de la Recherche Scientifique -- FNRS under Grant no T.0001.23.}}
\titlerunning{3C-Search: constraint-curvature curvilinear search}

\author{Xinhui Xiong \and Bin Gao \and P.-A. Absil}
\institute{
Xinhui Xiong \at
Academy of Mathematics and Systems Science, Chinese Academy of Sciences, and
the University of Chinese Academy of Sciences, Beijing, China\\
\email{xiongxinhui@amss.ac.cn}
\and
Bin Gao \at
State Key Laboratory of Mathematical Sciences, Academy of Mathematics and
Systems Science, Chinese Academy of Sciences, Beijing, China\\
\email{gaobin@lsec.cc.ac.cn}
\and
P.-A. Absil \at
ICTEAM Institute, UCLouvain, Louvain-la-Neuve, Belgium\\
\email{pa.absil@uclouvain.be}
}
\date{\today}
\maketitle

\begin{abstract}
Repeated projections or retractions during backtracking often dominate the
per-iteration cost of constrained line-search methods. We propose Constraint-Curvature Curvilinear Search
(3C-Search), a first-order framework that exploits constraint curvature
to construct quadratic search curves in the ambient space. 3C-Search tests
trial points directly along these curves and corrects only the accepted point
with either an infeasibility-reduction step or a metric projection.
Specifically, we derive the quadratic term of search curves from
(i)~second derivatives for regular equality constraints, (ii)~the second
fundamental form for smooth embedded submanifolds, and (iii)~second-order
tangent sets for general closed sets.
Under suitable assumptions, we prove that each backtracking curvilinear
search terminates and every accumulation point is stationary.
Moreover, we specialize 3C-Search to orthogonality
constraints, fixed-rank manifolds, and determinantal varieties.
Numerical experiments show that 3C-Search requires fewer projections
or retractions and outperforms existing line-search methods.
\end{abstract}

\hypersetup{linkcolor=black}
\tableofcontents
\hypersetup{linkcolor=linkcolor}

\section{Introduction}
\label{sec:introduction}

In many optimization problems arising in scientific computing and data analysis,
constraints encode structure such as orthogonality or low
rank~\cite{absilOptimizationAlgorithmsMatrix2008a,boumalIntroductionOptimizationSmooth2023b}.
Preserving this structure during backtracking can be costly, especially when
several trial steps are rejected.  A natural question is how a line search can
exploit constraint curvature without requiring a projection or retraction at
every trial point.  We propose a framework, Constraint-Curvature Curvilinear Search
(\ThreeCSearch{}), to address this question for three constraint classes:
regular equality constraints, smooth embedded submanifolds, and general nonempty closed
sets.

Throughout, $\mathcal E$ and $\mathcal F$ denote finite-dimensional Euclidean
spaces, and $f:\mathcal E\to\R$ is continuously differentiable with a locally
Lipschitz gradient.  We first consider the regular equality-constrained problem
\begin{equation}
  \begin{aligned}
    \min_{x\in\mathcal E}\quad & f(x) \\
    \subjectto\quad & c(x)=0,
  \end{aligned}
  \label{eq:problem}
\end{equation}
where $c:\mathcal E\to\mathcal F$ is twice continuously differentiable with a
locally Lipschitz second derivative, and \emph{regular} refers to the uniform linear independence constraint qualification (LICQ) formulated in \cref{ass:general-licq}.
For example, principal component analysis~\cite{hotelling1933analysis} and
orthogonal Procrustes
problems~\cite{schonemannOrthogonalProcrustes1966,oviedoWeightedProcrustes2024}
can both be written in the form~\eqref{eq:problem} with orthogonality
constraints~\cite{edelman1998geometry}.
For $X\in\R^{n\times p}$ with $p\le n$, these constraints admit
the global equality representation $c(X)=0$ with $c(X):=X^\top X-I_p$.

Many smooth feasible sets, however, do not admit a global regular equality
representation.  We therefore consider optimization over a smooth embedded
submanifold $\mathcal M\subset\mathcal E$ equipped with the induced Riemannian
metric:
\begin{equation}
  \min_{x\in\mathcal M} f(x).
  \label{eq:intro-embedded-problem}
\end{equation}
For $1\le r<\min\{m,n\}$, the set of fixed-rank matrices
$\mathcal M_r:=\{X\in\R^{m\times n}\mid\operatorname{rank}(X)=r\}$
is a smooth embedded submanifold of $\R^{m\times n}$;
see~\cite[Ex.~8.14]{Lee2003} and~\cite[Sec.~7.5]{boumalIntroductionOptimizationSmooth2023b}.
Optimization over $\mathcal M_r$ arises in matrix
completion~\cite{vandereyckenLowRankCompletion2013} and weighted low-rank
approximation~\cite{srebroWeightedLowRank2003,mantonWeightedLowRank2003}.

More generally, a feasible set need not be a smooth manifold, which leads us
to consider optimization over a nonempty closed subset $\mathcal C\subset\mathcal E$:
\begin{equation}
  \min_{x\in\mathcal C} f(x).
  \label{eq:intro-set-problem}
\end{equation}
For example, a rank bound in structured low-rank
approximation~\cite{ishtevaStructuredLowRank2014} gives rise to the
\emph{determinantal variety}~\cite{harrisAlgebraicGeometry1992},
$\mathcal M_{\le r}:=\{X\in\R^{m\times n}\mid\operatorname{rank}(X)\le r\}$,
which is the closure of $\mathcal M_r$ and is nonsmooth at matrices of rank
less than $r$.

\subsection{Related work}
\label{sec:related-work}

We review existing methods for
problems~\eqref{eq:problem}--\eqref{eq:intro-set-problem}, focusing on how
they construct search paths and handle constraints.

\paragraph{Equality-constrained optimization.}
Sequential quadratic programming (SQP) computes a search direction
for~\eqref{eq:problem} by solving a quadratic subproblem with linearized
constraints.  Since a merit-function line search along SQP directions may
suffer from the Maratos effect~\cite[Sec.~15.5]{JNnumerical2006} near a
solution, SQP methods adopt strategies such as backtracking
along a second-order correction arc~\cite{lawrence1996nonlinear}, restoring
feasibility after an SQP step as in feasibly projected SQP
(FP-SQP)~\cite{absilAllRoadsLead2009}, or
incorporating second-order information into the line-search condition along
straight search paths~\cite{berahasModifiedLineSearch2024}.  These second-order
methods are designed to preserve fast local convergence.

Among first-order approaches, landing methods---originally developed for
orthogonality
constraints~\cite{ablinFastAccurateOptimization2022,gaoOptimizationFlowsLanding2022,ablinInfeasibleDeterministicStochastic2024,goyensGeometricDesignTangent2025f}
and later extended to general equality
constraints~\cite{schechtmanOrthogonalDirectionsConstrained2023,varyOptimizationRetractionRandom2024}---operate
directly in the ambient space with infeasible iterates along a \emph{landing
direction}, defined as the sum of an objective-decreasing component tangent to
the constraint level set through the current iterate and an infeasibility-reducing component normal to
that level set.
Recent line-search variants backtrack along this direction using a merit
function~\cite{SiMalickLanding2026,goyensRiemannianLandingMethod}; in a
related spirit, Gratton and
Toint~\cite{grattonSimpleFirstorderAlgorithm2025} adaptively choose between
a tangent step and a normal step.  In these methods, the trial paths are
straight lines in the ambient space, with the tangent component following the
level sets only to first order.

\paragraph{Optimization on embedded submanifolds.}
For problem~\eqref{eq:intro-embedded-problem}, Riemannian gradient
descent (RGD)~\cite{absilOptimizationAlgorithmsMatrix2008a,boumalIntroductionOptimizationSmooth2023b}
and Riemannian conjugate-gradient methods~\cite{Sato2021} generate feasible
search paths on $\mathcal M$ by applying a
retraction~\cite{absilOptimizationAlgorithmsMatrix2008a} along a tangent
search direction at each backtracking trial.
For Riemannian optimization with additional
constraints, the quadratic-optimization-free (QO-free) arc
search~\cite{tangGloballySuperlinearlyConvergent2026} forms a quadratic curve in
the tangent space by adding a second-order correction for additional constraints to
a Newton-type search direction and then applies a retraction along this curve at
each backtracking trial.
Standard retractions include QR and polar
retractions~\cite{absilOptimizationAlgorithmsMatrix2008a,boumalIntroductionOptimizationSmooth2023b}
as well as the Cayley
retraction~\cite{wenFeasibleMethodOptimizationOrthogonality2013} on the
Stiefel manifold, and the metric-projection retraction via a truncated singular value decomposition (SVD) on the fixed-rank manifold~\cite{vandereyckenLowRankCompletion2013}.
With these retractions, each additional backtracking trial can require another matrix factorization. For large-scale problems with orthogonality constraints, the limited parallel scalability of orthonormalization can make it a computational bottleneck~\cite{gaoParallelizableAlgorithmsOptimization2019}.

\paragraph{Optimization on closed sets.}
For problem~\eqref{eq:intro-set-problem}, projection-based line searches
project each ambient trial point onto $\mathcal C$ during backtracking
and evaluate the objective at the projected point.  In projected gradient
descent (PGD), this trial point moves along the negative gradient, and all
accumulation points are Bouligand stationary, as proved
in~\cite{olikierWaldspurgerProjected2025}. 
To incorporate momentum, Lapucci and Scuppa~\cite{lapucciFullyConvergentProjection2026} project along a damped momentum curve at each trial; in particular, a quadratic curve combining the negative gradient and the previous displacement ensures Bouligand stationarity.
On the determinantal variety, the norm of the projected negative
gradient can tend to zero along a sequence converging to a point that is not
Bouligand stationary~\cite{levinStationaryBoundedRank2023}.
For bounded-rank matrices and tensors, specialized line searches combine
tangent-cone directions with rank-reduction
mechanisms~\cite{olikierFirstOrderStratified2023,olikierAbsilRankReduction2023,olikierAbsilEfficient2024,gaoFirstOrderBoundedTensors2025,olikierGallivanAbsilHybrid2026}.

Across the three settings, existing first-order line searches typically fall into two
broad categories: feasible schemes that evaluate a retraction or metric
projection at every trial point, and infeasible schemes that
backtrack along straight search paths in the ambient space.  Next, we place these
search paths within a unified prototype
to motivate ambient search curves that incorporate constraint curvature.

\raggedbottom
\subsection{Curvilinear search and motivation}
\label{sec:curvilinear-motivation}

In unconstrained optimization, curvilinear searches have long been used to
combine descent directions with directions of negative objective curvature along
a quadratic search
curve~\cite{mccormick1977modification,more1979negative,goldfarb1980curvilinear,ferris1996nonmonotone},
and more recently to combine the negative gradient with a heavy-ball momentum
direction~\cite{donnini2026heavyball}.

To see how constraint curvature can enter the search path, we consider
curves starting from the current iterate $x_k$,
\begin{equation}
  \gamma_k(t)
  =\Psi_k\!\left(x_k+t d_k+\frac12t^2s_k\right),
  \label{eq:unified-curvilinear-framework}
\end{equation}
where $d_k$ and $s_k$ are two directions, and $\Psi_k$ is the identity map, a
projection, or a \emph{shifted} retraction.\footnote{For a retraction $R$, the shifted retraction is defined by $\Psi_k(z)=R_{x_k}(z-x_k)$. When no ambiguity arises, we simply refer to it as a retraction.}
Since $\Psi_k$ may itself be nonlinear, $\gamma_k$ can be curved even when
$s_k=0$.  \Cref{tab:unified-curvilinear-framework} summarizes how existing
methods and \ThreeCSearch{} fit into~\eqref{eq:unified-curvilinear-framework}.

\begin{table}[htbp]
  \centering
  \caption{A comparison of search paths. FOSP and SOSP: first- and second-order stationary points; B- and M-stationarity: Bouligand and Mordukhovich stationarity. 
  }
  \label{tab:unified-curvilinear-framework}
  \scriptsize
  \setlength{\tabcolsep}{0.35pt}
  \renewcommand{\arraystretch}{1.38}
  \begin{tabularx}{\textwidth}
  {@{}L{1.372}L{0.765}Y{0.666}Y{1.345}Y{0.945}Y{0.907}@{}}
    \toprule
    \multirow{2}{*}[-2.5pt]{\textbf{Method}} &
    \multirow{2}{*}[-2.5pt]{\textbf{Setting}} &
    \multicolumn{3}{c}{$\gamma_k(t)=\Psi_k(x_k+t d_k+\tfrac12 t^2 s_k)$} &
    \multirow{2}{*}[-2.5pt]{\textbf{Convergence}} \\
    \cmidrule(lr){3-5}
    & & $\boldsymbol{\Psi_k}$ & $\boldsymbol{d_k}$ & $\boldsymbol{s_k}$ & \\
    \midrule
    \multicolumn{6}{l}{\color{ccInk}Linear inner paths ($s_k = 0$)} \\
    \addlinespace[3pt]
    PGD~\cite{olikierWaldspurgerProjected2025} & $\mathcal C$ & Projection & $-\nabla f(x_k)$ & $0$ & B-stationarity \\
    \addlinespace[3pt]
    RGD~\cite{absilOptimizationAlgorithmsMatrix2008a,boumalIntroductionOptimizationSmooth2023b} & $\mathcal M$ & Retraction & $-\grad_{\mathcal M} f(x_k)$ & $0$ & FOSP \\
    \addlinespace[3pt]
    FP-SQP~\cite{absilAllRoadsLead2009} & $c(x)=0$ & Projection & SQP step & $0$ & FOSP \\
    \addlinespace[3pt]
    Landing~\mbox{\cite{goyensRiemannianLandingMethod,SiMalickLanding2026}} & $c(x)=0$ & $\Id$ & Landing dir. & $0$ & FOSP \\
    \addlinespace[5pt]
    \midrule
    \multicolumn{6}{l}{\color{ccInk}Quadratic inner paths ($s_k \neq 0$)} \\
    \addlinespace[3pt]
    Obj.-curvature~\cite{ferris1996nonmonotone} & $\mathcal E$ & $\Id$ & Neg.\ curvature & Newton-type & SOSP \\
    \addlinespace[3pt]
    QO-free arc~\cite{tangGloballySuperlinearlyConvergent2026} & $\mathcal M\,\text{+\,constr.}$ & Retraction & Newton-type & 2nd-order corr. & FOSP \\
    \addlinespace[3pt]
    Momentum PGD~\cite{lapucciFullyConvergentProjection2026} & $\mathcal C$ & Projection & $-\nabla f(x_k)$ & Momentum & B-stationarity \\
    \addlinespace[5pt]
    \midrule
    \multicolumn{6}{l}{\color{ccTealDark}\textbf{This work ($s_k \neq 0$, $\Psi_k=\Id$)}} \\
    \addlinespace[3pt]
    \arrayrulecolor{ccTeal!12}\specialrule{2pt}{0pt}{0pt}\arrayrulecolor{black}
    \rowcolor{ccTeal!12}
     & $c(x)=0$ & $\Id$ & $\ker\mathrm{D}c(x_k)$ & $\mathcal A_c(x_k,d_k)$ & FOSP \\
    \arrayrulecolor{ccTeal!12}\specialrule{3.5pt}{0pt}{0pt}\arrayrulecolor{black}
    \rowcolor{ccTeal!12}
    \textbf{\ThreeCSearch{}} & $\mathcal M$ & $\Id$ & $-\grad_{\mathcal M} f(x_k)$ & $\II_{x_k}(d_k,d_k)$ & FOSP \\
    \arrayrulecolor{ccTeal!12}\specialrule{3.5pt}{0pt}{0pt}\arrayrulecolor{black}
    \rowcolor{ccTeal!12}
    & $\mathcal C$ & $\Id$ & $\mathrm{P}_{\T_{\mathcal C}(x_k)}(-\nabla f(x_k))$ & $\T^2_{\mathcal C}(x_k;d_k)$ & M-stationarity \\
    \arrayrulecolor{ccTeal!12}\specialrule{2pt}{0pt}{0pt}\arrayrulecolor{black}
    \addlinespace[2pt]
    \bottomrule
  \end{tabularx}
\end{table}

When $s_k=0$, the search curve~\eqref{eq:unified-curvilinear-framework} takes two main forms depending on the outer map $\Psi_k$.  Projected gradient
descent~\cite{olikierWaldspurgerProjected2025}, Riemannian gradient and
conjugate-gradient
methods~\cite{absilOptimizationAlgorithmsMatrix2008a,Sato2021}, and feasibly
projected SQP~\cite{absilAllRoadsLead2009} keep a linear inner path and
rely on a nonlinear outer map $\Psi_k$ (a metric projection, a
retraction, or a local projection) to bend the path onto feasible sets.
Landing methods with line
search~\cite{SiMalickLanding2026,goyensRiemannianLandingMethod} instead set
$\Psi_k=\Id$, retaining a straight ambient path.

When $s_k\ne 0$, the quadratic term in the inner path can encode an
approximate Newton step in unconstrained search~\cite{ferris1996nonmonotone},
with $\Psi_k=\Id$ and $d_k$ a negative-curvature direction of $f$.
In constrained settings, $s_k$ can represent a second-order correction for
additional constraints~\cite{tangGloballySuperlinearlyConvergent2026}, or
momentum from the previous step~\cite{lapucciFullyConvergentProjection2026}.
These two methods apply a retraction and a metric projection, respectively,
at every trial point.

In order to remove the cost of $\Psi_k$ during backtracking, we do not
enforce an outer map in \ThreeCSearch{}, i.e., we set $\Psi_k=\Id$.
Moreover, we construct $s_k$ directly from the curvature of feasible
sets, without evaluating projections or
retractions at trial points.  The geometric motivation is straightforward:
for regular equality constraints $c(x)=0$, the straight path $x+td$ with
$d\in\ker\mathrm{D}c(x)$ satisfies $c(x+td)=c(x)+O(t^2)$.
Choosing the acceleration $s$ to match the constraint curvature cancels
the quadratic term, giving $c(x+td+\tfrac12 t^2s)=c(x)+O(t^3)$; see
\cref{fig:motivation-line-vs-curve} for a comparison of linear and
quadratic backtracking on the unit circle.  The central task is therefore
to construct the acceleration $s$ from the geometry of constraints.

\begingroup
\setlength{\intextsep}{8pt plus 2pt minus 2pt}
\begin{figure}[!htbp]
  \centering
  \begin{minipage}[b]{0.521\linewidth}
    \centering
    \includegraphics[width=\linewidth]{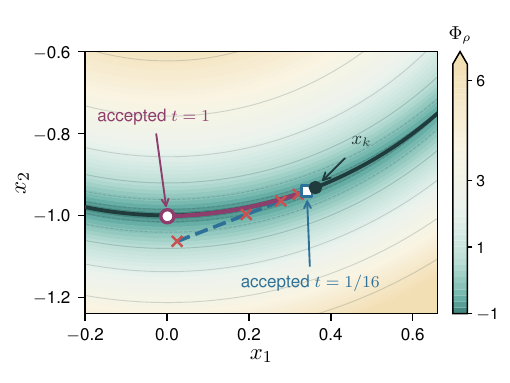}
  \end{minipage}\hfill
  \begin{minipage}[b]{0.469\linewidth}
    \centering
    \includegraphics[width=\linewidth]{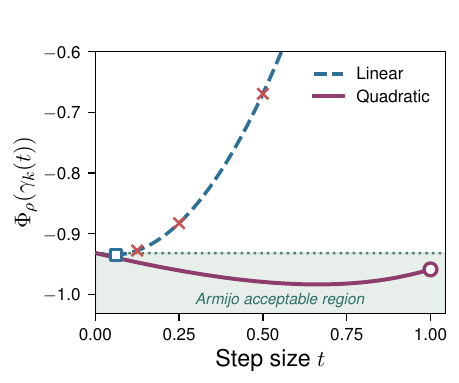}
  \end{minipage}
  \caption{Linear versus quadratic backtracking on $\Phi_\rho(x)=f(x)+10|c(x)|$
  for minimizing $f(x)=x_2$ subject to $c(x)=0$ with $c(x):=x_1^2+x_2^2-1$.  Left: ambient
  trial paths from $x_k$, where crosses mark rejected trials; right: merit
  values along both paths, with the Armijo acceptable region.}
  \label{fig:motivation-line-vs-curve}
\end{figure}
\endgroup

\FloatBarrier
\subsection{Contributions}
We introduce \ThreeCSearch{}, a first-order curvilinear search framework that
uses constraint curvature to reduce the leading feasibility deviation of a
tangent path.
Each iteration of \ThreeCSearch{} comprises two stages: (i)~backtracking along
an ambient quadratic search curve $\gamma_x(t)=x+td+\frac12t^2s$ whose
acceleration $s$ encodes constraint curvature, and (ii)~applying an
infeasibility-reduction map or a metric projection only to the accepted trial
point.  \Cref{fig:second-fundamental-form-geometry} illustrates the
quadratic search curve and one iteration for each of the three constraint
classes. Our main contributions are summarized below.

\begingroup
\setlength{\intextsep}{6pt plus 2pt minus 1pt}
\begin{figure}[H]
\centering
\definecolor{ccIndigo}{HTML}{5146A0}
\def\plotmarks{%
  \draw[ccRed,line width=1.05pt] ($(R)+(-2pt,-2pt)$)--($(R)+(2pt,2pt)$)
                                  ($(R)+(-2pt,2pt)$)--($(R)+(2pt,-2pt)$);
  \fill[ccInk] (X) circle[radius=1.9pt];
  \filldraw[draw=white,line width=.3pt,fill=ccGreen] (Y) circle[radius=2.05pt];
  \filldraw[draw=white,line width=.3pt,fill=ccTealDark]
     ($(N)+(-1.95pt,-1.95pt)$) rectangle ($(N)+(1.95pt,1.95pt)$);}
\def\boundary#1{(\p*(#1)+\b*(#1)^2+\c*(#1)^3)}
\def\trialU#1{((#1)+.5*(#1)^2*\ax)}
\def\trialV#1{(\p*(#1)+.5*(#1)^2*\ay)}
\newcommand{\drawModelPanel}[1]{%
  \resizebox{\linewidth}{!}{%
  \begin{tikzpicture}[
   x=1cm,y=1cm,font=\footnotesize,>=Stealth,
   layer/.style={draw=ccInk,line width=1.0pt},
   level/.style={draw=ccInk,line width=1.15pt,dash pattern=on 3.6pt off 1.9pt},
   tangent/.style={draw=ccBlue,line width=.6pt,dash pattern=on 2.4pt off 2pt},
   direction/.style={draw=ccBlue,line width=1.05pt,-{Stealth[length=1.6mm]}},
   accel/.style={draw=ccIndigo,line width=1.05pt,-{Stealth[length=1.6mm]}},
   trial/.style={draw=ccPurple,line width=1.4pt,-{Stealth[length=1.8mm]}},
   update/.style={draw=ccOrange,line width=1.3pt,-{Stealth[length=1.5mm]},shorten <=1.75pt,shorten >=2.1pt},
   every node/.style={inner sep=.6pt,outer sep=0pt}]
  \useasboundingbox (0.04,-3.30) rectangle (3.62,2.16);
  \def\modelidx{#1}%
  \def\xx{.51}\def\yy{.99}\def\p{.35}\def\b{-.45}\def\c{.20}
  \def\ax{0}\def\ay{-.90}\def\te{1.3918843}\def\ue{2.30}
  \ifnum\modelidx=2
   \def\yy{1.17}\def\b{-.35}\def\c{-.08}\def\te{1.72}\def\ue{1.99}
   \pgfmathsetmacro{\ax}{-2*\b*\p/(1+\p*\p)}
   \pgfmathsetmacro{\ay}{2*\b/(1+\p*\p)}
  \fi
  \ifnum\modelidx=3
   \def\xx{.53}\def\yy{.18}\def\p{0}\def\b{.45}\def\c{.12}
   \def\ax{.3}\def\ay{.9}\def\te{1.70}\def\ue{1.62}
  \fi
  \foreach \row in {0,1}{\begin{scope}[yshift={-\row*2.65cm}]
  \ifnum\modelidx=3
    \ifnum\row=0 \pgftransformyshift{-2mm}\else \pgftransformyshift{-5mm}\fi
  \fi
  \ifnum\modelidx=3
    \path[fill=ccTeal!14] plot[variable=\u,domain=-.44:\ue,samples=52]
      ({\xx+\u},{\yy+\boundary{\u}})
      --({\xx+\ue},1.95)--({\xx-.44},1.95)--cycle;
  \fi
  \ifnum\modelidx=1 \tikzset{surface/.style={level}}\else \tikzset{surface/.style={layer}}\fi
  \draw[surface] plot[variable=\u,domain=-.44:\ue,samples=52]
      ({\xx+\u},{\yy+\boundary{\u}});
  \coordinate (X) at (\xx,\yy);
  \coordinate (S) at ({\xx+\ax},{\yy+\ay});
  \coordinate (End) at ({\xx+\trialU{\te}},{\yy+\trialV{\te}});
  \ifnum\row=0
    \draw[tangent] (X)--({\xx+1.75},{\yy+1.75*\p});
    \tikzset{visibleTrial/.style={trial}}
  \else
    \tikzset{visibleTrial/.style={draw=ccPurple,line width=1.4pt}}
  \fi
  \draw[visibleTrial] plot[variable=\t,domain=0:\te,samples=45]
    ({\xx+\trialU{\t}},{\yy+\trialV{\t}});
  \ifnum\row=0
  \draw[direction] (X)--({\xx+1.13},{\yy+1.13*\p})
       node[above=1.5pt,text=ccBlue] {$d$};
  \draw[accel] (X)--(S);
  \fill[ccInk] (X) circle[radius=1.9pt];
  \node[anchor=south east] at ($(X)+(-.07,.08)$) {$x$};
  \ifnum\modelidx=1
    \node[text=ccIndigo,anchor=north west] at ($(S)+(.04,.09)$) {$s=\mathcal A_c(x,d)$};
    \node[anchor=east] at (3.5,1.96) {$c(z)=c(x)$};
    \node[text=ccPurple,anchor=west] at ($(End)+(.10,.01)$) {$\gamma_x(t)$};
  \fi
  \ifnum\modelidx=2
    \node[text=ccIndigo,anchor=north west] at ($(S)+(-.43,-.065)$) {$s=\II_x(d,d)$};
    \node[anchor=west] at (2.62,.07) {$\mathcal M$};
    \node[text=ccPurple,anchor=west] at ($(End)+(.07,.01)$) {$\gamma_x(t)$};
  \fi
  \ifnum\modelidx=3
    \node[text=ccIndigo,anchor=south west] at ($(S)+(-.74,.075)$) {$s\in\T^2_{\mathcal C}(x;d)$};
    \node at (.48,1.77) {$\mathcal C$};
    \node[text=ccPurple,anchor=west] at ($(End)+(.06,.02)$) {$\gamma_x(t)$};
  \fi
  \else
    \pgfmathsetmacro{\ta}{.8*\te}
    \pgfmathsetmacro{\uY}{\trialU{\ta}}
    \pgfmathsetmacro{\vY}{\trialV{\ta}}
    \coordinate (Y) at ({\xx+\uY},{\yy+\vY});
    \coordinate (R) at (End);
    \ifnum\modelidx=1
      \pgfmathsetmacro{\res}{\vY-\boundary{\uY}+1.25}
      \coordinate (N) at ({\xx+\uY},{\yy+\vY-\res+.28*\res*abs(\res)});
      \draw[layer] plot[variable=\u,domain=-.44:\ue,samples=52]
        ({\xx+\u},{\yy+\boundary{\u}-1.25});
      \draw[update] (Y)--(N);
      \node[anchor=east,text=ccOrange] at ($(Y)!.49!(N)+(-.10,.01)$) {$\mathcal Q$};
      \node[anchor=east] at ($(N)+(-.12,-.025)$) {$x^+$};
      \node[anchor=north] at (1.05,-.26) {$c(z)=0$};
    \else
      \ifnum\modelidx=2 \def\footU{1.337811178}\else \def\footU{1.299181372}\fi
      \coordinate (N) at ({\xx+\footU},{\yy+\boundary{\footU}});
      \draw[update] (Y)--(N);
      \ifnum\modelidx=2
        \node[anchor=north west,text=ccOrange] at ($(Y)+(.11,-.36)$) {$\mathrm P_{\mathcal M}$};
        \node[anchor=north east] at ($(N)+(-.055,-.065)$) {$x^+$};
        \node[anchor=west] at (2.62,.07) {$\mathcal M$};
      \else
        \node[anchor=north west,text=ccOrange] at ($(Y)+(.04,-.07)$) {$\mathrm P_{\mathcal C}$};
        \node[anchor=south east] at ($(N)+(-.055,.06)$) {$x^+$};
        \node at (.48,1.77) {$\mathcal C$};
      \fi
    \fi
    \plotmarks
    \node[anchor=south east] at ($(X)+(-.07,.08)$) {$x$};
  \fi
  \end{scope}}
  \end{tikzpicture}}%
}
\begin{subfigure}[b]{0.325\linewidth}
  \centering
  \drawModelPanel{1}
  \caption{Equality constraints}
  \label{fig:second-fundamental-form-geometry-eq}
\end{subfigure}\hfill
\begin{subfigure}[b]{0.325\linewidth}
  \centering
  \drawModelPanel{2}
  \caption{Embedded submanifolds}
  \label{fig:second-fundamental-form-geometry-subm}
\end{subfigure}\hfill
\begin{subfigure}[b]{0.325\linewidth}
  \centering
  \drawModelPanel{3}
  \caption{Closed sets}
  \label{fig:second-fundamental-form-geometry-set}
\end{subfigure}
\par\vspace{3pt}
\caption{First row: quadratic search curves $\gamma_x(t)=x+td+\tfrac12t^2s$
  constructed from the constraint equations, the
  second fundamental form, and a second-order tangent
  vector.
  Second row: backtracking along the search curves. Red cross: rejected; green
  dot: accepted; an orange arrow maps the accepted trial point to an infeasible
  iterate $x^+$ via the infeasibility-reduction map~$\mathcal Q$ in
  \subref*{fig:second-fundamental-form-geometry-eq}, and to feasible iterates
  $x^+$ via the metric projections $\mathrm P_{\mathcal M}$ and $\mathrm P_{\mathcal C}$
  in~\subref*{fig:second-fundamental-form-geometry-subm} and~\subref*{fig:second-fundamental-form-geometry-set}, respectively.}
  \label{fig:second-fundamental-form-geometry}
\end{figure}
\endgroup
\FloatBarrier

For the regular equality-constrained problem~\eqref{eq:problem},
we choose
\[
  d(x)\in\ker\mathrm{D}c(x),\qquad
  s=\mathcal A_c(x,d(x)),
\]
where $\mathcal A_c(x,d(x))$ solves the curvature equation
$\mathrm{D}c(x)s+\mathrm{D}^2c(x)[d(x),d(x)]\!=\!0$ with a controlled residual.
Backtracking selects a step size along $\gamma_x$
using the exact-penalty merit function $\Phi_\rho(x)=f(x)+\rho\norm{c(x)}$,
after which the accepted trial point is updated once by an
infeasibility-reduction map.
A gradient step or a Gauss--Newton step for minimizing
$\tfrac12\norm{c(x)}^2$ defines such a map.
Under suitable regularity, initialization, and parameter conditions,
we prove that backtracking terminates and $\Phi_\rho$ decreases
monotonically.  If $f$ is bounded below along the iterates, every
accumulation point is stationary.
The best-iterate infeasibility $\min_{1\le k\le K}\norm{c(x_k)}$ is
$O(K^{-3/2})$ for the gradient step and $O(K^{-3})$ for the Gauss--Newton
step, improving upon the results $O(K^{-1})$
in~\cite{goyensRiemannianLandingMethod} and
$O(K^{-1/2})$ in~\cite{grattonSimpleFirstorderAlgorithm2025,SiMalickLanding2026}.

For optimization over a smooth embedded
submanifold~\eqref{eq:intro-embedded-problem}, we pair the negative Riemannian
gradient with the second fundamental form $\II_x$, setting
\[
  d(x)=-\grad_{\mathcal M}f(x),\qquad
  s=\II_x(d(x),d(x)),
\]
so that the quadratic search curve
$\gamma_x(t)=x+td(x)+\frac12t^2\II_x(d(x),d(x))$ satisfies
$\dist(\gamma_x(t),\mathcal M)=O(t^3)$.  Backtracking evaluates $f$ along
$\gamma_x$ until the Armijo condition is satisfied, followed by a
single metric projection onto $\mathcal M$ to preserve feasibility.
Under compactness of the initial sublevel set and a sufficiently small initial
step size, we prove that backtracking terminates, $f$ decreases
monotonically, and every accumulation point is stationary.

For optimization over a nonempty closed set~\eqref{eq:intro-set-problem}, we
select a direction in the Bouligand tangent cone $\T_{\mathcal C}(x)$ and an
acceleration in the second-order tangent set $\T^2_{\mathcal C}(x;d(x))$,
\[
  d(x)\in\mathrm{P}_{\T_{\mathcal C}(x)}(-\nabla f(x)),\qquad
  s\in\T^2_{\mathcal C}(x;d(x)),
\]
to form $\gamma_x(t)=x+td(x)+\frac12t^2s$.  As in the manifold setting, the same
backtracking procedure is employed, followed by a metric
projection onto $\mathcal C$.
With additional uniform bounds on the distance to $\mathcal C$ and
on the acceleration, we prove similar convergence properties in the sense of Mordukhovich
stationarity.

We instantiate \ThreeCSearch{} on structured matrix constraints and
validate it numerically across all three settings.  For regular equality constraints,
we derive quadratic search curves for four representative constraints (see
\cref{tab:beyond-stiefel-II}), and specialize the method to orthogonality
constraints using factorization-free polynomial infeasibility-reduction maps.  
For fixed-rank manifolds $\mathcal M_r$ and determinantal varieties $\mathcal M_{\le r}$, we derive quadratic search curves in terms of low-rank factors, reducing the metric projection to a single small truncated SVD.
Numerical experiments on orthogonal Procrustes, weighted fixed-rank
approximation, and weighted bounded-rank approximation show that \ThreeCSearch{} achieves iteration
counts comparable to those of methods enforcing feasibility at every trial, while substantially reducing
retraction and projection calls, attaining the shortest runtime among all
compared methods.

\subsection{Notation}
\label{sec:notation}

Throughout, $\ip{\cdot}{\cdot}$ and $\norm{\cdot}$ denote the Euclidean inner
product and norm on $\mathcal E$ or $\mathcal F$, and $\norm{\cdot}_{\rm op}$
the induced operator norm.  For matrices, $\ip{A}{B}=\tr(A^\top B)$,
$\normF{\cdot}$, and $\normop{\cdot}$ denote the Frobenius inner product,
Frobenius norm, and spectral norm; $\mathbb S^p$ is the space of real
$p\times p$ symmetric matrices; $\sigma_i(A)$ and $\sigma_{\min}(A)$ denote the
$i$-th largest and smallest positive singular values of $A$ (for $A\ne0$); and
for square $A$, $\sym(A):=(A+A^\top)/2$ and $\myskew(A):=(A-A^\top)/2$.  We
denote by $\mathrm{D}\varphi(x)$, $\mathrm{D}\varphi(x)^*$, and
$\mathrm{D}^2\varphi(x)$ the first Fr{\'e}chet derivative, its adjoint, and the
second derivative of $\varphi$.  For $u,v\in\mathcal E$, $[u,v]$ denotes the
closed line segment joining $u$ and $v$.  For a nonempty set
$S\subset\mathcal E$, $\dist(u,S):=\inf_{v\in S}\norm{u-v}$ and
$\mathrm{P}_S(u):=\arg\min_{v\in S}\norm{u-v}$ denote the distance and
(possibly set-valued) metric projection onto $S$.

\subsection{Organization}

\Cref{sec:general-framework} develops \ThreeCSearch{} for equality
constraints, establishes its convergence and complexity, and provides explicit
constructions for several classes of matrix constraints, including
orthogonality constraints.
\Cref{sec:embedded-extension} extends the method to smooth embedded submanifolds
and specializes it to fixed-rank manifolds.
\Cref{sec:nonsmooth-extension} treats optimization on closed sets, with
determinantal varieties as an application.
Numerical experiments and concluding remarks are presented in
\cref{sec:numerical-experiments,sec:conclusion}, respectively.

\section{Curvilinear search for equality constraints}
\label{sec:general-framework}

We develop \ThreeCSearch{} for the equality-constrained
problem~\eqref{eq:problem}.  At iteration $k$, the method forms the quadratic
search curve $\gamma_k(t):=x_k+t d(x_k)+\tfrac12t^2\mathcal A_c(x_k,d(x_k))$
and generates the next iterate in two stages:
\begin{gather*}
y_k=\gamma_k(t_k),
\\ 
x_{k+1}=\mathcal Q(y_k),
\end{gather*}
where the step size $t_k>0$ is selected by backtracking along $\gamma_k$ using
the exact-penalty merit function (\cref{sec:general-search}).  The descent
direction $d(x_k)$ belongs to $\ker\mathrm{D}c(x_k)$
(\cref{sec:general-setting}), the acceleration $\mathcal A_c$ controls the
second-order variation of $c$ along $\gamma_k$ (\cref{sec:general-curves}), and
$\mathcal Q$ reduces infeasibility after a trial step is accepted
(\cref{sec:general-reduction}).  \Cref{sec:general-convergence} establishes global
convergence and complexity, and \cref{sec:stiefel-geometry} specializes the
method to orthogonality constraints.

\subsection{Problem setting}
\label{sec:general-setting}

Consider the equality-constrained problem~\eqref{eq:problem}, where
$f:\mathcal E\to\R$ is continuously differentiable with a locally Lipschitz
gradient and $c:\mathcal E\to\mathcal F$ is twice continuously differentiable
with a locally Lipschitz second derivative.  To quantify constraint violation,
we define the \emph{infeasibility measure}
\[
  h(x):=\norm{c(x)}
\]
and, for a fixed $\delta>0$, the closed \emph{safe region}
\[
  \mathcal S_\delta:=\{x\in\mathcal E\mid h(x)\le\delta\}.
\]
To ensure well-posedness of the search curve and the infeasibility-reduction
map, we impose uniform regularity of $c$ on $\mathcal S_\delta$.  Recall that
LICQ holds at $x$ if $\mathrm{D}c(x)$ is surjective (equivalently,
$\mathrm{D}c(x)^*$ is injective).

\begin{assumption}[constraint regularity]
\label[assumption]{ass:general-licq}
There exist constants $\sigma_c>0$ and $M_{c,1},M_{c,2},L_{c,2}\ge0$ such
that $c$ satisfies uniform LICQ on $\mathcal S_\delta$,
\begin{equation}
  \inf_{\norm{\lambda}=1}
       \norm{\mathrm{D}c(x)^*\lambda}\ge\sigma_c
  \qquad\text{for all }x\in\mathcal S_\delta,
  \label{eq:general-licq-bounds}
\end{equation}
and the derivative bounds
\begin{equation}
  \begin{gathered}
    \norm{\mathrm{D}c(x)}_{\rm op}\le M_{c,1},
    \qquad
    \norm{\mathrm{D}^2c(x)}_{\rm op}\le M_{c,2},\\
    \norm{\mathrm{D}^2c(x)-\mathrm{D}^2c(y)}_{\rm op}
    \le L_{c,2}\norm{x-y}
  \end{gathered}
  \label{eq:general-constraint-bounds}
\end{equation}
hold for all $x,y\in\mathcal S_\delta$.
\end{assumption}

This assumption holds automatically whenever $\mathcal S_\delta$ is
compact and LICQ holds on it.  For unbounded $\mathcal S_\delta$, these bounds
can be localized to a bounded sublevel set
(see \cref{rem:general-unbounded-localization}).

We next specify the class of descent directions tangent to the level sets of
$c$, adapted from~\cite[Def.~2.1]{varyOptimizationRetractionRandom2024}.

\begin{definition}[relative descent direction]
\label[definition]{ass:general-relative-descent}
A continuous map $d:\mathcal S_\delta\to\mathcal E$ is a \emph{relative
descent direction} on $\mathcal S_\delta$ if there exists a constant
$\mu_d>0$ such that
\begin{equation}
  \mathrm{D}c(x)d(x)=0,
  \qquad
  \mathrm{D}f(x)[d(x)]\le-\mu_d\norm{d(x)}^2
  \label{eq:general-gradient-conditions}
\end{equation}
for all $x\in\mathcal S_\delta$, and, at every feasible point $x$, $d(x)=0$ if and only if $x$ is stationary
for~\eqref{eq:problem}, i.e., $\nabla f(x)\in\operatorname{range}(\mathrm{D}c(x)^*)$.
\end{definition}

A natural choice is the negative projected gradient
\[
  d(x)=-\mathrm{P}_{\ker\mathrm{D}c(x)}\nabla f(x),
\]
which satisfies $\mathrm{D}f(x)[d(x)]=-\norm{d(x)}^2$ ($\mu_d=1$).  Under uniform LICQ, the orthogonal projector $\mathrm{P}_{\ker\mathrm{D}c(x)}=\Id-\mathrm{D}c(x)^*(\mathrm{D}c(x)\mathrm{D}c(x)^*)^{-1}\mathrm{D}c(x)$ varies continuously on $\mathcal S_\delta$, and $d(x)=0$ if and only if $\nabla f(x)\in(\ker\mathrm{D}c(x))^\perp=\operatorname{range}(\mathrm{D}c(x)^*)$; hence $d$ is a relative descent direction.  Explicit constructions of $d$
are given in \cref{tab:beyond-stiefel-II} and
\cref{sec:stiefel-geometry}.

\subsection{Constraint curvature: second derivatives}
\label{sec:general-curves}

For $x\in\mathcal S_\delta$ and $d\in\ker\mathrm{D}c(x)$, the straight path
$x+td$ leaves $c$ unchanged to first order, i.e.,
\[
  c(x+td)-c(x)
  =\frac12t^2\mathrm{D}^2c(x)[d,d]+O(t^3)
  \qquad\text{as }t\to0,
\]
while the second-order term
$\mathrm{D}^2c(x)[d,d]$ need not vanish.  To compensate for it, consider the
quadratic curve $\gamma_x(t)=x+td+\frac12t^2s$ with $s\in\mathcal E$.  Since
$\mathrm{D}c(x)d=0$, a Taylor expansion gives
\[
  c(\gamma_x(t))-c(x)
  =\frac12t^2\bigl(\mathrm{D}c(x)s+\mathrm{D}^2c(x)[d,d]\bigr)+O(t^3)
  \qquad\text{as }t\to0.
\]
Canceling the quadratic term yields the curvature equation
\begin{equation}
  \mathrm{D}c(x)s+\mathrm{D}^2c(x)[d,d]=0.
  \label{eq:general-II}
\end{equation}
Under \cref{ass:general-licq}, the curvature equation~\eqref{eq:general-II}
admits the unique minimum-norm solution
\[
  \mathcal A_c^{\mathrm{exact}}(x,d)
  :=-\mathrm{D}c(x)^*\bigl(\mathrm{D}c(x)\mathrm{D}c(x)^*\bigr)^{-1}
    \mathrm{D}^2c(x)[d,d],
\]
which satisfies
$\norm{\mathcal A_c^{\mathrm{exact}}(x,d)}\le(M_{c,2}/\sigma_c)\norm{d}^2$.
To avoid forming and inverting $\mathrm{D}c(x)\mathrm{D}c(x)^*$, our analysis also allows inexact accelerations whose residual
in~\eqref{eq:general-II} scales with the current infeasibility.  Given an acceleration map $\mathcal A_c$, we define its \emph{curvature defect} by
\begin{equation}
  \mathcal D_{\mathcal A_c}(x,d)
  :=\mathrm{D}c(x)\mathcal A_c(x,d)+\mathrm{D}^2c(x)[d,d].
  \label{eq:general-approx-defect}
\end{equation}

\begin{definition}[curvature acceleration]
\label[definition]{ass:general-approx-curvature}
A map $\mathcal A_c$, defined for $x\in\mathcal S_\delta$ and
$d\in\ker\mathrm{D}c(x)$ with values in $\mathcal E$, is a \emph{curvature
acceleration} on $\mathcal S_\delta$ if there exist constants $M_A,M_D\ge0$
such that
\begin{equation}
  \norm{\mathcal A_c(x,d)}
  \le M_A\norm{d}^2,
  \qquad
  \norm{\mathcal D_{\mathcal A_c}(x,d)}
  \le M_Dh(x)\norm{d}^2
  \label{eq:general-approx-conditions}
\end{equation}
for all $x\in\mathcal S_\delta$ and $d\in\ker\mathrm{D}c(x)$, where
$\mathcal D_{\mathcal A_c}$ is the curvature defect~\eqref{eq:general-approx-defect}.
\end{definition}

In particular, $\mathcal A_c^{\mathrm{exact}}$ is a curvature
acceleration with $M_A=M_{c,2}/\sigma_c$ and $M_D=0$.  Given a relative descent
direction $d$ and a curvature
acceleration $\mathcal A_c$, we define
the quadratic search curve at $x\in\mathcal S_\delta$ by
\[
  \gamma_x(t)
  :=x+t d(x)+\frac12t^2\mathcal A_c(x,d(x)).
\]
Since $d(x)\in\ker\mathrm{D}c(x)$, a Taylor expansion of $c(\gamma_x(t))$
around $t=0$ gives
$c(\gamma_x(t))=c(x)+\tfrac12t^2\mathcal D_{\mathcal A_c}(x,d(x))+O(t^3\norm{d(x)}^3)$;
taking norms and applying the triangle inequality together
with~\eqref{eq:general-approx-conditions} then yields
\[
  h(\gamma_x(t))
  \le h(x)+O\bigl(
    t^2h(x)\norm{d(x)}^2+t^3\norm{d(x)}^3
  \bigr)
  \qquad\text{as }t\to0.
\]
The quadratic curve
$\gamma_x(t)$ introduces a factor of $h(x)$ into the second-order term,
reducing the growth to $O(t^3\norm{d(x)}^3)$ when $h(x)=0$ and yielding faster infeasibility decay in \cref{thm:general-complexity}.

\Cref{tab:beyond-stiefel-II} collects explicit relative descent directions and
curvature accelerations for four representative families of equality
constraints, with details in \cref{app:beyond-stiefel}.  We treat
orthogonality constraints separately in \cref{sec:stiefel-geometry}.

\begin{table}[htbp]
  \centering
  \caption{Relative descent directions and curvature accelerations for equality constraints.}
  \label{tab:beyond-stiefel-II}
  \scriptsize
  \setlength{\tabcolsep}{3pt}
  \renewcommand{\arraystretch}{1.25}
  \renewcommand\tabularxcolumn[1]{m{#1}}
  \begin{tabularx}{\textwidth}{L{0.73}Y{1.14}Y{1.13}}
    \toprule
    \textbf{Constraint} &
    \textbf{Relative descent direction} $\boldsymbol{d}$ &
    \textbf{Curvature acceleration} $\boldsymbol{\mathcal{A}_c}$ \\
    \midrule
    \multicolumn{3}{l}{\color{ccInk}\textbf{Generalized quadratic}~\cite{pengGeneralizedQuadratic2026} {\tiny($X\in\R^{n\times p}$)}} \\
    \addlinespace[2pt]
    $X^\top QX = P$
    & \makebox[\linewidth][c]{$-\bigl(\nabla f(X)X^\top Q-QX\nabla f(X)^\top\bigr)Q^\top X$}
    & $-XP^{-1}(d^\top Qd)$ \\
    \addlinespace[6pt]
    \midrule
    \multicolumn{3}{l}{\color{ccInk}\textbf{Oblique manifold}~\cite{absilOptimizationAlgorithmsMatrix2008a,boumalIntroductionOptimizationSmooth2023b} {\tiny($X=[x_1,\ldots,x_p]\in\R^{n\times p}$)}} \\
    \addlinespace[2pt]
    $\diag(X^\top X) = \mathbf{1}_p$
    & $\displaystyle d_j = -(\nabla f(X))_j + \frac{x_j^\top(\nabla f(X))_j}{\norm{x_j}^2}x_j$
    & $\displaystyle-\frac{\norm{d_j}^2}{\norm{x_j}^2}x_j$ \\
    \addlinespace[6pt]
    \midrule
    \multicolumn{3}{l}{\color{ccInk}\textbf{$\ell_q$-sphere}~\cite{satoRiemannianOptimizationUnit2023} {\tiny($x\in\R^n$, $q\ge 3$)}} \\
    \addlinespace[2pt]
    $\frac{1}{q}\sum_{i=1}^n |x_i|^q = \frac{1}{q}$
    & $\displaystyle-\nabla f(x) + \frac{\nabla c(x)^\top\nabla f(x)}{\norm{\nabla c(x)}^2}\nabla c(x)$
    & $\displaystyle-\frac{q-1}{\norm{\nabla c(x)}^2}\Bigl(\sum_{i=1}^n|x_i|^{q-2}d_i^2\Bigr)\nabla c(x)$ \\
    \addlinespace[6pt]
    \midrule
    \multicolumn{3}{l}{\color{ccInk}\textbf{Special linear group} {\tiny($X\in\R^{n\times n}$)}} \\
    \addlinespace[2pt]
    $\det(X) = 1$
    & $\displaystyle-\nabla f(X) + \frac{\tr(X^{-1}\nabla f(X))}{\normF{X^{-1}}^2}X^{-\top}$
    & $\displaystyle\frac{\tr(X^{-1}dX^{-1}d)}{n}X$ \\
    \bottomrule
  \end{tabularx}
\end{table}

\FloatBarrier

\subsection{Infeasibility reduction}
\label{sec:general-reduction}

While the quadratic search curve suppresses the second-order change in $c$,
it does not ensure a decrease in infeasibility.  We therefore apply an
infeasibility-reduction map $\mathcal Q$ to the accepted trial point to obtain
the next iterate.

\begin{definition}[infeasibility-reduction map]
\label[definition]{ass:general-restoration}
A map $\mathcal Q:\mathcal S_\delta\to\mathcal E$ is an \emph{infeasibility-reduction
map} on $\mathcal S_\delta$ if there exist constants $q\in[0,1)$ and
$\mu\ge0$ such that, for all $z\in\mathcal S_\delta$,
\begin{align}
  h(\mathcal Q(z))
  &\le qh(z),
  \label{eq:general-restoration-contraction}\\
  \norm{\mathcal Q(z)-z}
  &\le\mu h(z).
  \label{eq:general-restoration-displacement}
\end{align}
If, in addition, there exist constants $\nu\ge1$ and $\kappa\ge0$ such that
\begin{equation}
  h(\mathcal Q(z))\le\kappa h(z)^\nu
  \qquad\text{for all }z\in\mathcal S_\delta,
  \label{eq:general-reduction-order}
\end{equation}
then $\mathcal Q$ is called an \emph{order-$\nu$ infeasibility-reduction map}
on $\mathcal S_\delta$.
\end{definition}

Within the curvilinear search framework, an order-$\nu$ infeasibility-reduction
map yields an $O(K^{-3\nu/2})$ bound on $\min_{1\le k\le K}h(x_k)$; see
\cref{thm:general-complexity}.  The gradient and Gauss--Newton steps below
provide infeasibility-reduction maps of orders $1$ and $2$, respectively, while
\cref{sec:stiefel-geometry} constructs explicit maps of arbitrary integer
order $\nu\ge2$ for orthogonality constraints.

\begin{proposition}[gradient step for infeasibility reduction]
\label[proposition]{prop:gradient-restoration}
Suppose \cref{ass:general-licq} holds, and let
$0<\eta\le(M_{c,1}^2+\delta M_{c,2})^{-1}$.  Define the gradient-step map
$\mathcal Q_{\mathrm{GD}}:\mathcal S_\delta\to\mathcal E$ for
$\tfrac12h(z)^2$ by
\[
  \mathcal Q_{\mathrm{GD}}(z)
  :=z-\eta\mathrm{D}c(z)^*c(z).
\]
Then $0<\eta\sigma_c^2\le1$, and hence
$q_{1,\delta}:=\sqrt{1-\eta\sigma_c^2}\in[0,1)$, and for all
$z\in\mathcal S_\delta$,
\[
  h(\mathcal Q_{\mathrm{GD}}(z))\le q_{1,\delta}h(z),
  \qquad
  \norm{\mathcal Q_{\mathrm{GD}}(z)-z}\le\eta M_{c,1}h(z).
\]
Hence $\mathcal Q_{\mathrm{GD}}$ is an order-$1$ infeasibility-reduction
map on $\mathcal S_\delta$ with $q=\kappa=q_{1,\delta}$ and
$\mu=\eta M_{c,1}$.
\end{proposition}

\begin{proof}
Let $\Delta z:=-\eta\mathrm{D}c(z)^*c(z)$.  We verify the displacement
bound~\eqref{eq:general-restoration-displacement} and the contraction
bound~\eqref{eq:general-restoration-contraction}.

By the first-derivative bound~\eqref{eq:general-constraint-bounds},
$\norm{\mathrm{D}c(z)^*}_{\rm op}=\norm{\mathrm{D}c(z)}_{\rm op}\le M_{c,1}$,
which gives
\[
  \norm{\mathcal Q_{\mathrm{GD}}(z)-z}
  =\norm{\Delta z}
  =\eta\norm{\mathrm{D}c(z)^*c(z)}
  \le\eta M_{c,1}h(z),
\]
establishing~\eqref{eq:general-restoration-displacement}.  
Moreover, uniform LICQ~\eqref{eq:general-licq-bounds} together with
$\norm{\mathrm{D}c(z)^*}_{\rm op}\le M_{c,1}$ implies $\sigma_c\le M_{c,1}$,
which yields
$0<\eta\sigma_c^2\le\sigma_c^2(M_{c,1}^2+\delta M_{c,2})^{-1}\le1$, and thus
$q_{1,\delta}=\sqrt{1-\eta\sigma_c^2}\in[0,1)$.

We next establish~\eqref{eq:general-restoration-contraction}.  If $h(z)=0$,
then $\Delta z=0$ and the bound holds trivially; assume henceforth that
$h(z)>0$.  Let $g(w):=\tfrac12h(w)^2$.  For all $w\in\mathcal S_\delta$ and
$v\in\mathcal E$, direct differentiation gives
\begin{equation}
  \label{eq:bound-on-g}
  \begin{aligned}
    \mathrm{D}^2g(w)[v,v]
    &=\norm{\mathrm{D}c(w)v}^2+\ip{c(w)}{\mathrm{D}^2c(w)[v,v]}\\
    &\le(M_{c,1}^2+\delta M_{c,2})\norm{v}^2,
  \end{aligned}
\end{equation}
where we use $\norm{c(w)}\le\delta$ and the
derivative bounds~\eqref{eq:general-constraint-bounds}.
At $z$, we have $\nabla g(z)=\mathrm{D}c(z)^*c(z)=-\eta^{-1}\Delta z$.
Consequently, $\mathrm{D}g(z)[\Delta z]=-\eta^{-1}\norm{\Delta z}^2$, and
uniform LICQ~\eqref{eq:general-licq-bounds} yields
  $\norm{\Delta z}
  =\eta\norm{\mathrm{D}c(z)^*c(z)}
  \ge\eta\sigma_c\norm{c(z)}
  =\eta\sigma_ch(z)$.
Therefore, for any $\bar\theta\in(0,1]$ such that
$[z,z+\bar\theta\Delta z]\subset\mathcal S_\delta$, we obtain
\begin{equation}
  \begin{aligned}
  h(z+\bar\theta\Delta z)^2
  &\le h(z)^2-\frac{2\bar\theta}{\eta}\norm{\Delta z}^2
       +\bar\theta^2(M_{c,1}^2+\delta M_{c,2})\norm{\Delta z}^2\\
  &\le h(z)^2-\frac{\bar\theta}{\eta}\norm{\Delta z}^2
   \le (1-\bar\theta\eta\sigma_c^2)h(z)^2.
  \end{aligned}
  \label{eq:gd-subsegment-bound}
\end{equation}
The first inequality follows from Taylor's theorem for $g$, using
$\mathrm{D}g(z)[\Delta z]=-\eta^{-1}\norm{\Delta z}^2$ and the
bound~\eqref{eq:bound-on-g} on $\mathrm{D}^2g$.  The second uses
$\bar\theta\le1$ and $\eta(M_{c,1}^2+\delta M_{c,2})\le1$, and the last
substitutes $\norm{\Delta z}\ge\eta\sigma_ch(z)$.

It remains to verify that $[z,z+\Delta z]\subset\mathcal S_\delta$.  Since
$\mathrm{D}g(z)[\Delta z]<0$ and $h(z)\le\delta$, we have
$h(z+\theta\Delta z)<\delta$ for sufficiently small $\theta>0$.  If
$[z,z+\Delta z]$ left $\mathcal S_\delta$, continuity would yield a smallest
$\theta_*\in(0,1)$ at which $h(z+\theta_*\Delta z)=\delta$ while
$[z,z+\theta_*\Delta z]\subset\mathcal S_\delta$.
Evaluating~\eqref{eq:gd-subsegment-bound} at $\bar\theta=\theta_*$ then gives
$\delta^2\le(1-\theta_*\eta\sigma_c^2)h(z)^2<\delta^2$, a contradiction.
Hence $[z,z+\Delta z]\subset\mathcal S_\delta$, and
evaluating~\eqref{eq:gd-subsegment-bound} at $\bar\theta=1$ yields
$h(\mathcal Q_{\mathrm{GD}}(z))^2\le(1-\eta\sigma_c^2)h(z)^2$, establishing
\eqref{eq:general-restoration-contraction}.
\end{proof}

\begin{proposition}[Gauss--Newton step for infeasibility reduction]
\label[proposition]{prop:gauss-newton-restoration}
Suppose \cref{ass:general-licq} holds with $M_{c,2}\delta<2\sigma_c^2$, and
set $q_{2,\delta}:=M_{c,2}\delta/(2\sigma_c^2)\allowbreak\in[0,1)$.  Define the
Gauss--Newton map $\mathcal Q_{\mathrm{GN}}:\mathcal S_\delta\to\mathcal E$
for $\tfrac12h(z)^2$ by
\[
  \mathcal Q_{\mathrm{GN}}(z):=z-\mathrm{D}c(z)^\dagger c(z),
\]
where
$\mathrm{D}c(z)^\dagger:=\mathrm{D}c(z)^*\bigl(\mathrm{D}c(z)\mathrm{D}c(z)^*\bigr)^{-1}$
is the Moore--Penrose inverse of $\mathrm{D}c(z)$.  Then, for all
$z\in\mathcal S_\delta$,
\[
  h(\mathcal Q_{\mathrm{GN}}(z))
  \le\frac{M_{c,2}}{2\sigma_c^2}h(z)^2
  \le q_{2,\delta}h(z),
  \qquad
  \norm{\mathcal Q_{\mathrm{GN}}(z)-z}
  \le\sigma_c^{-1}h(z).
\]
Hence $\mathcal Q_{\mathrm{GN}}$ is an order-$2$ infeasibility-reduction
map on $\mathcal S_\delta$ with $q=q_{2,\delta}$,
$\kappa=M_{c,2}/(2\sigma_c^2)$, and $\mu=\sigma_c^{-1}$.
\end{proposition}

\begin{proof}
Let $\Delta z:=-\mathrm{D}c(z)^\dagger c(z)$.  By uniform
LICQ~\eqref{eq:general-licq-bounds},
$\mathrm{D}c(z)\mathrm{D}c(z)^*\succeq\sigma_c^2\Id$, and since
$(\mathrm{D}c(z)^\dagger)^*\mathrm{D}c(z)^\dagger=(\mathrm{D}c(z)\mathrm{D}c(z)^*)^{-1}\preceq\sigma_c^{-2}\Id$,
it follows that $\norm{\mathrm{D}c(z)^\dagger}_{\rm op}\le\sigma_c^{-1}$.  Therefore, the
displacement bound~\eqref{eq:general-restoration-displacement} holds:
\begin{equation}
  \norm{\mathcal Q_{\mathrm{GN}}(z)-z}
  =\norm{\Delta z}
  \le\sigma_c^{-1}h(z).
  \label{eq:gn-displacement-proof}
\end{equation}

We next verify the order-$2$ reduction bound~\eqref{eq:general-reduction-order}
and the contraction bound~\eqref{eq:general-restoration-contraction}.  If
$h(z)=0$, then $\Delta z=0$ and both bounds are trivial; assume henceforth that
$h(z)>0$.  Note that $\mathrm{D}c(z)\Delta z=-c(z)$.  For any
$\bar\theta\in(0,1]$ such that
$[z,z+\bar\theta\Delta z]\subset\mathcal S_\delta$, Taylor's theorem with
integral remainder gives
\[
  c(z+\bar\theta\Delta z)
  =(1-\bar\theta)c(z)
   +\bar\theta^2\int_0^1(1-\tau)\,
     \mathrm{D}^2c(z+\tau\bar\theta\Delta z)[\Delta z,\Delta z]\,\mathrm{d}\tau.
\]
Taking norms then yields
\begin{equation}
  \begin{aligned}
  h(z+\bar\theta\Delta z)
  &\le(1-\bar\theta)h(z)+\frac{M_{c,2}}{2}\bar\theta^2\norm{\Delta z}^2\\
  &\le(1-\bar\theta)h(z)+\frac{M_{c,2}}{2\sigma_c^2}\bar\theta^2h(z)^2
   \le(1-\bar\theta+q_{2,\delta}\bar\theta^2)h(z).
  \end{aligned}
  \label{eq:gn-subsegment-bound}
\end{equation}
The first inequality uses the triangle inequality and the second-derivative
bound~\eqref{eq:general-constraint-bounds}, the second substitutes the
displacement bound~\eqref{eq:gn-displacement-proof}, and the last uses
$h(z)\le\delta$.

Since
$\frac{\mathrm{d}}{\mathrm{d}\theta}h(z+\theta\Delta z)^2\big|_{\theta=0}
=2\ip{c(z)}{\mathrm{D}c(z)\Delta z}=-2h(z)^2<0$ and
$1-\bar\theta+q_{2,\delta}\bar\theta^2<1$ for all $\bar\theta\in(0,1)$ (as
$q_{2,\delta}<1$), the same continuity argument as in the proof of
\cref{prop:gradient-restoration} shows that
$[z,z+\Delta z]\subset\mathcal S_\delta$.  Evaluating
\eqref{eq:gn-subsegment-bound} at $\bar\theta=1$ then gives
\[
  h(\mathcal Q_{\mathrm{GN}}(z))
  \le\frac{M_{c,2}}{2\sigma_c^2}h(z)^2
  \le q_{2,\delta}h(z),
\]
establishing~\eqref{eq:general-reduction-order}
and~\eqref{eq:general-restoration-contraction}.
\end{proof}

Note that the condition $M_{c,2}\delta<2\sigma_c^2$ above can always be
satisfied by shrinking $\delta$, since the constraint regularity constants
remain valid on any smaller safe region.

\subsection{Curvilinear search algorithm}
\label{sec:general-search}

Each iteration of \ThreeCSearch{} first determines a step size by backtracking
along the quadratic search curve and then applies
the infeasibility-reduction map $\mathcal Q$
to the accepted trial point.  Since $\mathcal Q$ reduces the infeasibility $h$
but may increase $f$, we consider the exact-penalty merit function
in backtracking,
\[
  \Phi_\rho(x):=f(x)+\rho h(x),
\]
with penalty parameter $\rho>0$, so that for sufficiently large $\rho$ the
reduction in $\rho h$ under $\mathcal Q$ offsets any increase in $f$; see
\cref{lem:general-restoration-transfer}.

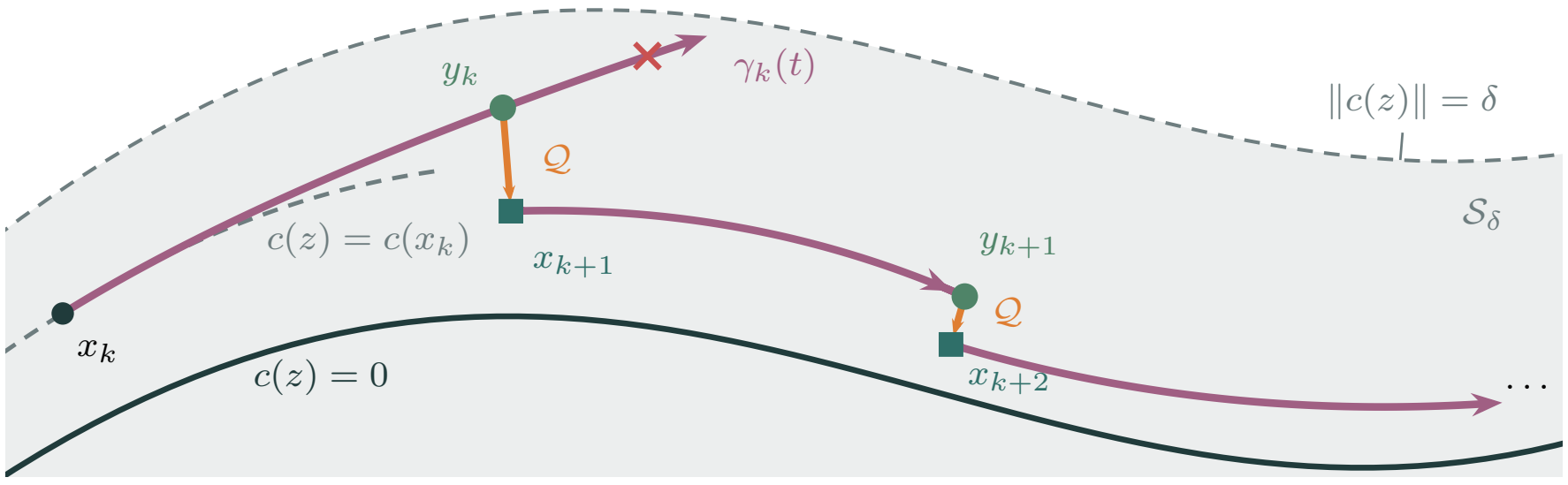
\begin{figure}[b]
\centering
\resizebox{.98\linewidth}{!}{%
\begin{tikzpicture}[
  font=\small,>=Stealth,
  safeboundary/.style={line width=.8pt,color=ccMuted,
    dash pattern=on 3.5pt off 2.5pt},
  targetlevel/.style={line width=1.3pt,color=ccInk},
  currentlevel/.style={line width=.95pt,color=ccMuted,
    dash pattern=on 3.5pt off 2.5pt},
  searchcurve/.style={line width=1.7pt,color=ccPurple,
    -{Stealth[length=2.4mm]}},
  reduction/.style={line width=1.55pt,color=ccOrange,
    -{Stealth[length=1.3mm]}},
  geomlabel/.style={inner sep=1.5pt,outer sep=0pt}]
  \begin{scope}
    \clip (-3.9,-2.45) rectangle (8.3,2.05);
    \path[fill=ccMuted!13]
      plot[variable=\u,domain=-1.1:2.5,samples=110]
      ({5*(.961261696*\u+.275637356*(.35*\u-.45*\u*\u+.2*\u*\u*\u+(.25)))},
       {5*(-.275637356*\u+.961261696*(.35*\u-.45*\u*\u+.2*\u*\u*\u+(.25)))})
      -- plot[variable=\u,domain=2.5:-1.1,samples=110]
      ({5*(.961261696*\u+.275637356*(.35*\u-.45*\u*\u+.2*\u*\u*\u+(-.75)))},
       {5*(-.275637356*\u+.961261696*(.35*\u-.45*\u*\u+.2*\u*\u*\u+(-.75)))}) -- cycle;
    \draw[safeboundary] plot[variable=\u,domain=-1.1:2.5,samples=110]
      ({5*(.961261696*\u+.275637356*(.35*\u-.45*\u*\u+.2*\u*\u*\u+(.25)))},
       {5*(-.275637356*\u+.961261696*(.35*\u-.45*\u*\u+.2*\u*\u*\u+(.25)))});
    \draw[targetlevel] plot[variable=\u,domain=-1.1:2.5,samples=110]
      ({5*(.961261696*\u+.275637356*(.35*\u-.45*\u*\u+.2*\u*\u*\u+(-.25)))},
       {5*(-.275637356*\u+.961261696*(.35*\u-.45*\u*\u+.2*\u*\u*\u+(-.25)))});
    \draw[currentlevel] plot[variable=\u,domain=-.7:-.1,samples=110]
      ({5*(.961261696*\u+.275637356*(.35*\u-.45*\u*\u+.2*\u*\u*\u+(0)))},
       {5*(-.275637356*\u+.961261696*(.35*\u-.45*\u*\u+.2*\u*\u*\u+(0)))});
  \end{scope}
  \node[geomlabel,text=ccMuted,anchor=north east]
    at (-0.2,-0.4) {$c(z)=c(x_k)$};
  \node[geomlabel,text=ccMuted,anchor=south west]
    at (6.4,.30) {$\norm{c(z)}=\delta$};
  \draw[ccMuted,line width=.55pt] (7.05,.25)--(7.032142223,0.035296228);
  \node[geomlabel,text=ccInk,anchor=north]
    at (-1.429293926,-1.476585004) {$c(z)=0$};
  \node[geomlabel,text=ccMuted,anchor=north east]
    at (7.9,-.22) {$\mathcal S_\delta$};

  \coordinate (Base) at (-3.456008238,-1.168667213);
  \coordinate (Accepted) at (-0.005145145,0.445274077);
  \coordinate (Next) at (0.058346316,-0.366113026);
  \coordinate (NextAccepted) at (3.617225467,-1.035417396);
  \coordinate (SecondNext) at (3.509336993,-1.411669217);
  \coordinate (Rejected) at (1.128816005,0.851073276);
  \draw[searchcurve]
    plot[variable=\t,domain=0:0.55,samples=70]
    ({-3.456008238+\t*(6.330583057)+.5*\t*\t*(10.428503533)},
     {-1.168667213+\t*(3.937590399)+.5*\t*\t*(0.088961062)});
  \node[geomlabel,text=ccPurple,anchor=west]
    at (1.753123602,0.770462867) {$\gamma_k(t)$};
  \foreach \point in {Rejected}{
    \draw[ccRed,line width=1.2pt]
      ($(\point)+(-2.8pt,-2.8pt)$)--($(\point)+(2.8pt,2.8pt)$)
      ($(\point)+(-2.8pt,2.8pt)$)--($(\point)+(2.8pt,-2.8pt)$);
  }
  \draw[reduction,shorten <=2pt,shorten >=2pt]
    (Accepted)--(Next)
    node[midway,right=6pt,geomlabel,text=ccOrange] {$\mathcal Q$};
  \draw[searchcurve,shorten <=3pt,shorten >=3pt]
    plot[variable=\t,domain=0:.75,samples=65]
    ({0.058346316+\t*(5.048219904)+.5*\t*\t*(-0.808127208)},
     {-0.366113026+\t*(0.16444711)+.5*\t*\t*(-2.818274497)});
  \draw[reduction,shorten <=2pt,shorten >=2pt]
    (NextAccepted)--(SecondNext)
    node[midway,right=6pt,yshift=2pt,geomlabel,text=ccOrange] {$\mathcal Q$};
  \draw[searchcurve,shorten <=3pt]
    plot[variable=\t,domain=0:.75,samples=55]
    ({3.509336993+\t*(5.46667978)+.5*\t*\t*(0.796591958)},
     {-1.411669217+\t*(-1.65)+.5*\t*\t*(2.778046301)});
  \node[geomlabel,anchor=west] at (7.8,-1.75) {$\cdots$};

  \fill[ccInk] (Base) circle (2.5pt);
  \node[geomlabel,anchor=north west]
    at ($(Base)+(.06,-.16)$) {$x_k$};
  \foreach \point in {Accepted,NextAccepted}{
    \filldraw[draw=ccGreen,fill=ccGreen,line width=.5pt]
      (\point) circle (2.7pt);
  }
  \node[geomlabel,text=ccGreen,anchor=south east]
    at ($(Accepted)+(-.12,.12)$) {$y_k$};
  \node[geomlabel,text=ccGreen,anchor=south west]
    at ($(NextAccepted)+(.06,.25)$) {$y_{k+1}$};
  \foreach \point in {Next,SecondNext}{
    \filldraw[draw=ccTealDark,fill=ccTealDark,line width=.5pt]
      ($(\point)+(-2.5pt,-2.5pt)$) rectangle ($(\point)+(2.5pt,2.5pt)$);
  }
  \node[geomlabel,text=ccTealDark,anchor=north west]
    at ($(Next)+(.12,-.27)$) {$x_{k+1}$};
  \node[geomlabel,text=ccTealDark,anchor=north west]
    at ($(SecondNext)+(.08,-.14)$) {$x_{k+2}$};
  \pgfresetboundingbox
  \path[use as bounding box] (-3.9,-2.45) rectangle (8.3,1.61);
\end{tikzpicture}%
}
\caption{Two iterations of \ThreeCSearch{} for equality constraints.
Red cross: rejected; green dot: accepted; orange arrow: infeasibility reduction.}
\label{fig:search-correction-stages}
\end{figure}

At an iterate $x$ with $h(x)<\delta$, a trial step size $t>0$ is accepted
with parameter $\sigma_{\rm A}\in(0,\mu_d)$ if
\begin{equation}
  h(\gamma_x(t))\le\delta
  \quad\text{and}\quad
  \Phi_\rho(\gamma_x(t))
  \le\Phi_\rho(x)-\sigma_{\rm A}t\norm{d(x)}^2.
  \label{eq:general-armijo}
\end{equation}
The first inequality keeps $\gamma_x(t)$ within the domain $\mathcal S_\delta$
of $\mathcal Q$, while the second enforces an Armijo
sufficient-decrease condition on $\Phi_\rho$.  The complete procedure is
summarized in \cref{alg:general-curvilinear} and illustrated in
\cref{fig:search-correction-stages}.

\raggedbottom
\begin{algorithm}[b]
\caption{\ThreeCSearch{} for equality constraints}
\label{alg:general-curvilinear}
\begin{algorithmic}[1]
\REQUIRE $\delta>0$, $x_0$ with $h(x_0)<\delta$; relative descent direction $d$ with
  constant $\mu_d$, curvature acceleration $\mathcal A_c$, and
  infeasibility-reduction map $\mathcal Q$;
  $\rho>0$, $t_{\rm init}>0$, $\beta\in(0,1)$, $\sigma_{\rm A}\in(0,\mu_d)$; tolerances
  $\varepsilon_d,\varepsilon_h\ge0$;
  $\mathtt{maxit}\in\mathbb N\cup\{\infty\}$.%
\STATE Set $k\gets 0$ and $d_0\gets d(x_0)$.
\WHILE{$k<\mathtt{maxit}$ and
  $(\norm{d_k}>\varepsilon_d$ or $h(x_k)>\varepsilon_h)$}
  \STATE Compute the acceleration $A_k\gets\mathcal A_c(x_k,d_k)$.\label{line:alg1-accel}
  \STATE Form the quadratic search curve
  $\gamma_k(t)=x_k+t d_k+\tfrac12t^2A_k$.
  \STATE Initialize $t_k\gets t_{\rm init}$.
  \WHILE{$h(\gamma_k(t_k))>\delta$ or $\Phi_\rho(\gamma_k(t_k))>\Phi_\rho(x_k)-\sigma_{\rm A}t_k\norm{d_k}^2$}
    \STATE Backtrack: $t_k\gets\beta t_k$.
  \ENDWHILE
  \STATE Set the accepted point $y_k\gets\gamma_k(t_k)$.
  \STATE Apply infeasibility reduction: $x_{k+1}\gets\mathcal Q(y_k)$.
  \STATE Set $k\gets k+1$ and $d_k\gets d(x_k)$.
\ENDWHILE
\ENSURE $x_k$
\end{algorithmic}
\end{algorithm}

\FloatBarrier
\subsection{Convergence and complexity}
\label{sec:general-convergence}

To control objective changes along both the search curve and
the infeasibility-reduction step, we impose the following global smoothness and
bounded-gradient conditions on $f$.

\begin{assumption}[objective regularity]
\label[assumption]{ass:general-objective}
The objective function $f:\mathcal E\to\R$ has an $L_f$-Lipschitz continuous
gradient on $\mathcal E$.
\end{assumption}

\begin{assumption}[bounded gradient]
\label[assumption]{ass:analytical-region}
The objective gradient is uniformly bounded on $\mathcal S_\delta$: there
exists $G_f\ge0$ such that
\[
  \norm{\nabla f(x)}\le G_f
  \qquad\text{for all }x\in\mathcal S_\delta.
\]
\end{assumption}

We first bound the change in $\Phi_\rho$ under the infeasibility-reduction step.

\begin{lemma}
\label[lemma]{lem:general-restoration-transfer}
Suppose \cref{ass:general-objective,ass:analytical-region} hold, and let
$\mathcal Q$ be an infeasibility-reduction map on $\mathcal S_\delta$.  Then,
for all $\rho>0$ and all $z\in\mathcal S_\delta$,
\[
  \Phi_\rho(\mathcal Q(z))-\Phi_\rho(z)
  \le-\tau_{\rho}h(z),
\]
where $\tau_\rho:=\rho(1-q)-M_f\mu$ and $M_f:=G_f+\tfrac12L_f\mu\delta$, with
constants $q,\mu$ as in \cref{ass:general-restoration}.
\end{lemma}
\begin{proof}
Set $\Delta:=\mathcal Q(z)-z$.  By the descent lemma for $f$, the
Cauchy--Schwarz inequality, the gradient bound $\norm{\nabla f(z)}\le G_f$, the
displacement bound~\eqref{eq:general-restoration-displacement}, and
$h(z)\le\delta$, we obtain
\begin{align*}
    f(\mathcal Q(z))-f(z)
  &\le\ip{\nabla f(z)}{\Delta}+\frac{L_f}{2}\norm{\Delta}^2
  \le G_f\norm{\Delta}+\frac{L_f}{2}\norm{\Delta}^2
  \\
  &\le\Bigl(G_f+\frac{L_f}{2}\mu\delta\Bigr)\mu h(z)
  =M_f\mu h(z).
\end{align*}
Combining this with the contraction
bound~\eqref{eq:general-restoration-contraction}, which implies
$h(\mathcal Q(z))-h(z)\le-(1-q)h(z)$, yields
\[
  \Phi_\rho(\mathcal Q(z))-\Phi_\rho(z)
  \le \bigl(M_f\mu-\rho(1-q)\bigr)h(z)
  =-\tau_\rho h(z).
  \tag*{\qed}
\]
\let\qed\relax 
\end{proof}

The next lemma bounds the constraint change along the search curve.

\begin{lemma}
\label[lemma]{prop:general-trial-residual}
Suppose \cref{ass:general-licq} holds, let $d$ be a relative descent direction
and $\mathcal A_c$ be a curvature acceleration on $\mathcal S_\delta$ with the constant $M_D$ as in \cref{ass:general-approx-curvature}, and set
$\gamma_x(t)=x+td(x)+\tfrac12t^2\mathcal A_c(x,d(x))$.
Given $B_d\ge0$ and $\hat t>0$, there exists a constant $C_R\ge0$ such that
\begin{equation}
  h(\gamma_x(t))
  \le h(x)
     +\frac{M_D}{2}t^2h(x)\norm{d(x)}^2
     +C_Rt^3\norm{d(x)}^3
  \label{eq:general-trial-residual-bound}
\end{equation}
for all $x\in\mathcal S_\delta$ with $\norm{d(x)}\le B_d$ and all
$t\in[0,\hat t]$ such that $[x,\gamma_x(t)]\subset\mathcal S_\delta$.
\end{lemma}
\begin{proof}
Write $d:=d(x)$, $A:=\mathcal A_c(x,d)$, and $\Delta x:=td+\tfrac12t^2A$, and
set $C_A:=1+\tfrac12\hat t M_AB_d$.  By the acceleration
bound~\eqref{eq:general-approx-conditions}, we have $\norm{A}\le M_A\norm{d}^2$,
which together with $t\le\hat t$ and $\norm{d}\le B_d$ yields
$\norm{\Delta x}\le t\norm{d}+\tfrac12t^2M_A\norm{d}^2\le tC_A\norm{d}$.

Since $[x,x+\Delta x]\subset\mathcal S_\delta$, Taylor's theorem for $c$ with
the $L_{c,2}$-Lipschitz bound in~\eqref{eq:general-constraint-bounds} gives
\[
  \begin{aligned}
  c(\gamma_x(t))
  &=c(x)+\mathrm{D}c(x)\Delta x
    +\frac12\mathrm{D}^2c(x)[\Delta x,\Delta x]+r_c\\
  &=c(x)+\frac{t^2}{2}\mathcal D_{\mathcal A_c}(x,d)
    +\frac{t^3}{2}\mathrm{D}^2c(x)[d,A]
    +\frac{t^4}{8}\mathrm{D}^2c(x)[A,A]+r_c,
  \end{aligned}
\]
with $\norm{r_c}\le\frac{L_{c,2}}{6}\norm{\Delta x}^3$, where the second
equality uses $\mathrm{D}c(x)d=0$ from~\eqref{eq:general-gradient-conditions}
and the curvature defect~\eqref{eq:general-approx-defect}.  Taking norms yields
\[
  \begin{aligned}
  h(\gamma_x(t))
  &\le h(x)+\frac{t^2}{2}\norm{\mathcal D_{\mathcal A_c}(x,d)}
       +\frac{M_{c,2}}{2}\Bigl(t^3\norm{d}\norm{A}
         +\frac{t^4}{4}\norm{A}^2\Bigr)+\norm{r_c}\\
  &\le h(x)+\frac{M_D}{2}t^2h(x)\norm{d}^2+C_Rt^3\norm{d}^3,
  \end{aligned}
\]
where
$C_R:=\tfrac12M_{c,2}M_A+\tfrac18\hat t M_{c,2}M_A^2B_d+\tfrac{L_{c,2}}{6}C_A^3$.
The first inequality uses the triangle inequality and the second-derivative
bound~\eqref{eq:general-constraint-bounds}; the second uses the defect and
acceleration bounds~\eqref{eq:general-approx-conditions}, the bound on
$\norm{r_c}$, $\norm{\Delta x}\le tC_A\norm{d}$, $t\le\hat t$, and
$\norm{d}\le B_d$.
\end{proof}

The preceding estimates yield finite backtracking and sufficient decrease
of the merit function after infeasibility reduction.

\begin{proposition}
\label[proposition]{prop:general-backtracking}
Suppose \cref{ass:general-licq,ass:general-objective,ass:analytical-region}
hold.
Let $\rho\ge \tfrac{M_f\mu}{1-q}$ and $\bar\delta\in[q\delta,\delta)$,
where $q$ and $\mu$ are as in \cref{ass:general-restoration} and $M_f$ is as in
\cref{lem:general-restoration-transfer}.  Then there exist $t_{\max}>0$ and
$\overline t\in(0,t_{\max}]$ such that, for any initial step size
$t_{\rm init}\in(0,t_{\max}]$ and any $x$ with $h(x)\le\bar\delta$, backtracking in
\cref{alg:general-curvilinear} terminates with an accepted step size
$t\ge\min\{t_{\rm init},\beta\overline t\}$ satisfying
$[x,\gamma_x(t)]\subset\mathcal S_\delta$.  Moreover, the update
$x^+:=\mathcal Q(\gamma_x(t))$ satisfies \mbox{$h(x^+)\le q\delta\le\bar\delta$}~and
\begin{equation}
  \Phi_\rho(x^+)
  \le\Phi_\rho(x)
  -\sigma_{\rm A}t\norm{d(x)}^2
  -\tau_\rho h(\gamma_x(t)),
  \label{eq:general-strengthened-descent}
\end{equation}
where $\tau_\rho=\rho(1-q)-M_f\mu\ge0$.
\end{proposition}
\begin{proof}
We first construct $t_{\max}>0$ such that $[x,\gamma_x(t)]\subset\mathcal S_\delta$
for every $x$ with $h(x)\le\bar\delta$ and every $t\in(0,t_{\max}]$.
For all $x\in\mathcal S_\delta$, relative
descent~\eqref{eq:general-gradient-conditions}, the Cauchy--Schwarz inequality,
and the gradient bound $\norm{\nabla f(x)}\le G_f$ give
$\mu_d\norm{d(x)}^2\le-\ip{\nabla f(x)}{d(x)}\le G_f\norm{d(x)}$, and hence
$\norm{d(x)}\le B_d:=G_f/\mu_d$.  Set $C_A:=1+\tfrac12M_AB_d$, and choose
$t_{\max}\in(0,1]$ such that
$M_{c,1}C_AB_dt_{\max}\le(\delta-\bar\delta)/2$.  Given $x$ with
$h(x)\le\bar\delta$ and $t\in(0,t_{\max}]$, write $d=d(x)$,
$A=\mathcal A_c(x,d)$, and $\Delta x=td+\tfrac12t^2A$.  By the acceleration
bound~\eqref{eq:general-approx-conditions},
$\norm{\Delta x}\le tC_A\norm{d}\le C_AB_dt_{\max}$.
Therefore, for any $\bar\theta\in(0,1]$ such that
$[x,x+\bar\theta\Delta x]\subset\mathcal S_\delta$, integrating $\mathrm{D}c$
along $[x,x+\bar\theta\Delta x]$ and applying the first-derivative
bound~\eqref{eq:general-constraint-bounds} yields
\[
  h(x+\bar\theta\Delta x)
  \le h(x)+\bar\theta M_{c,1}\norm{\Delta x}
  \le\bar\delta+M_{c,1}C_AB_dt_{\max}
  \le\frac{\bar\delta+\delta}{2}
  <\delta.
\]
Since $h(x)\le\bar\delta<\delta$, if $[x,\gamma_x(t)]$ were not contained in
$\mathcal S_\delta$, continuity of $h$ would yield a smallest
$\theta_*\in(0,1)$ with $h(x+\theta_*\Delta x)=\delta$ and
$[x,x+\theta_*\Delta x]\subset\mathcal S_\delta$, contradicting this strict
inequality; hence $[x,\gamma_x(t)]\subset\mathcal S_\delta$.

We next establish finite backtracking and a uniform lower bound on the accepted
step size.  For any $t\in(0,t_{\max}]$, the descent lemma for $f$, together
with the relative descent condition~\eqref{eq:general-gradient-conditions},
the gradient bound $\norm{\nabla f(x)}\le G_f$, the acceleration
bound~\eqref{eq:general-approx-conditions}, and $\norm{\Delta x}\le tC_A\norm{d}$, gives
\[
  \begin{aligned}
  f(\gamma_x(t))-f(x)
  &\le t\ip{\nabla f(x)}{d}+\frac{t^2}{2}\ip{\nabla f(x)}{A}
       +\frac{L_f}{2}\norm{\Delta x}^2\\
  &\le -t\mu_d\norm{d}^2+t^2C_f\norm{d}^2,
  \end{aligned}
\]
where $C_f:=\tfrac12G_fM_A+\tfrac{L_f}{2}C_A^2$.  Let $C_R\ge0$ be the
constant from \cref{prop:general-trial-residual} for
$(B_d,\hat t)=(B_d,t_{\max})$.  Since $[x,\gamma_x(t)]\subset\mathcal S_\delta$,
adding $\rho$ times~\eqref{eq:general-trial-residual-bound} yields
\[
  \Phi_\rho(\gamma_x(t))-\Phi_\rho(x)
  \le -t(\mu_d-tC_\Phi)\norm{d}^2,
\]
where $C_\Phi:=C_f+\rho\bigl(\tfrac{M_D}{2}\bar\delta+t_{\max}C_RB_d\bigr)$.
Choose $\overline t\in(0,t_{\max}]$ such that
$C_\Phi\overline t\le\mu_d-\sigma_{\rm A}$.  For every $t\in(0,\overline t]$,
we have $\gamma_x(t)\in\mathcal S_\delta$ and
$\mu_d-tC_\Phi\ge\sigma_{\rm A}$, and thus both conditions in~\eqref{eq:general-armijo}
hold.  Backtracking from
$t_{\rm init}\in(0,t_{\max}]$ therefore terminates with an accepted step size
$t\ge\min\{t_{\rm init},\beta\overline t\}$, and $[x,\gamma_x(t)]\subset\mathcal S_\delta$
since $t\le t_{\rm init}\le t_{\max}$.

Finally, let $z:=\gamma_x(t)$ be the accepted trial point and
$x^+=\mathcal Q(z)$.  The Armijo condition~\eqref{eq:general-armijo} gives
$z\in\mathcal S_\delta$ and
$\Phi_\rho(z)\le\Phi_\rho(x)-\sigma_{\rm A}t\norm{d(x)}^2$, while
\cref{lem:general-restoration-transfer} gives
$\Phi_\rho(x^+)-\Phi_\rho(z)\le-\tau_\rho h(z)$.  Adding these two
inequalities yields~\eqref{eq:general-strengthened-descent}, and the
contraction bound~\eqref{eq:general-restoration-contraction} gives
$h(x^+)\le qh(z)\le q\delta\le\bar\delta$.
\end{proof}

These estimates lead to the following convergence result.

\begin{theorem}[global convergence and complexity]
\label[theorem]{thm:general-globalization}
\label[theorem]{thm:general-complexity}
Suppose the assumptions of \cref{prop:general-backtracking} hold, with the
corresponding threshold $t_{\max}>0$.  Let
$(x_k)_{k\ge0}$ be generated by \cref{alg:general-curvilinear} with
$h(x_0)\le\bar\delta$ and initial step size $t_{\rm init}\in(0,t_{\max}]$.
If $f$ is bounded below along $(x_k)_{k\ge0}$, then
\[
  \lim_{k\to\infty}\norm{d(x_k)}=0,
  \qquad
  \lim_{k\to\infty}h(x_k)=0,
\]
and every accumulation point of $(x_k)_{k\ge0}$ is a stationary point
of~\eqref{eq:problem}.
Moreover, there exists a constant $C_{\rm d}\ge0$ such that
\begin{equation}
  \frac1K\sum_{k=0}^{K-1}\norm{d(x_k)}^2
  \le\frac{C_{\rm d}}K
  \qquad\text{for all }K\ge1.
  \label{eq:general-stationarity-complexity}
\end{equation}
If, in addition, $\mathcal Q$ is an order-$\nu$ infeasibility-reduction map on
$\mathcal S_\delta$ for some $\nu\ge1$, then there exists a constant
$C_{\rm h}\ge0$ such that
\begin{equation}
  \frac1K\sum_{k=1}^{K}h(x_k)^{2/(3\nu)}
  \le\frac{C_{\rm h}}K
  \qquad\text{for all }K\ge1.
  \label{eq:general-corrected-feasibility-complexity}
\end{equation}
\end{theorem}

\begin{proof}
Let $\overline t\in(0,t_{\max}]$ be the threshold from
\cref{prop:general-backtracking} corresponding to $\bar\delta$, set
$\underline t:=\min\{t_{\rm init},\beta\overline t\}>0$, and let
$f_*:=\inf_{k\ge0}f(x_k)>-\infty$.
Since $h(x_0)\le\bar\delta$ and $t_{\rm init}\in(0,t_{\max}]$,
the proposition applies inductively for all $k\ge0$:
backtracking terminates with $t_k\ge\underline t$,
$[x_k,y_k]\subset\mathcal S_\delta$, $h(x_{k+1})\le q\delta\le\bar\delta$,
and~\eqref{eq:general-strengthened-descent} holds (in particular,
$\Phi_\rho(x_{k+1})\le\Phi_\rho(x_k)$).
Set $\Delta_\Phi:=\Phi_\rho(x_0)-f_*\ge0$ and $a:=\sigma_{\rm A}\underline t>0$.
Telescoping~\eqref{eq:general-strengthened-descent} over $k=0,\ldots,K-1$ and
using $\tau_\rho\ge0$ and $\Phi_\rho(x_K)\ge f(x_K)\ge f_*$ gives
\begin{equation}
  a\sum_{k=0}^{K-1}\norm{d(x_k)}^2
  \le\Phi_\rho(x_0)-\Phi_\rho(x_K)
  \le\Delta_\Phi.
  \label{eq:general-finite-sums}
\end{equation}
Letting $K\to\infty$ yields $\sum_{k=0}^\infty\norm{d(x_k)}^2<\infty$, and
hence $d(x_k)\to0$.  Dividing~\eqref{eq:general-finite-sums} by $aK$
establishes~\eqref{eq:general-stationarity-complexity} with
$C_{\rm d}:=\Delta_\Phi/a$.

We next show that $h(x_k)\to0$ and that every accumulation point is stationary.
For all $x\in\mathcal S_\delta$, relative
descent~\eqref{eq:general-gradient-conditions}, the Cauchy--Schwarz inequality,
and the gradient bound $\norm{\nabla f(x)}\le G_f$ give
$\mu_d\norm{d(x)}^2\le-\ip{\nabla f(x)}{d(x)}\le G_f\norm{d(x)}$, and hence
$\norm{d(x)}\le B_d=G_f/\mu_d$.  Let $C_R$ be the constant from
\cref{prop:general-trial-residual} for $(B_d,\hat t)=(B_d,t_{\max})$.  For
every $k\ge0$, since $\norm{d(x_k)}\le B_d$, $t_k\le t_{\rm init}\le t_{\max}$, and
$[x_k,y_k]\subset\mathcal S_\delta$, bound~\eqref{eq:general-trial-residual-bound}
yields
\[
  h(y_k)=h(\gamma_k(t_k))
  \le\left(1+\frac{M_D}{2}t_{\max}^2\norm{d(x_k)}^2\right)h(x_k)
     +C_Rt_{\max}^3\norm{d(x_k)}^3.
\]
Raising both sides to the power $2/3$ and using subadditivity
$(u+v)^{2/3}\le u^{2/3}+v^{2/3}$ ($u,v\ge0$), concavity
$(1+u)^{2/3}\le1+\tfrac23u$, and $h(x_k)\le\bar\delta$ gives
\begin{equation}
  h(y_k)^{2/3}
  \le h(x_k)^{2/3}+C\norm{d(x_k)}^2,
  \label{eq:bound-on-hy}
\end{equation}
where $C:=t_{\max}^2\bigl(\tfrac{M_D}{3}\bar\delta^{2/3}+C_R^{2/3}\bigr)$.
Summing~\eqref{eq:bound-on-hy} over $k=0,\ldots,K-1$ and applying the
contraction bound~\eqref{eq:general-restoration-contraction}
($h(x_k)\le qh(y_{k-1})$ for $k=1,\ldots,K-1$) together
with~\eqref{eq:general-finite-sums} gives
\[
  \sum_{k=0}^{K-1}h(y_k)^{2/3}
  \le h(x_0)^{2/3}+q^{2/3}\sum_{k=0}^{K-1}h(y_k)^{2/3}+CC_{\rm d},
\]
and hence
\begin{equation}
  \sum_{k=0}^{K-1}h(y_k)^{2/3}
  \le\frac{h(x_0)^{2/3}+CC_{\rm d}}{1-q^{2/3}}
  \qquad\text{for all }K\ge1.
  \label{eq:general-yk-summable}
\end{equation}
In particular, $h(y_k)\to0$, and $h(x_{k+1})\le qh(y_k)$ implies $h(x_k)\to0$.
At any accumulation point $x_\star$ of $(x_k)_{k\ge0}$, continuity of $c$ and
$d$ yields $h(x_\star)=0$ and $d(x_\star)=0$; hence $x_\star$ is a stationary
point of~\eqref{eq:problem} by the definition of a relative descent direction.

Finally, if $\mathcal Q$ is an order-$\nu$ infeasibility-reduction map on
$\mathcal S_\delta$, then~\eqref{eq:general-reduction-order} gives
$h(x_{k+1})^{2/(3\nu)}\le\kappa^{2/(3\nu)}h(y_k)^{2/3}$.  Summing over
$k=0,\ldots,K-1$, applying~\eqref{eq:general-yk-summable}, and dividing by $K$
establishes~\eqref{eq:general-corrected-feasibility-complexity} with
$C_{\rm h}:=\kappa^{2/(3\nu)}(h(x_0)^{2/3}+CC_{\rm d})/(1-q^{2/3})$.
\end{proof}

\flushbottom
\begin{remark}
\label[remark]{prop:general-bounded-defect}
The average bounds~\eqref{eq:general-stationarity-complexity}
and~\eqref{eq:general-corrected-feasibility-complexity} immediately imply
\[
  \min_{0\le k<K}\norm{d(x_k)}=O(K^{-1/2})
  \quad\text{and}\quad
  \min_{1\le k\le K}h(x_k)=O(K^{-3\nu/2}).
\]
To isolate the role of the curvature acceleration, suppose instead that
line~\ref{line:alg1-accel} of \cref{alg:general-curvilinear} is replaced by
$A_k\gets0$ (equivalently, $\mathcal A_c\equiv0$),
yielding the straight search path
$\gamma_x(t)=x+td(x)$.  Then
$\mathcal D_{\mathcal A_c}(x,d)=\mathrm{D}^2c(x)[d,d]$ satisfies only
$\norm{\mathcal D_{\mathcal A_c}(x,d)}\le M_{c,2}\norm{d}^2$, lacking the
factor $h(x)$ in~\eqref{eq:general-approx-conditions}.  Consequently, the
bound~\eqref{eq:general-trial-residual-bound} on $h(\gamma_x(t))$ degrades to
$h(\gamma_x(t))\le h(x)+O(t^2\norm{d(x)}^2)$.  With this bound, the
backtracking argument of \cref{prop:general-backtracking} still yields
$\sum_{k=0}^\infty\norm{d(x_k)}^2<\infty$ (possibly with different constants);
summing $h(y_k)\le h(x_k)+C\norm{d(x_k)}^2$ for a constant $C\ge0$ together
with $h(x_{k+1})\le qh(y_k)$ then yields only
$\sum_{k=0}^\infty h(y_k)<\infty$ instead of
$\sum_{k=0}^\infty h(y_k)^{2/3}<\infty$.  While global convergence
and~\eqref{eq:general-stationarity-complexity} remain valid,
\eqref{eq:general-corrected-feasibility-complexity} weakens to
\mbox{$\frac1K\sum_{k=1}^{K}h(x_k)^{1/\nu}=O(K^{-1})$},
yielding $\min_{1\le k\le K}h(x_k)=O(K^{-\nu})$ in place of $O(K^{-3\nu/2})$.
\end{remark}

\subsection{Example: orthogonality constraints}
\label{sec:stiefel-geometry}

We now specialize \cref{alg:general-curvilinear} to the orthogonality
constraints $X^\top X=I_p$.

We first verify constraint regularity.  For $n\ge p$,
let $\mathcal E=\R^{n\times p}$ and $\mathcal F=\mathbb S^p$ carry the
Frobenius inner product, and define the \emph{Stiefel manifold}
$\St(p,n):=\{X\in\R^{n\times p}\mid X^\top X=I_p\}$~\cite{edelman1998geometry}
via $c(X):=X^\top X-I_p$, with infeasibility measure
$h(X)=\normF{X^\top X-I_p}$.  For $0<\delta<1$, the safe region
$\mathcal S_\delta=\{X\in\R^{n\times p}\mid\normF{X^\top X-I_p}\le\delta\}$
is compact and every $X\in\mathcal S_\delta$ satisfies
$(1-\delta)I_p\preceq X^\top X\preceq(1+\delta)I_p$~\cite[Lem.~1]{ablinInfeasibleDeterministicStochastic2024}.
Direct differentiation gives, for all $U,V\in\R^{n\times p}$ and
$H\in\mathbb S^p$,
\[
  \begin{gathered}
    \mathrm{D}c(X)V=X^\top V+V^\top X,
    \qquad
    \mathrm{D}c(X)^*H=2XH,\\
    \mathrm{D}^2c(X)[U,V]=U^\top V+V^\top U.
  \end{gathered}
\]
The spectral bounds on $X^\top X$ yield
$\normF{\mathrm{D}c(X)^*H}^2=4\tr(HX^\top XH)\ge4(1-\delta)\normF{H}^2$
and $\normop{X}\le\sqrt{1+\delta}$, which give
$\normF{\mathrm{D}c(X)V}\le2\sqrt{1+\delta}\normF{V}$ and
$\normF{\mathrm{D}^2c(X)[U,V]}\le2\normF{U}\normF{V}$.  Thus
\cref{ass:general-licq} holds on $\mathcal S_\delta$ with
$\sigma_c=2\sqrt{1-\delta}$, $M_{c,1}=2\sqrt{1+\delta}$, $M_{c,2}=2$, and
$L_{c,2}=0$.

Next, we construct a relative descent direction.  With $G:=\nabla f(X)$,
reversing the relative ascent direction
of~\cite[Prop.~3.2]{varyOptimizationRetractionRandom2024} gives
\begin{equation}
  d(X):=-2\myskew(GX^\top)X.
  \label{eq:relative-gradient}
\end{equation}
Setting $K:=\myskew(GX^\top)$, we have $K^\top=-K$, $d(X)=-2KX$, and
$\ip{GX^\top}{K}=\normF{K}^2$ by orthogonality of symmetric and
skew-symmetric matrices.  Hence
\[
  \begin{aligned}
    \mathrm{D}c(X)d(X)&=-2X^\top(K+K^\top)X=0,\\
    \ip{G}{d(X)}&=-2\ip{GX^\top}{K}=-2\normF{K}^2,
  \end{aligned}
\]
while $\normop{X}^2\le1+\delta$ yields
$\normF{d(X)}^2=4\normF{KX}^2\le4(1+\delta)\normF{K}^2=-2(1+\delta)\ip{G}{d(X)}$,
verifying relative descent with $\mu_d=1/[2(1+\delta)]$.  Moreover, $d$ is
continuous, and at feasible points ($X^\top X=I_p$), $d(X)=0$ holds if and
only if $G=X\Gamma$ for some $\Gamma\in\mathbb S^p$; hence $d$ is a relative
descent direction on $\mathcal S_\delta$.

To construct a curvature acceleration, first consider a feasible point~$X$ ($X^\top X=I_p$)
and a direction $d\in\ker\mathrm{D}c(X)$.  The curvature
equation~\eqref{eq:general-II} reduces to \mbox{$X^\top s+s^\top X+2d^\top d=0$}.
Its minimum-norm solution lies in
$\operatorname{range}(\mathrm{D}c(X)^*)={\{XH:H\in\mathbb S^p\}}$.
Substituting $s=XH$ into the curvature equation and using $X^\top X=I_p$
yields $H=-d^\top d$. 
We extend this expression to the entire safe region by defining
\begin{equation}
  \mathcal A_c(X,d):=-X(d^\top d).
  \label{eq:approx-II}
\end{equation}
The curvature defect~\eqref{eq:general-approx-defect} is then
$\mathcal D_{\mathcal A_c}(X,d)=-c(X)d^\top d-d^\top d\,c(X)$, which~yields
\[
  \normF{\mathcal A_c(X,d)}\le\sqrt{1+\delta}\normF{d}^2,
  \qquad
  \normF{\mathcal D_{\mathcal A_c}(X,d)}\le2h(X)\normF{d}^2.
\]
Thus $\mathcal A_c$ is a curvature acceleration on $\mathcal S_\delta$ with
$(M_A,M_D)=(\sqrt{1+\delta},2)$, and the resulting quadratic search curve is
\[
  \gamma_X(t)
  =X+t d(X)-\frac12t^2X\bigl(d(X)^\top d(X)\bigr).
\]

Finally, to construct an order-$\nu$ infeasibility-reduction map for any
integer $\nu\ge2$, we replace
$(I_p+c(Y))^{-1/2}$ in the polar factor
$Y(Y^\top Y)^{-1/2}=Y(I_p+c(Y))^{-1/2}$ (for $Y\in\mathcal S_\delta$) with the
degree-$(\nu-1)$ Taylor polynomial of $(1+z)^{-1/2}$ about zero, obtaining
the polynomial family~\cite{kovarikIterativeMethodsImproving1970,bjorckIterativeAlgorithmComputing1971}
\begin{equation}
  P_{\nu-1}(z):=\sum_{j=0}^{\nu-1}(-1)^j\frac{\binom{2j}{j}}{4^j}z^j,
  \qquad \mathcal Q_\nu(Y):=YP_{\nu-1}(c(Y)).
  \label{eq:stiefel-reduction-map}
\end{equation}
In particular, $\nu=2$ recovers the Newton--Schulz step
$\mathcal Q_2(Y)=\tfrac12Y(3I_p-Y^\top Y)$.
By~\cite[Prop.~3.2]{xiongSecondOrderMethod2026},
$h(\mathcal Q_\nu(Y))\le h(Y)^\nu\le\delta^{\nu-1}h(Y)$ for all
$Y\in\mathcal S_\delta$, while $P_{\nu-1}(0)=1$ and
$\normop{Y}\le\sqrt{1+\delta}$ yield
$\normF{\mathcal Q_\nu(Y)-Y}\le\mu_{\nu,\delta}h(Y)$ with
$\mu_{\nu,\delta}:=\sqrt{1+\delta}\max_{|z|\le\delta}|P_{\nu-1}'(z)|$.
Thus $\mathcal Q_\nu$ is an order-$\nu$ infeasibility-reduction map on
$\mathcal S_\delta$ with $\kappa=1$, $q=\delta^{\nu-1}<1$, and
$\mu=\mu_{\nu,\delta}$.  These constructions yield the following
specialization.

\begin{corollary}
\label[corollary]{cor:stiefel-specialization}
Suppose \cref{ass:general-objective} holds.
Let $\nu\ge2$ be an integer and $0<\delta<1$.
Then the conclusions of \cref{thm:general-globalization} hold for
\cref{alg:general-curvilinear} with direction~\eqref{eq:relative-gradient},
acceleration~\eqref{eq:approx-II}, and the order-$\nu$ infeasibility-reduction
map~\eqref{eq:stiefel-reduction-map} under the initialization and parameter
conditions of \cref{thm:general-globalization}.  In particular, the iterates satisfy
\[
  \frac1K\sum_{k=0}^{K-1}\normF{d(X_k)}^2
  =O(K^{-1}),
  \qquad
  \frac1K\sum_{k=1}^{K}\normF{X_k^\top X_k-I_p}^{2/(3\nu)}
  =O(K^{-1}).
\]
\end{corollary}
\begin{proof}
The preceding calculations verify the constraint, direction, curvature,
and reduction conditions.
On the compact safe region $\mathcal S_\delta$, continuity of $\nabla f$
and $f$ guarantees a uniformly bounded gradient and a finite objective
lower bound.  Hence the theorem applies.
\end{proof}

Computationally, with $G=\nabla f(X)$, the direction, curvature acceleration,
and reduction map require only matrix multiplications;
evaluating~\eqref{eq:relative-gradient} as $X(G^\top X)-G(X^\top X)$ avoids
forming an $n\times n$ matrix.

\section{Curvilinear search for embedded submanifolds}
\label{sec:embedded-extension}

A smooth embedded submanifold need not admit a global defining function
$c(x)=0$, as in the case of fixed-rank manifolds.  We therefore extend
\ThreeCSearch{} to problem~\eqref{eq:intro-embedded-problem} using the
geometry of $\mathcal M$ in place of explicit constraint mappings: the
negative Riemannian gradient (\cref{sec:embedded-setting}) and the second
fundamental form (\cref{sec:embedded-curves}) define the ambient quadratic
curve, while a single metric projection returns the accepted trial point to
$\mathcal M$ (\cref{sec:embedded-acceptance}), yielding a feasible method.  \Cref{sec:embedded-complexity} establishes global
convergence and complexity, and \cref{sec:embedded-fixed-rank} specializes the
method to fixed-rank manifolds.

\subsection{Problem setting}
\label{sec:embedded-setting}

We consider problem~\eqref{eq:intro-embedded-problem},
where $\mathcal M$ is a smooth embedded submanifold of $\mathcal E$, equipped
with the induced Riemannian metric, and $f:\mathcal E\to\R$ is continuously
differentiable with a locally Lipschitz gradient.

For $x\in\mathcal M$, let $\T_x\mathcal M\subset\mathcal E$ denote the tangent
space to $\mathcal M$ at $x$.  The Riemannian gradient of $f|_{\mathcal M}$ at $x$,
denoted by $\grad_{\mathcal M}f(x)$, is the orthogonal
projection of $\nabla f(x)$ onto $\T_x\mathcal M$~\cite[Eq.~(3.37)]{absilOptimizationAlgorithmsMatrix2008a}.
We define the tangent~\mbox{direction by}
\begin{equation}
  d(x):=-\grad_{\mathcal M}f(x)=-\mathrm{P}_{\T_x\mathcal M}\nabla f(x),
  \label{eq:embedded-gradient}
\end{equation}
which satisfies $\mathrm{D}f(x)[d(x)]=-\norm{d(x)}^2$.  A point
$x\in\mathcal M$ is stationary for~\eqref{eq:intro-embedded-problem} if
$\grad_{\mathcal M}f(x)=0$.

\subsection{Constraint curvature: the second fundamental form}
\label{sec:embedded-curves}

As in \cref{sec:general-curves}, a tangent path $x+td(x)$ deviates from a
curved manifold $\mathcal M$ at second order.  Without a global defining
function, the ambient curvature of $\mathcal M$ is captured directly by
its second fundamental form.
Let $\N_x\mathcal M:=(\T_x\mathcal M)^\perp$ be the normal space to $\mathcal M$
at $x$.  The \emph{second fundamental form} at $x$ is the symmetric bilinear
map $\II_x:\T_x\mathcal M\times\T_x\mathcal M\to\N_x\mathcal M$ defined
by~\cite[Sec.~5.11]{boumalIntroductionOptimizationSmooth2023b}
\begin{equation}
  \II_x(u,v):=\mathrm{P}_{\N_x\mathcal M}\bigl(\mathrm{D}\widetilde v(x)[u]\bigr),
  \qquad u,v\in\T_x\mathcal M,
  \label{eq:embedded-II}
\end{equation}
where $\widetilde v$ is any smooth tangent vector field on $\mathcal M$ near
$x$ with $\widetilde v(x)=v$ (the normal projection is independent of the
choice of $\widetilde v$).  It follows from the Gauss
formula~\cite[Cor.~8.3]{leeIntroductionRiemannianManifolds2018} that
$\II_x(u,u)$ is the ambient acceleration at $t=0$ of the geodesic on
$\mathcal M$ starting at $x$ with velocity $u$.

To relate $\II_x$ to the curvature equation~\eqref{eq:general-II} of
\cref{sec:general-curves}, let $c$ be a smooth local defining function for
$\mathcal M$ near $x$, so that $\mathrm{D}c(x)$ is surjective with
$\ker\mathrm{D}c(x)=\T_x\mathcal M$.  Differentiating $c(\alpha(t))=0$ twice
at $t=0$ along the geodesic $\alpha$ on $\mathcal M$ with $\alpha(0)=x$ and
$\alpha'(0)=d\in\T_x\mathcal M$ gives
$\mathrm{D}c(x)\II_x(d,d)+\mathrm{D}^2c(x)[d,d]=0$; thus $s=\II_x(d,d)$ solves
the curvature equation~\eqref{eq:general-II}.
Since $\II_x(d,d)\in\N_x\mathcal M=\operatorname{range}(\mathrm{D}c(x)^*)$,
$\II_x(d,d)$ coincides with the minimum-norm exact curvature acceleration
$\mathcal A_c^{\mathrm{exact}}(x,d)$ (see, e.g.,~\cite[Lem.~5.1]{absilAllRoadsLead2009}), while any other solution
of~\eqref{eq:general-II} differs from $\II_x(d,d)$ only by a tangent vector in
$\T_x\mathcal M$.

Choosing the normal acceleration $\II_x(d(x),d(x))$ defines the quadratic
search curve at $x\in\mathcal M$,
\begin{equation}
  \gamma_x(t):=x+td(x)+\frac12t^2\II_x(d(x),d(x)).
  \label{eq:embedded-predictor}
\end{equation}
By construction, $\gamma_x$ is the second-order Taylor polynomial in
$\mathcal E$ of the geodesic starting at $x$ with velocity $d(x)$, which
yields $\dist(\gamma_x(t),\mathcal M)=O(t^3)$ as $t\to0$; a uniform cubic
distance bound on compact sublevel sets is established in
\cref{lem:embedded-uniform-cubic-deviation}.

\subsection{Curvilinear search algorithm}
\label{sec:embedded-acceptance}

Given a feasible iterate $x\in\mathcal M$, \ThreeCSearch{} backtracks along
the quadratic search curve~\eqref{eq:embedded-predictor} and updates the
accepted trial point by a metric projection onto $\mathcal M$.  Although
$\mathcal M$ need not be closed, metric projections exist locally near
$\mathcal M$~\cite[Thm.~5.53]{boumalIntroductionOptimizationSmooth2023b}
and are nonempty along all trial paths under sublevel-set compactness
for sufficiently small $t_{\rm init}$ (see \cref{prop:embedded-transfer}).

At an iterate $x\in\mathcal M$, a trial step size $t>0$ is accepted with
parameter $\sigma_{\rm A}\in(0,1)$ if it satisfies the ambient Armijo
condition
\begin{equation}
  f(\gamma_x(t))\le f(x)-\sigma_{\rm A} t\norm{d(x)}^2,
  \label{eq:embedded-acceptance}
\end{equation}
after which the next iterate is taken as a metric projection
$x^+\in\mathrm{P}_{\mathcal M}(\gamma_x(t))$.  \Cref{alg:embedded-search}
summarizes the procedure.

\begingroup
\setlength{\intextsep}{6pt plus 2pt minus 1pt}
\setlength{\floatsep}{6pt plus 2pt minus 1pt}
\setlength{\textfloatsep}{8pt plus 2pt minus 2pt}
\begin{algorithm}[htbp]
\caption{\ThreeCSearch{} for embedded submanifolds}
\label{alg:embedded-search}
\begin{algorithmic}[1]
\REQUIRE $x_0\in\mathcal M$, $t_{\rm init}>0$, $\beta,\sigma_{\rm A}\in(0,1)$,
  $\varepsilon\ge0$, $\mathtt{maxit}\in\mathbb N\cup\{\infty\}$.
\STATE Set $k\gets 0$ and $d_0\gets d(x_0)$ from~\eqref{eq:embedded-gradient}.
\WHILE{$k<\mathtt{maxit}$ and $\norm{d_k}>\varepsilon$}
  \STATE Compute the acceleration $s_k\gets\II_{x_k}(d_k,d_k)$
  using~\eqref{eq:embedded-II}.\label{line:alg2-accel}
  \STATE Form the quadratic search curve
  $\gamma_k(t)=x_k+td_k+\tfrac12t^2s_k$
  from~\eqref{eq:embedded-predictor}.
  \STATE Initialize $t_k\gets t_{\rm init}$.
  \WHILE{$f(\gamma_k(t_k))>f(x_k)-\sigma_{\rm A} t_k\norm{d_k}^2$}
    \STATE Backtrack: $t_k\gets\beta t_k$.
  \ENDWHILE
  \STATE Set the accepted point $y_k\gets\gamma_k(t_k)$.
  \STATE Apply metric projection: take $x_{k+1}\in\mathrm{P}_{\mathcal M}(y_k)$.
  \STATE Set $k\gets k+1$ and $d_k\gets d(x_k)$ from~\eqref{eq:embedded-gradient}.
\ENDWHILE
\ENSURE $x_k$
\end{algorithmic}
\end{algorithm}
\endgroup

Standard Riemannian backtracking evaluates $f(R_{x_k}(td_k))$ using a
retraction $R_{x_k}$ at every trial
step~\cite[Alg.~4.2]{boumalIntroductionOptimizationSmooth2023b}.  By contrast,
\ThreeCSearch{} evaluates the ambient objective along $\gamma_k(t)$ and
projects only the accepted trial point onto~$\mathcal M$; see~\cref{fig:embedded-search-projection-stages}.

\begingroup
\setlength{\intextsep}{6pt plus 2pt minus 1pt}
\begin{figure}[htbp]
\centering
\resizebox{.98\linewidth}{!}{%
\begin{tikzpicture}[
  font=\small,>=Stealth,
  manifold/.style={line width=1.3pt,color=ccInk},
  searchcurve/.style={line width=1.7pt,color=ccPurple,
    -{Stealth[length=2.4mm]}},
  projection/.style={line width=1.55pt,color=ccOrange,
    -{Stealth[length=1.3mm]}},
  geomlabel/.style={inner sep=1.5pt,outer sep=0pt}]
  \begin{scope}
    \clip (-3.9,-2.45) rectangle (8.3,2.05);
    \draw[manifold] plot[variable=\u,domain=-.25:2.7,samples=150]
      ({-3.3+2.1213203436*(\u-(.35*\u-.35*\u*\u-.08*\u*\u*\u))},
       {-2+2.1213203436*(\u+(.35*\u-.35*\u*\u-.08*\u*\u*\u))});
  \end{scope}
  \node[geomlabel,text=ccInk,anchor=south] at (3.3,-.16) {$\mathcal M$};
  \coordinate (Base) at (-3.3,-2);
  \coordinate (Accepted) at (0.4796263569,1.2084947907);
  \coordinate (Next) at (0.443428247,0.0927308443);
  \coordinate (NextAccepted) at (5.4241667604,-1.9135118036);
  \coordinate (SecondNext) at (5.6750047215,-1.3246101686);
  \coordinate (Rejected) at (1.9914754373,1.7376461778);
  \draw[searchcurve]
    plot[variable=\t,domain=0:2.15,samples=80]
    ({-3.3+\t*(1.2283814907)+.5*\t*\t*(1.417356228)},
     {-2+\t*(2.5512538653)+.5*\t*\t*(-0.6824307764)});
  \draw[searchcurve,shorten <=3pt,shorten >=3pt]
    plot[variable=\t,domain=0:0.65536,samples=80]
    ({0.443428247+\t*(7.6912242425)+.5*\t*\t*(-0.278382591)},
     {0.0927308443+\t*(-0.2495221157)+.5*\t*\t*(-8.5808142749)});
  \draw[searchcurve,shorten <=3pt]
    plot[variable=\t,domain=0:0.36,samples=80]
    ({5.6750047215+\t*(5.7199038794)+.5*\t*\t*(-1)},
     {-1.3246101686+\t*(-2.4363475009)+.5*\t*\t*(-2)});
  \node[geomlabel,text=ccPurple,anchor=west]
    at (2.7668847869,1.8579276784) {$\gamma_k(t)$};
  \draw[ccRed,line width=1.2pt]
    ($(Rejected)+(-2.8pt,-2.8pt)$)--($(Rejected)+(2.8pt,2.8pt)$)
    ($(Rejected)+(-2.8pt,2.8pt)$)--($(Rejected)+(2.8pt,-2.8pt)$);
  \draw[projection,shorten <=2pt,shorten >=2pt]
    (Accepted)--(Next)
    node[midway,right=6pt,geomlabel,text=ccOrange] {$\mathrm P_{\mathcal M}$};
  \draw[projection,shorten <=2pt,shorten >=2pt]
    (NextAccepted)--(SecondNext)
    node[midway,right=5pt,yshift=-9pt,geomlabel,text=ccOrange] {$\mathrm P_{\mathcal M}$};
  \fill[ccInk] (Base) circle (2.5pt);
  \node[geomlabel,anchor=north west]
    at ($(Base)+(.05,-.15)$) {$x_k$};
  \foreach \point in {Accepted,NextAccepted}{
    \filldraw[draw=ccGreen,fill=ccGreen,line width=.5pt]
      (\point) circle (2.7pt);
  }
  \node[geomlabel,text=ccGreen,anchor=south east]
    at ($(Accepted)+(-.12,.12)$) {$y_k$};
  \node[geomlabel,text=ccGreen,anchor=north east]
    at ($(NextAccepted)+(-.14,-.12)$) {$y_{k+1}$};
  \foreach \point in {Next,SecondNext}{
    \filldraw[draw=ccTealDark,fill=ccTealDark,line width=.5pt]
      ($(\point)+(-2.5pt,-2.5pt)$) rectangle ($(\point)+(2.5pt,2.5pt)$);
  }
  \node[geomlabel,text=ccTealDark,anchor=north east]
    at ($(Next)+(-.12,-.17)$) {$x_{k+1}$};
  \node[geomlabel,text=ccTealDark,anchor=south west]
    at ($(SecondNext)+(.05,.15)$) {$x_{k+2}$};
  \node[geomlabel,anchor=west] at (7.95,-2.26) {$\cdots$};
  \pgfresetboundingbox
  \path[use as bounding box] (-3.9,-2.45) rectangle (8.3,2.05);
\end{tikzpicture}%
}
\caption{Two iterations of \ThreeCSearch{} on an embedded submanifold.
Red cross: rejected; green~dot:~accepted; orange arrow: metric projection.}
\label{fig:embedded-search-projection-stages}
\end{figure}
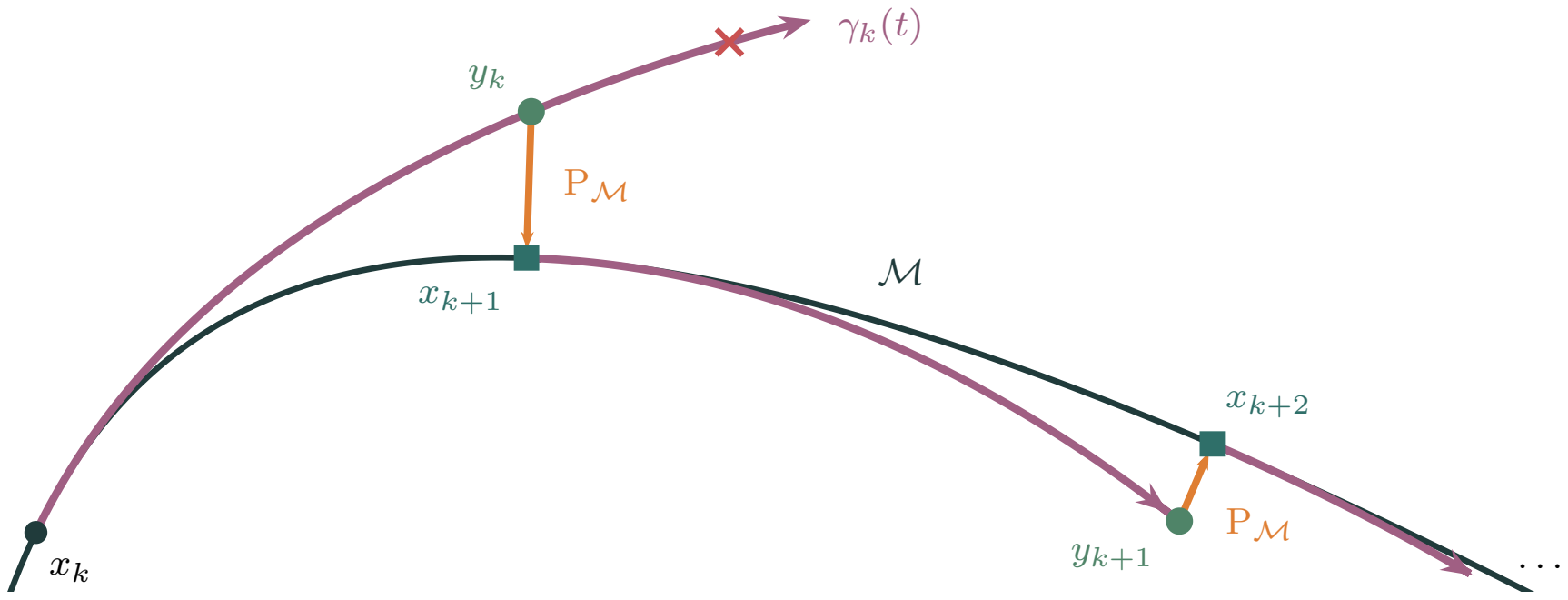
\endgroup

\subsection{Convergence and complexity}
\label{sec:embedded-complexity}

The convergence analysis relies on compactness of the initial sublevel set.

\begin{assumption}[compact sublevel set]
\label[assumption]{ass:embedded-analysis}
For the initial iterate $x_0\in\mathcal M$, the
sublevel set
\[
  \mathcal K:=\{x\in\mathcal M\mid f(x)\le f(x_0)\}
\]
is compact in $\mathcal E$.
\end{assumption}

Compactness of $\mathcal K$ yields a uniform cubic distance bound
along the search curve~\eqref{eq:embedded-predictor}.

\begin{lemma}
\label[lemma]{lem:embedded-uniform-cubic-deviation}
Suppose \cref{ass:embedded-analysis} holds.  Then there exist $\bar t>0$ and
$C\ge0$ such that
\begin{equation}
  \dist(\gamma_x(t),\mathcal M)\le Ct^3\norm{d(x)}^3
  \qquad\text{for all }x\in\mathcal K\text{ and }t\in[0,\bar t].
  \label{eq:embedded-uniform-cubic-bound}
\end{equation}
\end{lemma}
\begin{proof}
Let $\operatorname{Exp}_x$ denote the Riemannian exponential map at $x$,
viewed as a map into $\mathcal E$.  It is smooth on an open neighborhood of
the zero section in the tangent
bundle~\cite[Prop.~10.17]{boumalIntroductionOptimizationSmooth2023b}.  By
compactness of $\mathcal K$, there exists $\rho>0$ such that $(x,\tau u)$
lies in this domain for all $(x,u)$ in the compact set
$\mathcal U:=\{(x,u)\in\mathcal K\times\mathcal E\mid u\in\T_x\mathcal M,\ \norm{u}=1\}$
and all $\tau\in[0,\rho]$.  Hence $(x,u,\tau)\mapsto\operatorname{Exp}_x(\tau u)$
is smooth on a neighborhood of $\mathcal U\times[0,\rho]$, and its third
derivative in $\tau$ is bounded in norm on $\mathcal U\times[0,\rho]$ by some
constant $L_3\ge0$.

For any $(x,u)\in\mathcal U$, the curve $\tau\mapsto\operatorname{Exp}_x(\tau u)$
is a geodesic on $\mathcal M$ with initial point $x$, velocity $u$, and
ambient acceleration $\II_x(u,u)$ at $\tau=0$.  Taylor's theorem in $\tau$
therefore gives, for all $\tau\in[0,\rho]$,
\[
  \norm{\operatorname{Exp}_x(\tau u)-x-\tau u-\tfrac12\tau^2\II_x(u,u)}
  \le \frac{L_3}{6}\tau^3.
\]
Set $B:=\max_{x\in\mathcal K}\norm{d(x)}<\infty$.  If $B=0$, then
$\gamma_x(t)=x\in\mathcal M$ on $\mathcal K$ and the claim holds trivially;
otherwise set $\bar t:=\rho/B$ and $C:=L_3/6$.  For any $x\in\mathcal K$ and
$t\in[0,\bar t]$, the bound is trivial if $d(x)=0$, while for $d(x)\ne0$
taking $u:=d(x)/\norm{d(x)}$ and $\tau:=t\norm{d(x)}\in[0,\rho]$ yields
$\gamma_x(t)=x+\tau u+\tfrac12\tau^2\II_x(u,u)$ by bilinearity of $\II_x$.
Since $\operatorname{Exp}_x(\tau u)\in\mathcal M$, it follows that
$\dist(\gamma_x(t),\mathcal M)
\le \norm{\gamma_x(t)-\operatorname{Exp}_x(\tau u)}
\le \tfrac{L_3}{6}\tau^3
= Ct^3\norm{d(x)}^3$.
\end{proof}

The next proposition combines compactness with this uniform cubic bound
to establish existence of metric
projections, a uniform quadratic objective bound along $\gamma_x$, and a
cubic bound on the objective perturbation caused by projection.

\begin{proposition}
\label[proposition]{prop:embedded-transfer}
Suppose \cref{ass:embedded-analysis} holds.  Then there exist $\bar t>0$ and
$C,M_f,C_f\ge0$ such that, for all $x\in\mathcal K$ and $0\le t\le\bar t$,
the metric projection $\mathrm{P}_{\mathcal M}(\gamma_x(t))$ is nonempty and
every $x^+\in\mathrm{P}_{\mathcal M}(\gamma_x(t))$ satisfies
\begin{align}
  \norm{x^+-\gamma_x(t)}
  &=\dist(\gamma_x(t),\mathcal M)
    \le Ct^3\norm{d(x)}^3,
    \label{eq:embedded-displacement}\\
  |f(x^+)-f(\gamma_x(t))|
  &\le M_f Ct^3\norm{d(x)}^3,
    \label{eq:embedded-objective-transfer}
\end{align}
and moreover
\begin{equation}
  f(\gamma_x(t))\le f(x)-t\norm{d(x)}^2+C_ft^2\norm{d(x)}^2.
  \label{eq:embedded-ambient-descent}
\end{equation}
\end{proposition}
\begin{proof}
Let $\hat t>0$ and $C\ge0$ be given by
\cref{lem:embedded-uniform-cubic-deviation}.  By compactness of $\mathcal K$,
continuity of $d$, and smoothness of $\II$, there exist finite constants
$R_0,B,A\ge0$ such that $\norm{x}\le R_0$, $\norm{d(x)}\le B$, and
$\norm{\II_x(d(x),d(x))}\le A\norm{d(x)}^2$ for all $x\in\mathcal K$.
Setting $J:=1+\hat t AB/2$ and $S:=J\hat t B$, we have
$\norm{\gamma_x(t)-x}\le Jt\norm{d(x)}\le S$ for all $x\in\mathcal K$ and
$t\in[0,\hat t]$.  Let $M_f,L\ge0$ bound the norm and Lipschitz constant of
$\nabla f$ on the compact convex ball
$\mathcal B:=\{z\in\mathcal E\mid\norm{z}\le R_0+2S\}$.  Since
$[x,\gamma_x(t)]\subset\mathcal B$ and $\ip{\nabla f(x)}{d(x)}=-\norm{d(x)}^2$
by~\eqref{eq:embedded-gradient}, the descent lemma gives
\begin{align*}
  f(\gamma_x(t))
  &\le f(x)+\ip{\nabla f(x)}{td(x)+\tfrac12t^2\II_x(d(x),d(x))}
       +\frac{L}{2}\norm{\gamma_x(t)-x}^2\\
  &\le f(x)-t\norm{d(x)}^2+C_ft^2\norm{d(x)}^2,
\end{align*}
establishing~\eqref{eq:embedded-ambient-descent} for all $x\in\mathcal K$ and
$t\in[0,\hat t]$, where $C_f:=\frac12M_fA+\frac12LJ^2$.

By~\cite[Thm.~5.53]{boumalIntroductionOptimizationSmooth2023b}, there exists an
open neighborhood $\Omega\subset\mathcal E$ of $\mathcal M$ on which the metric
projection onto $\mathcal M$ is single-valued.  Since $\mathcal K\subset\Omega$
is compact, there exists $\eta>0$ such that the open $\eta$-neighborhood of
$\mathcal K$ is contained in $\Omega$.  Choose $0<\bar t\le\hat t$ so that
$JB\bar t<\eta$.  Then, for every $x\in\mathcal K$ and $t\in[0,\bar t]$, we have
$\norm{\gamma_x(t)-x}\le JBt<\eta$, which places $z:=\gamma_x(t)$ in $\Omega$.
Its unique projection $x^+\in\mathrm{P}_{\mathcal M}(z)$ therefore exists and
satisfies
\[
  \norm{x^+-z}=\dist(z,\mathcal M)\le Ct^3\norm{d(x)}^3
\]
by~\eqref{eq:embedded-uniform-cubic-bound},
establishing~\eqref{eq:embedded-displacement}.  Moreover, since
$x\in\mathcal M$, we have $\norm{x^+-z}\le\norm{z-x}\le S$; hence
$\norm{z}\le\norm{x}+\norm{z-x}\le R_0+S$ and
$\norm{x^+}\le\norm{z}+\norm{x^+-z}\le R_0+2S$, showing that both $z$ and $x^+$
lie in the convex ball $\mathcal B$.  Integrating $\nabla f$ along
$[z,x^+]\subset\mathcal B$ yields $|f(x^+)-f(z)|\le M_f\norm{x^+-z}$, which
together with~\eqref{eq:embedded-displacement}
proves~\eqref{eq:embedded-objective-transfer}.
\end{proof}

These estimates yield finite backtracking and sufficient decrease for the
projected iterate.

\begin{proposition}
\label[proposition]{prop:embedded-descent}
Suppose \cref{ass:embedded-analysis} holds.  Then there exists $t_{\max}>0$
such that, for any initial step size $t_{\rm init}\in(0,t_{\max}]$
and any nonstationary~\mbox{$x\in\mathcal K$}, backtracking in
\cref{alg:embedded-search} terminates with an accepted step size
\mbox{$t\ge\underline t>0$}, where $\underline t$ is independent of $x$.
Moreover, the projection
$\mathrm{P}_{\mathcal M}(\gamma_x(t))$ is nonempty, and every
$x^+\in\mathrm{P}_{\mathcal M}(\gamma_x(t))$ satisfies
\begin{equation}
  f(x^+)\le f(x)-\frac{\sigma_{\rm A}}{2}t\norm{d(x)}^2.
  \label{eq:embedded-descent-target}
\end{equation}
\end{proposition}
\begin{proof}
Let $\bar t>0$ and $C,M_f,C_f\ge0$ be given by \cref{prop:embedded-transfer},
and set $B=\max_{x\in\mathcal K}\norm{d(x)}<\infty$.  Choose
$t_{\max}\in(0,\bar t]$ such that $M_fCBt_{\max}^2\le\sigma_{\rm A}/2$, and
fix $t_{\rm init}\in(0,t_{\max}]$.  Since $t_{\rm init}\le\bar t$, every trial point
$\gamma_x(t)$ with $x\in\mathcal K$ and $t\in(0,t_{\rm init}]$ admits a nonempty metric
projection.

Next, choose $t_A\in(0,t_{\rm init}]$ such that $C_ft_A\le1-\sigma_{\rm A}$.  For all
nonstationary $x\in\mathcal K$ and $t\in(0,t_A]$,
the ambient descent bound~\eqref{eq:embedded-ambient-descent} gives
$f(\gamma_x(t))\le f(x)-(1-C_ft)t\norm{d(x)}^2\le f(x)-\sigma_{\rm A}t\norm{d(x)}^2$,
and thus $t$ satisfies the Armijo condition~\eqref{eq:embedded-acceptance}.
Backtracking therefore terminates with a step size
\mbox{$t\in[\underline t,t_{\rm init}]$}, where \mbox{$\underline t:=\beta t_A>0$}.
Combining~\eqref{eq:embedded-acceptance} and~\eqref{eq:embedded-objective-transfer}
yields, for all \mbox{$x^+\in\mathrm{P}_{\mathcal M}(\gamma_x(t))$},
\[
  f(x^+)\le f(x)-\sigma_{\rm A} t\norm{d(x)}^2+M_fCt^3\norm{d(x)}^3
        \le f(x)-\frac{\sigma_{\rm A}}{2}t\norm{d(x)}^2,
\]
since $M_fCt^2\norm{d(x)}\le M_fCBt_{\rm init}^2\le\sigma_{\rm A}/2$.
\end{proof}

We now establish global convergence and complexity.

\begin{theorem}[global convergence and complexity]
\label[theorem]{thm:embedded-convergence}
Suppose \cref{ass:embedded-analysis} holds, and let $t_{\max}>0$ be given by
\cref{prop:embedded-descent}.  Let $(x_k)_{k\ge0}$ be generated by
\cref{alg:embedded-search} with initial step size $t_{\rm init}\in(0,t_{\max}]$.
Then all iterates lie in $\mathcal K$, $\norm{d(x_k)}\to0$, every accumulation
point of $(x_k)_{k\ge0}$ is stationary, and there exists a constant
$C_{\mathrm{d}}\ge0$ such that
\begin{equation}
  \frac{1}{K}\sum_{k=0}^{K-1}\norm{d(x_k)}^2
  \le \frac{C_{\mathrm{d}}}{K}
  \qquad\text{for all }K\ge1.
  \label{eq:embedded-gradient-rate}
\end{equation}
\end{theorem}
\begin{proof}
By \cref{prop:embedded-descent}, every projected iterate satisfies
$f(x_{k+1})\le f(x_k)$.  Since $x_0\in\mathcal K$, induction shows that all
iterates remain in $\mathcal K$ for every choice of metric projection.
Compactness of $\mathcal K$ gives
$\Delta:=f(x_0)-\min_{x\in\mathcal K}f(x)<\infty$.  Summing
\eqref{eq:embedded-descent-target} over $k=0,\ldots,K-1$ yields
\[
  \frac{\sigma_{\rm A}}{2}\sum_{k=0}^{K-1}t_k\norm{d(x_k)}^2
  \le f(x_0)-f(x_K)\le\Delta.
\]
Using the uniform lower bound $t_k\ge\underline t>0$ gives~\eqref{eq:embedded-gradient-rate} with
$C_{\mathrm{d}}:=2\Delta/(\sigma_{\rm A}\underline t)$.  In particular,
$\sum_{k=0}^\infty\norm{d(x_k)}^2\le C_{\mathrm{d}}<\infty$, and thus
$\norm{d(x_k)}\to0$.  Finally, if $x_{k_j}\to\bar x$ along a subsequence,
then $\bar x\in\mathcal K\subset\mathcal M$ by compactness of $\mathcal K$ in
$\mathcal E$, and continuity of $\grad_{\mathcal M}f=-d$ yields
$\grad_{\mathcal M}f(\bar x)=0$.
\end{proof}

\begin{remark}
\label[remark]{rem:embedded-zero-accel}
As in \cref{prop:general-bounded-defect}, the role of the second-order
acceleration can be isolated by replacing line~\ref{line:alg2-accel} of
\cref{alg:embedded-search} with $s_k\gets0$, which reduces the search curve to
the straight tangent path $\gamma_x(t)=x+td(x)$.  The method
in~\cite{satoModifiedArmijoLine2026} also searches along a straight tangent
path but additionally requires the Armijo condition to hold after retraction.
In \cref{alg:embedded-search},
including the acceleration allows larger step sizes.  Specifically, on the
compact sublevel set $\mathcal K$, setting \mbox{$s_k\gets0$} degrades the manifold
distance from the cubic bound~\eqref{eq:embedded-uniform-cubic-bound} to a
quadratic bound $\dist(x+td(x),\mathcal M)\le Dt^2\norm{d(x)}^2$, and thus
projection perturbs the objective by up to $M_fDt^2\norm{d(x)}^2$ instead of
$M_fCt^3\norm{d(x)}^3$.  While global convergence still follows from the same
analysis, retaining half of the decrease certified by the ambient Armijo
condition~\eqref{eq:embedded-acceptance} is ensured by the sufficient condition
$M_fDt\le\sigma_{\rm A}/2$ for $s=0$, compared with
\mbox{$M_fCt^2\norm{d(x)}\le\sigma_{\rm A}/2$} for $s=\II_x(d(x),d(x))$.
For small Armijo parameters $\sigma_{\rm A}$, the straight-path analysis thus
yields a more restrictive bound on the step size, $t_{\max}=O(\sigma_{\rm A})$
instead of $t_{\max}=O(\sqrt{\sigma_{\rm A}})$.  Moreover, as $\norm{d(x)}\to0$,
any fixed step size $t$ eventually satisfies
$M_fCt^2\norm{d(x)}\le\sigma_{\rm A}/2$, whereas the straight-path bound
$M_fDt\le\sigma_{\rm A}/2$ does not depend on $\norm{d(x)}$.
\end{remark}

\subsection{Example: fixed-rank matrix manifolds}
\label{sec:embedded-fixed-rank}

We now specialize \cref{alg:embedded-search} to the fixed-rank
manifold~\cite{vandereyckenLowRankCompletion2013,fepponGeometricApproach2018}
\[
  \mathcal M_r=\{X\in\R^{m\times n}\mid\operatorname{rank}(X)=r\},
  \qquad 1\le r<\min\{m,n\},
\]
equipped with the Frobenius inner product.  Keeping the iterates on
$\mathcal M_r$ allows us to represent them by low-rank factors, substantially
reducing storage when $r\ll\min\{m,n\}$.

For $X\in\mathcal M_r$, let $X=U\Sigma V^\top$ be a compact SVD, where $U\in\R^{m\times r}$ and $V\in\R^{n\times r}$
satisfy $U^\top U=V^\top V=I_r$ and $\Sigma\in\R^{r\times r}$ is diagonal
with positive entries, and let $\bar U:=[U\ U_\perp]\in\R^{m\times m}$ and
$\bar V:=[V\ V_\perp]\in\R^{n\times n}$ be orthogonal completions.  The
tangent space at $X$ is given
by~\cite[Sec.~7.5]{boumalIntroductionOptimizationSmooth2023b}
\begin{equation}
  \T_X\mathcal M_r
  =\left\{
    \bar U\begin{bmatrix}A&B\\C&0\end{bmatrix}\bar V^\top
    \;\middle|\;
    A\in\R^{r\times r}, B\in\R^{r\times(n-r)}, C\in\R^{(m-r)\times r}
  \right\},
  \label{eq:fixed-rank-tangent}
\end{equation}
and the normal space is
\[
  \N_X\mathcal M_r
  =\left\{
    \bar U\begin{bmatrix}0&0\\0&N\end{bmatrix}\bar V^\top
    \;\middle|\;
    N\in\R^{(m-r)\times(n-r)}
  \right\}.
\]

By~\eqref{eq:fixed-rank-tangent} and the orthogonal invariance of the
Frobenius norm, the search direction~\eqref{eq:embedded-gradient} is given by
\begin{equation}
  d(X)=-\grad_{\mathcal M_r}f(X)
       =-\mathrm{P}_{\T_X\mathcal M_r}\nabla f(X)
       =\bar U\begin{bmatrix}A&B\\C&0\end{bmatrix}\bar V^\top,
  \label{eq:fixed-rank-gradient}
\end{equation}
where $A=-U^\top\nabla f(X)V$, $B=-U^\top\nabla f(X)V_\perp$, and
$C=-U_\perp^\top\nabla f(X)V$.

To form the quadratic search curve~\eqref{eq:embedded-predictor}, we next
express $\II_X(d,d)$ in the block representation~\eqref{eq:fixed-rank-tangent}.

\begin{proposition}
\label[proposition]{prop:fixed-rank-II}
For $X=U\Sigma V^\top\in\mathcal M_r$ and $d\in\T_X\mathcal M_r$ decomposed
as in~\eqref{eq:fixed-rank-tangent}, the second fundamental
form~\eqref{eq:embedded-II} satisfies
\begin{equation}
  \II_X(d,d)
  =\bar U\begin{bmatrix}0&0\\0&2C\Sigma^{-1}B\end{bmatrix}\bar V^\top.
  \label{eq:fixed-rank-II}
\end{equation}
\end{proposition}
\begin{proof}
Set $H(t):=\Sigma+tA$, which is invertible for all sufficiently small $|t|$,
and define the smooth curve
\[
  R(t):=\bar U\begin{bmatrix}
    H(t) & tB\\
    tC & t^2CH(t)^{-1}B
  \end{bmatrix}\bar V^\top.
\]
Since the Schur complement of $H(t)$ in the inner block matrix vanishes,
$\operatorname{rank}(R(t))=\operatorname{rank}(H(t))=r$, and thus
$R(t)\in\mathcal M_r$ near $t=0$.  Direct differentiation gives $R(0)=X$,
$R'(0)=d$, and
\[
  R''(0)
  =\bar U\begin{bmatrix}0&0\\0&2C\Sigma^{-1}B\end{bmatrix}\bar V^\top
  \in\N_X\mathcal M_r.
\]
For any smooth curve on $\mathcal M_r$ starting at $X$ with initial velocity
$d$, the normal component of its ambient acceleration at $t=0$ equals
$\II_X(d,d)$~\cite[Sec.~5.11]{boumalIntroductionOptimizationSmooth2023b}.  Since
$R''(0)\in\N_X\mathcal M_r$, it follows that $\II_X(d,d)=R''(0)$,
establishing~\eqref{eq:fixed-rank-II}.
\end{proof}

Substituting~\eqref{eq:fixed-rank-II} into~\eqref{eq:embedded-predictor}
yields the quadratic search curve
\begin{equation}
  \gamma_X(t)
  =\bar U
  \begin{bmatrix}
    \Sigma+tA & tB\\
    tC & t^2C\Sigma^{-1}B
  \end{bmatrix}
  \bar V^\top.
  \label{eq:fixed-rank-predictor}
\end{equation}
Whenever $\operatorname{rank}(\gamma_X(t))\ge r$ (which holds for all
sufficiently small $t$), the metric projection onto $\mathcal M_r$ is given
by a rank-$r$ truncated
SVD~\cite[Sec.~7.5]{boumalIntroductionOptimizationSmooth2023b}.
This yields the following convergence guarantee.

\begin{corollary}
\label[corollary]{cor:fixed-rank-specialization}
Suppose \cref{ass:embedded-analysis} holds for $\mathcal M=\mathcal M_r$.
Let $(X_k)_{k\ge0}$ be the iterates generated by \cref{alg:embedded-search} with a
sufficiently small initial step size $t_{\rm init}>0$, the
direction~\eqref{eq:fixed-rank-gradient}, the search
curve~\eqref{eq:fixed-rank-predictor}, and metric projection by rank-$r$
truncated SVD.  Then all iterates lie in $\mathcal K$,
$\normF{\grad_{\mathcal M_r}f(X_k)}\to0$,
\[
  \frac1K\sum_{k=0}^{K-1}
  \normF{\grad_{\mathcal M_r}f(X_k)}^2
  =O(K^{-1}),
\]
and every accumulation point of $(X_k)_{k\ge0}$ is stationary.
\end{corollary}
\begin{proof}
Since $\mathcal K\subset\mathcal M_r$ is compact,
$\sigma_*:=\min_{X\in\mathcal K}\sigma_r(X)>0$.  By continuity of $d$ and
$\II$ on $\mathcal K$, for all sufficiently small $t_{\rm init}>0$, every trial point
$\gamma_X(t)$ ($X\in\mathcal K$, $0\le t\le t_{\rm init}$) satisfies
$\normop{\gamma_X(t)-X}<\sigma_*/2$, and hence
$\sigma_r(\gamma_X(t))>\sigma_*/2>0$ by Weyl's inequality; thus
$\operatorname{rank}(\gamma_X(t))\ge r$ and its rank-$r$ truncated SVD belongs
to $\mathrm{P}_{\mathcal M_r}(\gamma_X(t))$.  With
$\normF{d(X)}=\normF{\grad_{\mathcal M_r}f(X)}$
from~\eqref{eq:fixed-rank-gradient}, \cref{thm:embedded-convergence} yields
the conclusions.
\end{proof}

Computationally, $\gamma_X(t)$ can be maintained in terms of low-rank factors
without constructing $U_\perp$ or $V_\perp$.  By~\eqref{eq:fixed-rank-gradient}, we have
\mbox{$\widehat C\!:\!=\!U_\perp\! C\!=\!-\nabla f(X)V\!-\!UA$} and
\mbox{$\widehat B\!:\!=\!V_\perp\! B^\top\!=\!-\nabla f(X)^\top U\!-\!VA^\top$}.
Let $Q_L$ and $Q_R$ be orthonormal bases for
the column spaces of $\widehat C$ and $\widehat B$, respectively,
which can be computed, e.g., via rank-revealing QR factorizations.  Setting
\mbox{$M_C:=Q_L^\top\widehat C$} and \mbox{$M_B:=\widehat B^\top Q_R$}, the search curve~\eqref{eq:fixed-rank-predictor}
admits the low-rank representation
\[
  \gamma_X(t)
  =[U\ Q_L]
  \begin{bmatrix}
    \Sigma+t A & t M_B\\
    t M_C & t^2 M_C\Sigma^{-1}M_B
  \end{bmatrix}
  [V\ Q_R]^\top.
\]
The core matrix has size at most $2r\times 2r$.  Its coefficients and the
orthonormal bases $[U\ Q_L]$ and $[V\ Q_R]$ are computed once per iteration
and reused throughout backtracking.
Once a step size is accepted, the rank-$r$ truncated SVD of
$\gamma_X(t)$ reduces to that of the core matrix, which costs $O(r^3)$ flops.
Updating the singular vectors costs $O((m+n)r^2)$ flops.

\section{Curvilinear search for closed sets}
\label{sec:nonsmooth-extension}

A general closed feasible set $\mathcal C$, such as the bounded-rank set
$\mathcal M_{\le r}$, need not be smooth and may lack tangent spaces
and a second fundamental form.  We extend \ThreeCSearch{} to
problem~\eqref{eq:intro-set-problem} by replacing them with variational
counterparts: projecting the negative gradient onto the Bouligand tangent
cone (\cref{sec:set-setting}) and selecting an acceleration from the
second-order tangent set (\cref{sec:set-curves}) define the
quadratic search curve, while ambient backtracking and metric projection
produce the next iterate (\cref{sec:set-acceptance}).
\Cref{sec:set-convergence} establishes global convergence to Mordukhovich
stationary points and complexity, and \cref{sec:set-bounded-rank} specializes
the method to determinantal varieties.

\subsection{Problem setting}
\label{sec:set-setting}

We consider problem~\eqref{eq:intro-set-problem}, where $\mathcal C\subset\mathcal E$ is a
nonempty closed set and $f:\mathcal E\to\R$ is continuously differentiable
with a locally Lipschitz gradient, as in
\cref{sec:embedded-setting}.  At $x\in\mathcal C$, the Bouligand tangent
cone, the regular normal cone, and the Mordukhovich (limiting) normal cone
are defined, respectively,
by~\cite[Ch.~6]{rockafellarVariationalAnalysis1998}
\begin{equation}
\begin{aligned}
  \T_{\mathcal C}(x)
  &:=\{v\in\mathcal E\mid\exists\,t_j\downarrow0,\ v_j\to v
       \text{ with } x+t_jv_j\in\mathcal C\},\\
  \widehat{\N}_{\mathcal C}(x)
  &:=\{p\in\mathcal E\mid\ip{p}{v}\le0\ \text{for all }v\in\T_{\mathcal C}(x)\},\\
  \N_{\mathcal C}(x)
  &:=\{p\in\mathcal E\mid\exists\,x_j\in\mathcal C,\ x_j\to x,\
       p_j\in\widehat{\N}_{\mathcal C}(x_j)\text{ with } p_j\to p\}.
\end{aligned}
\label{eq:set-tangent}
\end{equation}
A point $x\in\mathcal C$ is \emph{Bouligand stationary} (\emph{B-stationary})
if $-\nabla f(x)\in\widehat{\N}_{\mathcal C}(x)$, and \emph{Mordukhovich
stationary} (\emph{M-stationary}) if $-\nabla f(x)\in\N_{\mathcal C}(x)$.
Since $\widehat{\N}_{\mathcal C}(x)\subseteq \N_{\mathcal C}(x)$,
B-stationarity implies M-stationarity; both notions coincide with
first-order stationarity ($\grad_{\mathcal C}f(x)=0$) when $\mathcal C$ is a
smooth embedded submanifold.

Following~\cite{schneiderProjectedLowRank2015}, we quantify first-order
stationarity via the measure
\begin{equation}
  \chi(x):=\max_{\substack{v\in\T_{\mathcal C}(x)\\\norm{v}\le1}}
                  -\ip{\nabla f(x)}{v}.
  \label{eq:set-stationarity}
\end{equation}
Since $\T_{\mathcal C}(x)$ is a closed cone containing the origin, the
feasible set in~\eqref{eq:set-stationarity} is nonempty and compact; therefore, the
maximum is attained with $0\le\chi(x)\le\norm{\nabla f(x)}$, and $\chi(x)=0$
if and only if $x$ is B-stationary.  On a smooth embedded submanifold,
$\chi(x)$ reduces to $\norm{\grad_{\mathcal C}f(x)}$.  On a general closed
set, however, an M-stationary point may satisfy $\chi(x)>0$, and
$\chi(x_j)\to0$ along a convergent sequence $x_j\to\bar x$ need not imply
B-stationarity of $\bar x$; \cref{sec:set-convergence} shows that $\bar x$ is
M-stationary.

We choose the search direction by projecting the negative Euclidean gradient
onto the tangent cone:
\begin{equation}
  d(x)\in\mathrm{P}_{\T_{\mathcal C}(x)}(-\nabla f(x)).
  \label{eq:set-direction}
\end{equation}
Since $\T_{\mathcal C}(x)$ is a nonempty closed cone, the metric projection
in~\eqref{eq:set-direction} is nonempty, though generally set-valued.  The
next lemma shows that every selection $d(x)$ is a descent direction whenever
$\chi(x)>0$ and satisfies $\norm{d(x)}=\chi(x)$.

\begin{lemma}
\label[lemma]{lem:set-projection-direction}
For $x\in\mathcal C$, every $d\in\mathrm{P}_{\T_{\mathcal C}(x)}(-\nabla f(x))$
satisfies $-\ip{\nabla f(x)}{d}=\norm{d}^2=\chi(x)^2$.
\end{lemma}
\begin{proof}
Apply~\cite[Prop.~A.6]{levinStationaryBoundedRank2023} with
$K=\T_{\mathcal C}(x)$ and $v=-\nabla f(x)$, and use the definition of
$\chi$ in~\eqref{eq:set-stationarity}.
\end{proof}

\subsection{Constraint curvature: second-order tangent sets}
\label{sec:set-curves}

Following~\cite[Def.~3.28]{bonnansPerturbationAnalysis2000}, the
\emph{second-order tangent set} to $\mathcal C$ at $x\in\mathcal C$ in
the direction $d\in\T_{\mathcal C}(x)$ is defined by
\begin{equation}
  \T^2_{\mathcal C}(x;d)
  :=\bigl\{s\in\mathcal E\mid \exists\,t_j\downarrow0,\;
      \dist(x+t_jd+\tfrac12t_j^2s,\mathcal C)=o(t_j^2)\bigr\}.
  \label{eq:set-second-tangent}
\end{equation}
$\T^2_{\mathcal C}(x;d)$ contains the initial accelerations of all feasible
twice continuously differentiable curves starting at $x$ with initial
velocity $d$.  When $\mathcal C$ is a smooth embedded
submanifold, $\T^2_{\mathcal C}(x;d)$ reduces to the affine subspace
$\II_x(d,d)+\T_x\mathcal C$~\cite[Lem.~6]{yangVariationalDeterminantal2025};
taking its normal element $s=\II_x(d,d)$ recovers the quadratic search
curve~\eqref{eq:embedded-predictor}.

Beyond smooth manifolds, explicit descriptions of $\T^2_{\mathcal C}(x;d)$
are available for structured nonsmooth sets such as low-rank matrix and
tensor varieties~\cite[Table~1]{yangVariationalDeterminantal2025}.
Given $x\in\mathcal C$ and a direction $d(x)\in\T_{\mathcal C}(x)$ for which
$\T^2_{\mathcal C}(x;d(x))$ is nonempty, selecting an acceleration
$s(x)\in\T^2_{\mathcal C}(x;d(x))$ defines the quadratic search curve
\begin{equation}
  \gamma_x(t):=x+td(x)+\frac12t^2s(x).
  \label{eq:set-trial}
\end{equation}

\subsection{Curvilinear search algorithm}
\label{sec:set-acceptance}

The method retains the two-stage search and projection structure of
\cref{sec:embedded-acceptance}.  Since $\mathcal C$ is nonempty and closed,
the metric projection $\mathrm{P}_{\mathcal C}(y)$ is nonempty for all
$y\in\mathcal E$; hence the projection update is well-defined.

By \cref{lem:set-projection-direction}, the stopping criterion
$\norm{d(x_k)}\le\varepsilon$ is equivalent to $\chi(x_k)\le\varepsilon$.  At
$x\in\mathcal C$ with $\chi(x)>0$, a trial step size $t>0$ is accepted with
parameter $\sigma_{\rm A}\in(0,1)$ if it satisfies the ambient Armijo condition
\begin{equation}
  f(\gamma_x(t))\le f(x)-\sigma_{\rm A} t\norm{d(x)}^2,
  \label{eq:set-acceptance}
\end{equation}
after which the next iterate is taken as a metric projection
$x^+\in\mathrm{P}_{\mathcal C}(\gamma_x(t))$.  \Cref{alg:set-search}
summarizes the procedure.

\begin{algorithm}[htbp]
\caption{\ThreeCSearch{} for closed sets}
\label{alg:set-search}
\begin{algorithmic}[1]
\REQUIRE $x_0\in\mathcal C$, $t_{\rm init}>0$, $\beta,\sigma_{\rm A}\in(0,1)$,
  $\varepsilon\ge0$, $\mathtt{maxit}\in\mathbb N\cup\{\infty\}$.
\STATE Set $k\gets 0$ and select $d_0\gets d(x_0)$ from~\eqref{eq:set-direction}.
\WHILE{$k<\mathtt{maxit}$ and $\norm{d_k}>\varepsilon$}
  \STATE Select an acceleration $s_k\in\T^2_{\mathcal C}(x_k;d_k)$
  using~\eqref{eq:set-second-tangent}.
  \STATE Form the quadratic search curve
  $\gamma_k(t)=x_k+td_k+\tfrac12t^2s_k$ from~\eqref{eq:set-trial}.
  \STATE Initialize $t_k\gets t_{\rm init}$.
  \WHILE{$f(\gamma_k(t_k))>f(x_k)-\sigma_{\rm A} t_k\norm{d_k}^2$}
    \STATE Backtrack: $t_k\gets\beta t_k$.
  \ENDWHILE
  \STATE Set the accepted point $y_k\gets\gamma_k(t_k)$.
  \STATE Apply metric projection: take
  $x_{k+1}\in\mathrm{P}_{\mathcal C}(y_k)$.
  \STATE Set $k\gets k+1$ and select $d_k\gets d(x_k)$ from~\eqref{eq:set-direction}.
\ENDWHILE
\ENSURE $x_k$
\end{algorithmic}
\end{algorithm}

\subsection{Convergence and complexity}
\label{sec:set-convergence}

The convergence analysis relies on compactness of the initial sublevel set
together with uniform bounds on the distance to $\mathcal C$ along the tangent path $x+td$
and on the norm of the selected acceleration.

\begin{assumption}[compact sublevel set]
\label[assumption]{ass:set-compactness}
For the initial iterate $x_0\in\mathcal C$, the
sublevel set
\[
  \mathcal K:=\{x\in\mathcal C\mid f(x)\le f(x_0)\}
\]
is compact in $\mathcal E$.
\end{assumption}

\begin{assumption}[uniform curve bounds]
\label[assumption]{ass:set-curve-bounds}
There exist constants $D,M_s\ge0$ and $\bar t>0$ such that, for all
$x\in\mathcal K$ with $\chi(x)>0$, the selected direction $d=d(x)$
from~\eqref{eq:set-direction} and acceleration
$s=s(x)\in\T^2_{\mathcal C}(x;d)$ satisfy:
\begin{enumerate}
  \renewcommand{\theenumi}{\roman{enumi}}
  \renewcommand{\labelenumi}{\textup{(\theenumi)}}
  \item\label{item:set-distance-bound}
    $\dist(x+td,\mathcal C)\le Dt^2\norm{d}^2$ for all $t\in(0,\bar t]$.
  \item\label{item:set-acceleration-bound}
    $\norm{s}\le M_s\norm{d}^2$.
\end{enumerate}
\end{assumption}

\begin{remark}
\label[remark]{rem:set-curve-bounds}
Condition~\textup{(\ref{item:set-distance-bound})} strengthens the
first-order tangency $\dist(x+t_jd,\mathcal C)=o(t_j)$ of
$d\in\T_{\mathcal C}(x)$ to a uniform quadratic bound along $d$ over
$\mathcal K$.  Moreover, condition~\textup{(\ref{item:set-distance-bound})}
alone ensures that $\T^2_{\mathcal C}(x;d)$ is nonempty and contains an
acceleration $s$ satisfying \textup{(\ref{item:set-acceleration-bound})}
with $M_s=2D$.  Indeed, taking $t_j\in(0,\bar t]$ with $t_j\downarrow0$,
$y_j\in\mathrm{P}_{\mathcal C}(x+t_jd)$, and $s_j:=2(y_j-x-t_jd)/t_j^2$
gives $\norm{s_j}=2\dist(x+t_jd,\mathcal C)/t_j^2\le 2D\norm{d}^2$.  By
finite dimensionality of $\mathcal E$, a subsequence satisfies $s_j\to s$
with $\norm{s}\le 2D\norm{d}^2$, and
\[
  \dist(x+t_jd+\tfrac12t_j^2s,\mathcal C)
  \le\tfrac12t_j^2\norm{s-s_j}=o(t_j^2),
\]
which gives $s\in\T^2_{\mathcal C}(x;d)$ by~\eqref{eq:set-second-tangent}.
\end{remark}

The following theorem establishes global convergence and complexity.

\begin{theorem}[global convergence and complexity]
\label[theorem]{thm:set-complexity}
Suppose \cref{ass:set-compactness,ass:set-curve-bounds} hold.  Then there
exists $t_{\max}>0$ such that, for any initial step size $t_{\rm init}\in(0,t_{\max}]$,
\cref{alg:set-search} is well-defined and generates iterates
$(x_k)_{k\ge0}\subset\mathcal K$; moreover, there exist constants
$\underline t>0$ and $C_{\mathrm{d}}\ge0$ such that every accepted step
satisfies
\begin{equation}
  t_k\ge\underline t,\qquad
  f(x_{k+1})\le f(x_k)-\frac{\sigma_{\rm A}}{2}t_k\chi(x_k)^2,
  \label{eq:set-descent}
\end{equation}
and the iterates satisfy
\begin{equation}
  \frac1K\sum_{k=0}^{K-1}\chi(x_k)^2\le\frac{C_{\mathrm{d}}}K
  \qquad\text{for all }K\ge1.
  \label{eq:set-rate}
\end{equation}
In particular, $\chi(x_k)\to0$, and every accumulation point of $(x_k)_{k\ge0}$
is M-stationary.
\end{theorem}
\begin{proof}
By \cref{lem:set-projection-direction} and~\eqref{eq:set-stationarity},
$\ip{\nabla f(x)}{d(x)}=-\norm{d(x)}^2=-\chi(x)^2$ and
$\chi(x)\le\norm{\nabla f(x)}$ for all $x\in\mathcal C$.  By compactness of $\mathcal K$ and continuity of $\nabla f$, the quantities
$R_0:=\max_{x\in\mathcal K}\norm{x}$ and
$B:=\max_{x\in\mathcal K}\norm{\nabla f(x)}$ are finite.  Fix
$x\in\mathcal K$ with $\chi(x)>0$ and write $d=d(x)$ and $s=s(x)$.  With
$J:=1+\tfrac12\bar t M_sB$, the acceleration bound $\norm{s}\le M_s\norm{d}^2$ gives
\[
  \norm{\gamma_x(t)-x}
  \le t\norm{d}+\tfrac12t^2\norm{s}
  \le Jt\chi(x)\le J\bar tB
  \qquad(0<t\le\bar t).
\]
Since $\mathcal C$ is nonempty and closed, $\mathrm{P}_{\mathcal C}(\gamma_x(t))$
is nonempty.  Moreover, since $x\in\mathcal C$, every
$x^+\in\mathrm{P}_{\mathcal C}(\gamma_x(t))$ satisfies
$\norm{x^+-\gamma_x(t)}\le\norm{\gamma_x(t)-x}$ and hence
$\norm{x^+-x}\le 2\norm{\gamma_x(t)-x}\le 2J\bar tB$.  Thus $x$,
$\gamma_x(t)$, and $x^+$ all lie in the compact convex ball
$\mathcal B:=\{z\in\mathcal E\mid\norm{z}\le R_0+2J\bar tB\}$.

Continuity and local Lipschitz continuity of $\nabla f$ yield finite constants
$M_f,L\ge0$ bounding the norm and Lipschitz constant of $\nabla f$ on
$\mathcal B$.  Since $[x,\gamma_x(t)]\subset\mathcal B$, the descent lemma
gives
\begin{equation}
  \begin{aligned}
    f(\gamma_x(t))
    &\le f(x)+\ip{\nabla f(x)}{td+\tfrac12t^2s}+\frac{L}{2}\norm{\gamma_x(t)-x}^2\\
    &\le f(x)-t\chi(x)^2+C_ft^2\chi(x)^2,
  \end{aligned}
  \label{eq:set-ambient-descent}
\end{equation}
where $C_f:=\frac12M_fM_s+\frac12LJ^2$.  Since $y\mapsto\dist(y,\mathcal C)$
is $1$-Lipschitz, the uniform distance and acceleration bounds together
with~\eqref{eq:set-trial} give, for $0<t\le\bar t$,
\[
  \dist(\gamma_x(t),\mathcal C)
  \le \dist(x+td,\mathcal C)+\tfrac12t^2\norm{s}
  \le \widetilde D t^2\chi(x)^2,
\]
where $\widetilde D:=D+\frac{M_s}{2}$.  Integrating $\nabla f$ along
$[\gamma_x(t),x^+]\subset\mathcal B$ then yields, for every
$x^+\in\mathrm{P}_{\mathcal C}(\gamma_x(t))$,
\begin{equation}
  \begin{aligned}
    |f(x^+)-f(\gamma_x(t))|
    &\le M_f\norm{x^+-\gamma_x(t)}\\
    &=M_f\dist(\gamma_x(t),\mathcal C)
      \le M_f\widetilde D t^2\chi(x)^2.
  \end{aligned}
  \label{eq:set-projection-perturbation}
\end{equation}

Choose $t_{\max}\in(0,\bar t]$ such that
$M_f\widetilde D t_{\max}\le\sigma_{\rm A}/2$, and fix $t_{\rm init}\in(0,t_{\max}]$.
Next, choose $t_A\in(0,t_{\rm init}]$ such that $C_ft_A\le1-\sigma_{\rm A}$.  For every
$t\in(0,t_A]$, the ambient descent bound~\eqref{eq:set-ambient-descent} gives
$f(\gamma_x(t))\le f(x)-(1-C_ft)t\chi(x)^2\le f(x)-\sigma_{\rm A}t\chi(x)^2$,
and thus $t$ satisfies the Armijo condition~\eqref{eq:set-acceptance}.
Backtracking from $t_{\rm init}$ therefore terminates with a step size
$t\ge\underline t:=\beta t_A>0$.  At this accepted step $t\le t_{\rm init}$, combining
\eqref{eq:set-acceptance} with the projection perturbation
bound~\eqref{eq:set-projection-perturbation} gives, for every
$x^+\in\mathrm{P}_{\mathcal C}(\gamma_x(t))$,
\[
  f(x^+)
  \le f(x)-(\sigma_{\rm A}-M_f\widetilde D t)t\chi(x)^2
  \le f(x)-\frac{\sigma_{\rm A}}{2}t\chi(x)^2,
\]
since $M_f\widetilde D t\le M_f\widetilde D t_{\rm init}\le\sigma_{\rm A}/2$.

Since $x_0\in\mathcal K$, induction shows that every iterate lies in
$\mathcal K$ and satisfies~\eqref{eq:set-descent}.  Compactness of
$\mathcal K$ gives $\Delta:=f(x_0)-\min_{x\in\mathcal K}f(x)<\infty$.
Summing~\eqref{eq:set-descent} over $k=0,\ldots,K-1$ and using
$t_k\ge\underline t$ yields~\eqref{eq:set-rate} with
$C_{\mathrm{d}}:=2\Delta/(\sigma_{\rm A}\underline t)$.  In particular,
$\sum_{k=0}^\infty\chi(x_k)^2\le C_{\mathrm{d}}<\infty$, and thus $\chi(x_k)\to0$.

Finally, let $z_j:=x_{k_j}\to\bar x$ be any convergent subsequence; since
$\mathcal C$ is closed, $\bar x\in\mathcal C$.  For each $j$ and $t>0$, take
$y_t\in\mathrm{P}_{\mathcal C}(z_j-t\nabla f(z_j))$ and set
$v_t:=(y_t-z_j)/t$.  Since $z_j\in\mathcal C$, we have
$\norm{z_j-t\nabla f(z_j)-y_t}^2\le\norm{z_j-t\nabla f(z_j)-z_j}^2$, which
yields $\norm{v_t}^2\le -2\ip{\nabla f(z_j)}{v_t}$.  Thus $v_t$ is bounded as
$t\downarrow0$ and has an accumulation point $v\in\T_{\mathcal C}(z_j)$,
which satisfies $\norm{v}^2\le -2\ip{\nabla f(z_j)}{v}\le 2\chi(z_j)\norm{v}$
by the definition of $\chi$ in~\eqref{eq:set-stationarity}, hence
$\norm{v}\le 2\chi(z_j)$.  We can therefore choose $t_j\in(0,1/j)$ such that
$\norm{v_{t_j}}\le 2\chi(z_j)+1/j$, and set $y_j:=y_{t_j}=z_j+t_jv_{t_j}$
and $p_j:=-\nabla f(z_j)-v_{t_j}$.  Since
$y_j+t_jp_j=z_j-t_j\nabla f(z_j)$, we have
$y_j\in\mathrm{P}_{\mathcal C}(y_j+t_jp_j)$, hence
$\norm{y-(y_j+t_jp_j)}^2\ge\norm{t_jp_j}^2$, or equivalently
\[
  \ip{p_j}{y-y_j}\le\frac{\norm{y-y_j}^2}{2t_j}
  \qquad\text{for all }y\in\mathcal C,
\]
which gives $p_j\in\widehat{\N}_{\mathcal C}(y_j)$ by~\eqref{eq:set-tangent}.
Since $\chi(z_j)\to0$, we have $v_{t_j}\to0$, hence $y_j\to\bar x$ and, by
continuity of $\nabla f$, $p_j\to-\nabla f(\bar x)$.  By the definition of
$\N_{\mathcal C}$ in~\eqref{eq:set-tangent},
$-\nabla f(\bar x)\in\N_{\mathcal C}(\bar x)$, and thus $\bar x$ is
M-stationary.
\end{proof}

\begin{remark}
This result guarantees only M-stationarity in general since
$\chi$ may fail to be lower semicontinuous on nonsmooth sets.  However, at
any accumulation point $\bar x$ where $\chi$ is lower semicontinuous, any
subsequence $x_{k_j}\to\bar x$ satisfies
$0\le\chi(\bar x)\le\liminf_{j\to\infty}\chi(x_{k_j})=0$, and thus $\bar x$
is B-stationary.
\end{remark}

\subsection{Example: determinantal varieties}
\label{sec:set-bounded-rank}

We now extend the fixed-rank construction of \cref{sec:embedded-fixed-rank} to
the determinantal variety
\[
  \mathcal M_{\le r}=\{X\in\R^{m\times n}\mid\operatorname{rank}(X)\le r\},
  \qquad 1\le r<\min\{m,n\}.
\]

For $X\in\mathcal M_{\le r}$ of rank $q>0$, let $X=U\Sigma V^\top$ be a
compact SVD and let $\bar U:=[U\ U_\perp]\in\R^{m\times m}$ and
$\bar V:=[V\ V_\perp]\in\R^{n\times n}$ be orthogonal completions.
By~\cite[Eq.~(3.5)]{yangVariationalDeterminantal2025}, the Bouligand tangent
cone at $X$ is given by
\begin{equation}
  \T_{\mathcal M_{\le r}}(X)
  =\left\{
    \bar U\begin{bmatrix}A&B\\C&D\end{bmatrix}\bar V^\top
    \;\middle|\;
    \begin{aligned}
      &A\in\R^{q\times q}, B\in\R^{q\times(n-q)}, C\in\R^{(m-q)\times q},\\
      &D\in\R^{(m-q)\times(n-q)},\quad \operatorname{rank}(D)\le r-q
    \end{aligned}
  \right\}.
  \label{eq:set-rank-tangent}
\end{equation}

By~\eqref{eq:set-rank-tangent} and the orthogonal
invariance of the Frobenius norm, a search direction satisfying~\eqref{eq:set-direction}
is given by
\begin{equation}
  d(X)=\bar U\begin{bmatrix}A&B\\C&D\end{bmatrix}\bar V^\top
    \in\mathrm{P}_{\T_{\mathcal M_{\le r}}(X)}(-\nabla f(X)),
  \label{eq:set-rank-direction}
\end{equation}
where $A=-U^\top\nabla f(X)V$, $B=-U^\top\nabla f(X)V_\perp$,
$C=-U_\perp^\top\nabla f(X)V$, and $D$ is a best approximation of rank at most
$r-q$ to $-U_\perp^\top\nabla f(X)V_\perp$, obtained via a truncated SVD.

For a complete characterization of $\T^2_{\mathcal M_{\le r}}(X;d)$, see
\cite[Prop.~1]{yangVariationalDeterminantal2025}.  Motivated by the fixed-rank
acceleration~\eqref{eq:fixed-rank-II}, for any $d\in\T_{\mathcal M_{\le r}}(X)$
with blocks $(A,B,C,D)$ as in~\eqref{eq:set-rank-tangent} (in particular, the
projected-gradient direction~\eqref{eq:set-rank-direction}), we set
\begin{equation}
  s:=\bar U\begin{bmatrix}0&0\\0&2C\Sigma^{-1}B\end{bmatrix}\bar V^\top,
  \label{eq:set-rank-acceleration}
\end{equation}
and form the quadratic search curve~\eqref{eq:set-trial},
\begin{equation}
  \gamma_X(t)=\bar U
  \begin{bmatrix}
    \Sigma+tA&tB\\
    tC&tD+t^2C\Sigma^{-1}B
  \end{bmatrix}\bar V^\top.
  \label{eq:set-rank-trial}
\end{equation}
On the top-rank stratum $q=r$, we have $D=0$ and~\eqref{eq:set-rank-trial}
recovers~\eqref{eq:fixed-rank-predictor}; at lower positive ranks $0<q<r$,
the block $D$ permits motion into higher-rank strata.  In the zero-rank case
$X=0$, the tangent cone is $\mathcal M_{\le r}$ itself; choosing
$d\in\mathrm{P}_{\mathcal M_{\le r}}(-\nabla f(0))$ and $s=0$ yields the
feasible ray $\gamma_X(t)=td$ for $t\ge0$.  At every accepted point, metric
projection onto $\mathcal M_{\le r}$ is given by a rank-at-most-$r$ truncated
SVD.

Since $\mathcal M_{\le r}$ is nonsmooth at every lower-rank point $0<q<r$,
the cubic estimate of
\cref{lem:embedded-uniform-cubic-deviation} does not apply there.  The next
proposition verifies that $s\in\T^2_{\mathcal M_{\le r}}(X;d)$ and shows
that~\eqref{eq:set-rank-trial} tracks $\mathcal M_{\le r}$ to cubic order
$O(t^3)$ on every positive-rank stratum, along with an explicit acceleration
bound.

\begin{proposition}
\label[proposition]{prop:set-rank-cubic}
Let $X\in\mathcal M_{\le r}$ have rank $q>0$, and let
$d\in\T_{\mathcal M_{\le r}}(X)$ be decomposed as
in~\eqref{eq:set-rank-tangent}.  Then the acceleration $s$
in~\eqref{eq:set-rank-acceleration} belongs to
$\T^2_{\mathcal M_{\le r}}(X;d)$, and together with the quadratic search curve
$\gamma_X$ in~\eqref{eq:set-rank-trial} satisfies, for all $t\ge0$ with
$t\normF{d}\le\sigma_{\min}(X)/2$,
\begin{equation}
  \dist(\gamma_X(t),\mathcal M_{\le r})
       \le\frac{1}{\sigma_{\min}(X)^2}t^3\normF{d}^3,
  \qquad \normF{s}\le\frac{1}{\sigma_{\min}(X)}\normF{d}^2.
  \label{eq:set-rank-cubic}
\end{equation}
\end{proposition}
\begin{proof}
Write $\sigma:=\sigma_{\min}(X)$ and $H:=\Sigma+tA$.  By orthogonal invariance
of the Frobenius norm,
$\normF{d}^2=\normF{A}^2+\normF{B}^2+\normF{C}^2+\normF{D}^2$, which gives
$\normop{A}\le\normF{d}$ and
$2\normF{C}\normF{B}\le\normF{C}^2+\normF{B}^2\le\normF{d}^2$.  For
$t\normF{d}\le\sigma/2$, we have
$\sigma_q(H)\ge\sigma_q(\Sigma)-t\normop{A}\ge\sigma-t\normF{d}\ge\sigma/2>0$;
hence $H$ is invertible with $\normop{H^{-1}}\le 2/\sigma$, and we may define
the comparison matrix
\[
  R_X(t):=\bar U\begin{bmatrix}
    H & tB\\
    tC & tD+t^2CH^{-1}B
  \end{bmatrix}\bar V^\top.
\]
Since the Schur complement of $H$ in this block matrix is $tD$, we have
$\operatorname{rank}(R_X(t))=q+\operatorname{rank}(tD)\le r$, and thus
$R_X(t)\in\mathcal M_{\le r}$.

Since $\gamma_X(t)$ in~\eqref{eq:set-rank-trial} and $R_X(t)$ differ only in
their lower-right block, the identity $\Sigma^{-1}-H^{-1}=t\Sigma^{-1}AH^{-1}$
and orthogonal invariance of $\normF{\cdot}$ yield
\begin{align*}
  \dist(\gamma_X(t),\mathcal M_{\le r})
  &\le\normF{\gamma_X(t)-R_X(t)}
   =t^3\normF{C\Sigma^{-1}AH^{-1}B}\\*
  &\le t^3\normF{C}\normop{\Sigma^{-1}}
          \normop{A}\normop{H^{-1}}\normF{B}
   \le\frac{1}{\sigma^2}t^3\normF{d}^3,
\end{align*}
where the last inequality uses $\normop{\Sigma^{-1}}=1/\sigma$,
$\normop{H^{-1}}\le 2/\sigma$, $\normop{A}\le\normF{d}$, and
$2\normF{C}\normF{B}\le\normF{d}^2$.  Similarly,
\eqref{eq:set-rank-acceleration} gives
$\normF{s}\le 2\normF{C}\normop{\Sigma^{-1}}\normF{B}\allowbreak\le\normF{d}^2/\sigma$.
Finally, since the distance bound in~\eqref{eq:set-rank-cubic} is $o(t^2)$ as
$t\downarrow0$, \eqref{eq:set-second-tangent} yields
$s\in\T^2_{\mathcal M_{\le r}}(X;d)$.
\end{proof}

Combining this estimate with the convergence analysis of
\cref{thm:set-complexity} yields the following convergence guarantee.  Its
proof involves two main steps: verifying the curve bounds in
\cref{ass:set-curve-bounds} along the iterates, and strengthening the
M-stationarity conclusion of \cref{thm:set-complexity} to B-stationarity.

\begin{corollary}
\label[corollary]{cor:bounded-rank-specialization}
Suppose \cref{ass:set-compactness} holds for $\mathcal C=\mathcal M_{\le r}$,
and consider \cref{alg:set-search} on $\mathcal M_{\le r}$ with the search
curve~\eqref{eq:set-rank-trial} for $X\ne0$
and metric projection by rank-at-most-$r$ truncated SVD.  Given
$\underline{\sigma}>0$, if the initial step size $t_{\rm init}>0$ is sufficiently small
and the generated sequence $(X_k)_{k\ge0}$ satisfies
\begin{equation}
  \sigma_{\min}(X_k)\ge\underline{\sigma}
  \qquad\text{for all }k\text{ with }X_k\ne0,
  \label{eq:set-rank-spectral-bound}
\end{equation}
then all iterates lie in $\mathcal K$, $\chi(X_k)\to0$,
\[
  \frac1K\sum_{k=0}^{K-1}\chi(X_k)^2=O(K^{-1}),
\]
and every accumulation point of $(X_k)_{k\ge0}$ is B-stationary.
\end{corollary}
\begin{proof}
Set $B=\max_{X\in\mathcal K}\normF{\nabla f(X)}<\infty$, and choose
$\bar t>0$ such that $B\bar t\le\underline{\sigma}/2$.  At any iterate
$X_k\in\mathcal K$, \cref{lem:set-projection-direction}
and~\eqref{eq:set-stationarity} give $\normF{d_k}=\chi(X_k)\le B$, and thus
$t\normF{d_k}\le\underline{\sigma}/2$ for all $t\in(0,\bar t]$.  If $X_k\ne0$,
then $t\normF{d_k}\le\sigma_{\min}(X_k)/2$
by~\eqref{eq:set-rank-spectral-bound}; \cref{prop:set-rank-cubic} therefore
gives $\normF{s_k}\le(1/\underline{\sigma})\normF{d_k}^2$ and, for all
$t\in(0,\bar t]$,
\begin{align*}
  \dist(X_k+td_k,\mathcal M_{\le r})
  &\le\dist(\gamma_k(t),\mathcal M_{\le r})+\frac12t^2\normF{s_k}\\
  &\le\frac{1}{\underline{\sigma}^2}t^3\normF{d_k}^3
      +\frac{1}{2\underline{\sigma}}t^2\normF{d_k}^2
   \le\frac{1}{\underline{\sigma}}t^2\normF{d_k}^2,
\end{align*}
where the first inequality uses the $1$-Lipschitz property of
$Y\mapsto\dist(Y,\mathcal M_{\le r})$ with~\eqref{eq:set-trial}, and the last
uses $t\normF{d_k}\le\underline{\sigma}/2$.  At $X_k=0$, both bounds hold
trivially since $s_k=0$ and $X_k+td_k=td_k\in\mathcal M_{\le r}$.  Thus
\cref{ass:set-curve-bounds} holds at every iterate in $\mathcal K$ with
$D=M_s=1/\underline{\sigma}$ and $\bar t$.  Since the proof of
\cref{thm:set-complexity} uses this assumption only at the
iterates, its argument applies directly: for any sufficiently small $t_{\rm init}>0$,
all iterates lie in $\mathcal K$ and satisfy~\eqref{eq:set-rate}, which
implies $\chi(X_k)\to0$.

Now consider any convergent subsequence $X_{k_j}\to\bar X$, and set
$q:=\operatorname{rank}(\bar X)$.  Then $\bar X\in\mathcal K$ and
$\chi(X_{k_j})\to0$.  Since singular values depend continuously on $X$ and
every nonzero singular value of $X_{k_j}$ is at least $\underline{\sigma}$
by~\eqref{eq:set-rank-spectral-bound}, we have $\operatorname{rank}(X_{k_j})=q$
for all sufficiently large $j$.  If $q=r$, then $\mathcal M_{\le r}$ coincides
with $\mathcal M_r$ near $\bar X$, and continuity of
$\chi(X)=\normF{\grad_{\mathcal M_r}f(X)}$ on $\mathcal M_r$ gives
$\chi(\bar X)=0$.  If $q<r$, then for all sufficiently large $j$, every
unit-norm rank-one matrix $uv^\top$ satisfies
$\operatorname{rank}(X_{k_j}+tuv^\top)\le q+1\le r$ for all $t\ge0$ and
therefore lies in $\T_{\mathcal M_{\le r}}(X_{k_j})$; hence
\eqref{eq:set-stationarity} gives
$\normop{\nabla f(X_{k_j})}\le\chi(X_{k_j})$, and letting $j\to\infty$ yields
$\nabla f(\bar X)=0$.  In either case, $\chi(\bar X)=0$, and thus $\bar X$ is
B-stationary.
\end{proof}

Computationally, as in \cref{sec:embedded-fixed-rank},
we can maintain $\gamma_X(t)$ in terms of low-rank factors
and compute $\widehat C:=U_\perp C$ and $\widehat B:=V_\perp B^\top$
without constructing $U_\perp$ or $V_\perp$.
To account for the additional term $tD$
in~\eqref{eq:set-rank-trial}, we compute the compact SVD
$\widehat D:=U_\perp D V_\perp^\top=U_d\Sigma_d V_d^\top$ from the leading
$r-q$ singular vectors of $-\nabla f(X)-(UA+\widehat C)V^\top-U\widehat B^\top$.
The factors are empty when $D=0$.  Let $Q_L$ and $Q_R$ be
orthonormal bases for the column spaces of $[\widehat C\ U_d]$ and
$[\widehat B\ V_d]$, respectively.  With
$M_C:=Q_L^\top\widehat C$, $M_B:=\widehat B^\top Q_R$, and
$M_D:=Q_L^\top\widehat D Q_R$, the search curve~\eqref{eq:set-rank-trial}
admits the low-rank representation
\[
  \gamma_X(t)
  =[U\ Q_L]
  \begin{bmatrix}
    \Sigma+tA & tM_B\\
    tM_C & tM_D+t^2M_C\Sigma^{-1}M_B
  \end{bmatrix}
  [V\ Q_R]^\top.
\]
The orthonormal bases $[U\ Q_L]$ and $[V\ Q_R]$ each have at most
\mbox{$2q\!+\!\operatorname{rank}(D)\!\le\!2r$} columns.  The bases and the coefficients
of the core matrix remain fixed throughout backtracking.
Once a step size is accepted, the metric projection requires $O(r^3)$
flops for the truncated SVD of the core matrix and $O((m+n)r^2)$ flops for
updating the singular vectors.

\raggedbottom
\section{Numerical experiments}
\label{sec:numerical-experiments}

We evaluate \ThreeCSearch{} on three matrix optimization problems. On each instance, all methods start from the same initial matrix $X_0$ and use
backtracking from $t_{\rm init}=1$ with Armijo parameter $\sigma_{\rm A}=10^{-4}$ and
reduction factor $\beta=1/2$.  In the summary tables, \emph{Time} reports wall-clock solver
time, \emph{Iter.}\ the number of iterations, \emph{Rejected trials} the
number of backtracking rejections, \emph{Mean step} the average accepted step
size, and \emph{Projections} the number of retractions or metric
projections.

All experiments are performed on a workstation with two Intel(R) Xeon(R) Processors Gold 6330 (at 2.00GHz$\times$28, 42M Cache) and 512GB of RAM under Ubuntu 22.04.3. All runs use Python 3.11.15. The code that produced the results is available at \url{https://github.com/XinhuiXiong/3C-Search}.

\subsection[Orthogonal Procrustes problem]{Orthogonal Procrustes problem}

We consider the orthogonal Procrustes
problem~\cite{schonemannOrthogonalProcrustes1966,oviedoWeightedProcrustes2024}
\[
  \begin{aligned}
    \min_{X\in\R^{n\times p}}\quad & f(X):=\frac12\normF{A(X-X_\star)}^2 \\
    \subjectto\quad & X^\top X = I_p,
  \end{aligned}
\]
where $(n,p)=(4096,128)$, $A=\Diag(\sqrt{w_1},\ldots,\sqrt{w_n})$, and the
weights $w_i$ are geometrically spaced between $2/\kappa$ and $2$ with
$\kappa=100$.  Both $X_\star$ and $X_0$ are generated independently via QR
factorizations of Gaussian matrices.

We compare \ThreeCSearch{}, its straight-path variant \ThreeCSearch{}
($A_k=0$) from \cref{prop:general-bounded-defect},
Landing~\cite{ablinInfeasibleDeterministicStochastic2024,SiMalickLanding2026},
and RGD with the polar retraction computed via a thin SVD.  All four methods use the tangent direction $d(X)$
from~\eqref{eq:relative-gradient}, which coincides on $\St(p,n)$ with the
negative Riemannian gradient under the canonical
metric (see~\cite{gaoOptimizationFlowsLanding2022}); hence $\normF{d(X)}$ serves as a stationarity measure alongside the infeasibility measure $\normF{X^\top X-I_p}$.
\ThreeCSearch{} implements \cref{alg:general-curvilinear} with the
acceleration~\eqref{eq:approx-II} and the polynomial infeasibility-reduction
map $\mathcal Q_3$ in~\eqref{eq:stiefel-reduction-map};
setting $A_k=0$ replaces the quadratic curve by the straight trial path
$X_k+t\,d(X_k)$.  Landing uses the direction
$d(X)-\lambda X(X^\top X-I_p)$ with $\lambda=2.5$.  Both \ThreeCSearch{}
variants use exact-penalty backtracking~\eqref{eq:general-armijo} with
$\rho=10$ and $\delta=1/2$.  For Landing, we use the same parameters and
replace $\normF{d(X)}^2$ in~\eqref{eq:general-armijo} by
$\normF{d(X)}^2+h(X)^2$ (cf.~\cite[Prop.~3.6]{SiMalickLanding2026}).  All
four methods terminate when $\normF{d(X_k)}/\normF{d(X_0)}\le10^{-6}$ and
$\normF{X_k^\top X_k-I_p}\le10^{-10}$.

\begin{figure}[htbp]
\centering
\begin{minipage}[t]{0.49\linewidth}
\centering
\includegraphics[width=\linewidth]{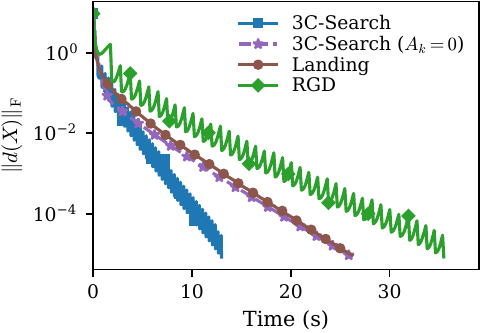}
\end{minipage}\hfill
\begin{minipage}[t]{0.49\linewidth}
\centering
\includegraphics[width=\linewidth]{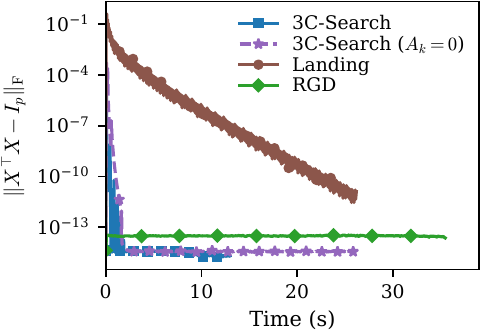}
\end{minipage}
\caption{Numerical comparison versus solver time on the orthogonal Procrustes problem.  Left: stationarity measure; right:
infeasibility measure.  Markers are placed every 50~iterations.}
\label{fig:exp-stiefel}
\end{figure}

\Cref{tab:exp-stiefel-statistics,fig:exp-stiefel} summarize the results.  All
four methods reach the stopping tolerance.  \ThreeCSearch{} achieves nearly
the same iteration count, number of rejected trials, and average step size as RGD, while avoiding all retractions and attaining the
shortest runtime among all methods.  By contrast, removing the curvature term
($A_k=0$) or backtracking along the straight Landing direction incurs
substantially more rejected trials, smaller step sizes, and higher iteration
counts and runtimes.  Moreover, \cref{fig:exp-stiefel} (right) shows that the infeasibility of both
\ThreeCSearch{} variants rapidly drops to near machine precision via the
infeasibility-reduction map, matching RGD and decaying much faster than in
Landing.

\begin{table}[htbp]
\caption{Computational statistics for the orthogonal Procrustes
problem.}
\label{tab:exp-stiefel-statistics}
\centering\small
\setlength{\tabcolsep}{4pt}
\begin{tabular}{lccccc}
\toprule
Method & Time (s) & Iter. & Rejected trials & Mean step & Projections \\
\midrule
\ThreeCSearch{} & 12.989 & 447 & 41 & 0.9541 & 0 \\
\ThreeCSearch{} ($A_k=0$) & 25.864 & 800 & 762 & 0.5255 & 0 \\
Landing & 26.195 & 889 & 1068 & 0.4729 & 0 \\
RGD & 35.482 & 445 & 38 & 0.9573 & 483 \\
\bottomrule
\end{tabular}
\end{table}

\FloatBarrier
\subsection{Weighted fixed-rank approximation}

We next consider weighted fixed-rank matrix
approximation~\cite{srebroWeightedLowRank2003,mantonWeightedLowRank2003} on
$\mathcal M_r$,
\[
  \min_{X\in\mathcal M_r}\;
  f(X):=\frac12\sum_{i,j}W_{ij}(X_{ij}-D_{ij})^2,
\]
where $(m,n,r)=(1152,960,192)$ and $W_{ij}=a_i b_{ij}>0$ with row weights $a_i$
geometrically spaced from $1$ to $40$ and independent $b_{ij}$ uniform on
$[0.5,1.5]$.  The target $D\in\R^{m\times n}$ has full column rank with random
orthonormal singular vectors (via QR factorizations of Gaussian matrices), its
leading $r$ singular values geometrically spaced from $1$ to $0.1$, and the
remaining $n-r$ from $0.05$ to $0.005$.  The initial point $X_0\in\mathcal M_r$
is formed by perturbing the leading left and right singular vectors of $D$ with
independent Gaussian noise of standard deviations $0.015/\sqrt m$ and
$0.015/\sqrt n$, respectively, orthonormalizing each factor via QR with
positive diagonal entries in $R$, and
scaling each leading singular value by an independent uniform factor in
$[0.98,1.02]$.

We compare \ThreeCSearch{} against RGD using the same Riemannian gradient and
the truncated-SVD
retraction~\cite{vandereyckenLowRankCompletion2013,boumalIntroductionOptimizationSmooth2023b}.
\ThreeCSearch{} implements \cref{alg:embedded-search} with the
direction~\eqref{eq:fixed-rank-gradient}, the search
curve~\eqref{eq:fixed-rank-predictor}, and rank-$r$ truncated-SVD metric
projection using the low-rank representation of
\cref{sec:embedded-fixed-rank}.  Both methods terminate when
$\normF{\grad_{\mathcal M_r}f(X_k)}/\normF{\grad_{\mathcal M_r}f(X_0)}\le10^{-5}$.

\begin{figure}[htbp]
\centering
\begin{minipage}[t]{0.49\linewidth}
\centering
\includegraphics[width=\linewidth]{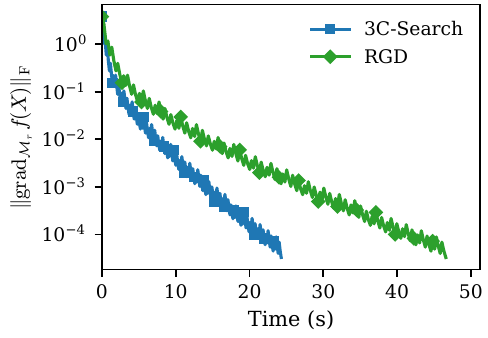}
\end{minipage}\hfill
\begin{minipage}[t]{0.49\linewidth}
\centering
\includegraphics[width=\linewidth]{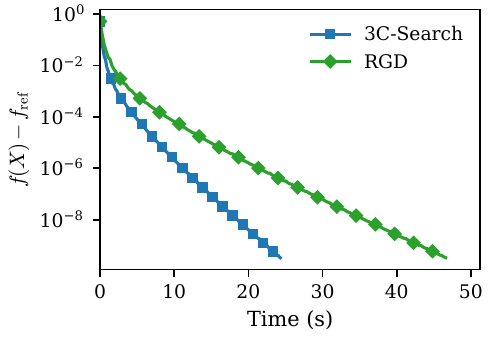}
\end{minipage}
\caption{Numerical comparison versus solver time for weighted fixed-rank
approximation.  Left: Riemannian gradient norm; right: objective gap.
Markers are placed every 10~iterations.}
\label{fig:exp-fixed-rank}
\end{figure}

\Cref{tab:exp-fixed-rank-statistics,fig:exp-fixed-rank} summarize the results.
Both methods reach the stopping tolerance with the same iteration count,
number of rejected trials, and average step size, confirming that the ambient
quadratic curve closely tracks the retraction-based line search.  Since RGD
applies a truncated-SVD retraction at every trial whereas \ThreeCSearch{}
projects only once per accepted step, \ThreeCSearch{} eliminates the
projections on all rejected trials and reduces the total solver time by nearly
half.  Accordingly, \cref{fig:exp-fixed-rank} shows substantially faster decay of
both the Riemannian gradient norm and the objective gap
$f(X_k)-f_{\mathrm{ref}}$ over solver time, where $f_{\mathrm{ref}}$ is
computed by running RGD to a tighter relative gradient tolerance of $10^{-8}$.

\begin{table}[htbp]
\caption{Computational statistics for the weighted fixed-rank approximation
problem.}
\label{tab:exp-fixed-rank-statistics}
\centering\small
\setlength{\tabcolsep}{4pt}
\begin{tabular}{lccccc}
\toprule
Method & Time (s) & Iter. & Rejected trials & Mean step & Projections \\
\midrule
\ThreeCSearch{} & 24.286 & 177 & 819 & 0.04290 & 177 \\
RGD & 46.599 & 177 & 819 & 0.04290 & 996 \\
\bottomrule
\end{tabular}
\end{table}

\FloatBarrier
\subsection{Weighted bounded-rank approximation}

Finally, we consider penalized structured low-rank
approximation~\cite{ishtevaStructuredLowRank2014} over
$\mathcal C=\mathcal M_{\le r}\subset\R^{n\times n}$ with a quadratic penalty on the
skew-symmetric part of $X$,
\[
  \min_{X\in\mathcal M_{\le r}}\;
  f(X):=\frac12\sum_{i,j}W_{ij}(X_{ij}-D_{ij})^2
     +\frac{\lambda}{2}\normF{\myskew(X)}^2,
\]
where $(n,r)=(1024,256)$, $\lambda=80$, and $W_{ij}=a_i a_j b_{ij}>0$ with
$a_i$ geometrically spaced from $1$ to $\sqrt{60}$ and
$b_{ij}=(\xi_{ij}+\xi_{ji})/2$ for independent $\xi_{ij}$ uniform on
$[0.8,1.2]$.  The symmetric rank-$r$ target $D=U_\star\Sigma_\star U_\star^\top$
has a random orthonormal factor $U_\star$ (via a QR factorization of a Gaussian
matrix) and $r$ positive singular values drawn independently and uniformly from $[0.9,1.1]$,
yielding the optimal value $f_\star=f(D)=0$.
The initial point is $X_0=0$ (cf.~\cite[p.~642]{schneiderProjectedLowRank2015}).

We compare \ThreeCSearch{} against projected projected-gradient descent ($\mathrm{P}^2\mathrm{GD}$)~\cite[Alg.~3]{schneiderProjectedLowRank2015} and retraction-free descent (RFD)~\cite[Alg.~4]{schneiderProjectedLowRank2015}.
\ThreeCSearch{} implements \cref{alg:set-search} using the construction of
\cref{sec:set-bounded-rank}.  Both \ThreeCSearch{} and $\mathrm{P}^2\mathrm{GD}$
preserve symmetry and
compute the metric projection onto $\mathcal M_{\le r}$ by retaining the $r$
eigenvalues of largest magnitude (with signs) of the small symmetric core matrix.
By contrast, RFD searches along a one-sided feasible path that can introduce
skew-symmetric components.  All three methods terminate
when $\chi(X_k)/\chi(X_0)\le10^{-5}$, where $\chi$ is defined
in~\eqref{eq:set-stationarity}.

\begin{figure}[htbp]
\centering
\begin{minipage}[t]{0.49\linewidth}
\centering
\includegraphics[width=\linewidth]{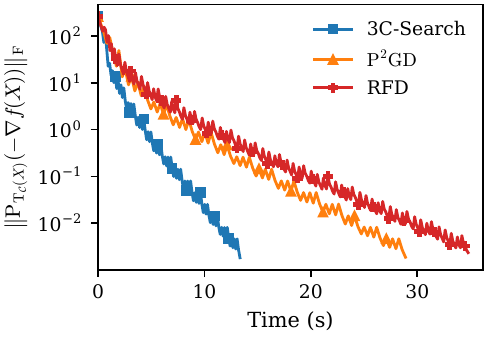}
\end{minipage}\hfill
\begin{minipage}[t]{0.49\linewidth}
\centering
\includegraphics[width=\linewidth]{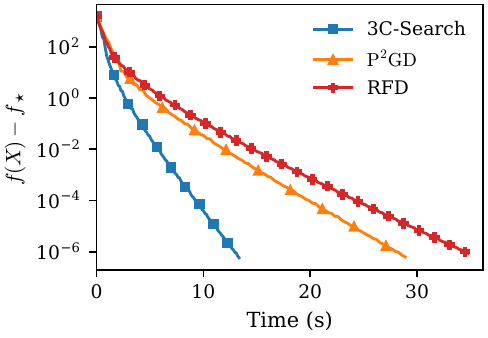}
\end{minipage}
\caption{Numerical comparison versus solver time for weighted bounded-rank
approximation.  Left: projected-gradient norm; right:
objective gap.  Markers are placed every 10~iterations.}
\label{fig:exp-bounded-rank}
\end{figure}

\Cref{tab:exp-bounded-rank-statistics,fig:exp-bounded-rank} summarize the
results.  All three methods reach rank $r$ in the first iteration and remain
at rank $r$ thereafter.  \ThreeCSearch{} achieves nearly the same iteration count, number of rejected
trials, and average step size as $\mathrm{P}^2\mathrm{GD}$, while projecting
only once per accepted step and cutting the solver time by more than half.
By contrast, RFD takes substantially smaller steps on average and incurs many
more iterations and rejected trials, resulting in the longest runtime despite
performing no metric projections.  Accordingly, \cref{fig:exp-bounded-rank}
shows that \ThreeCSearch{} achieves the fastest decay of both $\chi(X_k)$ and
the objective gap over solver time, followed by $\mathrm{P}^2\mathrm{GD}$ and
RFD.

\begin{table}[htbp]
\caption{Computational statistics for the weighted bounded-rank approximation
problem.}
\label{tab:exp-bounded-rank-statistics}
\centering\small
\setlength{\tabcolsep}{4pt}
\begin{tabular}{lccccc}
\toprule
Method & Time (s) & Iter. & Rejected trials & Mean step & Projections \\
\midrule
\ThreeCSearch{} & 13.340 & 98 & 449 & 0.04432 & 98 \\
$\mathrm{P}^2\mathrm{GD}$ & 28.888 & 96 & 439 & 0.04492 & 535 \\
RFD & 34.774 & 242 & 1388 & 0.01976 & 0 \\
\bottomrule
\end{tabular}
\end{table}

\FloatBarrier

\section{Conclusions and perspectives}
\label{sec:conclusion}

By encoding constraint second derivatives, the second fundamental form, and
second-order tangent sets into a single ambient quadratic search rule,
\ThreeCSearch{} tracks local constraint geometry more closely than straight
tangent paths and removes projections and retractions from backtracking across
regular equality constraints, smooth embedded submanifolds, and general closed
sets.  We establish global convergence and an $O(K^{-1/2})$ best-iterate rate for
the norm of the relative descent direction under equality constraints, the
Riemannian gradient norm on embedded submanifolds, and the
projected-gradient norm on closed sets.  For equality
constraints, the curvature acceleration improves the best-iterate
infeasibility rate to $O(K^{-3/2})$ with a gradient step and $O(K^{-3})$ with
a Gauss--Newton step.
Numerical experiments on orthogonality constraints,
fixed-rank manifolds, and determinantal varieties confirm that \ThreeCSearch{}
achieves iteration counts comparable to those of retraction- and
projection-based methods at a substantially lower runtime.

Several directions merit further study.  First, since our B-stationarity
guarantee on determinantal varieties requires a uniform positive lower bound on
the smallest nonzero singular values, combining \ThreeCSearch{} with
rank-reduction mechanisms to handle rank drops in the limit remains open.
Second, constructing factorization-free higher-order infeasibility-reduction
maps beyond orthogonality constraints would widen the practical scope of the
equality-constrained formulation.  Third, since this work relies on first-order search directions, incorporating
objective curvature through Newton-type or quasi-Newton directions is a
natural next step to handle ill-conditioning and achieve faster local
convergence.

\appendix
\section{Examples for regular equality constraints}
\label{app:beyond-stiefel}

This appendix verifies the constraint regularity condition of
\cref{ass:general-licq}, the relative descent condition of
\cref{ass:general-relative-descent}, and the curvature condition of
\cref{ass:general-approx-curvature} for each of the four constraint families
in \cref{tab:beyond-stiefel-II}.  Since the safe region $\mathcal S_\delta$
is unbounded for the noncompact cases below (indefinite and symplectic
generalized quadratic constraints, as well as $\mathrm{SL}(n)$), we first note
how the convergence analysis localizes to a bounded subset $\mathcal D$.

\begin{remark}
\label[remark]{rem:general-unbounded-localization}
The equality-constrained analysis extends to an unbounded safe region
$\mathcal S_\delta$ whenever $h(x_0)=0$ and the sublevel set
$\mathcal K_0:=\{x\in\mathcal S_\delta\mid f(x)\le f(x_0)\}$ is bounded, with
$\mathcal K_0\subset\{\norm{x}\le R_0\}$.  Fix $R>R_0$ and set
$\mathcal D:=\mathcal S_\delta\cap\{\norm{x}\le R\}$, on which the
bounded-gradient condition holds automatically.  If \cref{ass:general-objective} holds on $\mathcal E$ and the remaining
assumptions hold on $\mathcal D$ (with $\mathcal Q$ satisfying its bounds for
all inputs $z\in\mathcal D$), then
\cref{prop:general-backtracking} holds for all $x\in\mathcal K_0$ with
$h(x)\le\bar\delta$, and \cref{thm:general-globalization} remains valid for
sufficiently small $t_{\rm init}>0$.  Indeed, by induction, all iterates remain
in $\mathcal K_0$ and all trial segments remain in $\mathcal D$: taking
$t_{\rm init}$ small enough ensures $\norm{\gamma_x(t)-x}\le R-R_0$ on
$\mathcal D$, while \cref{lem:general-restoration-transfer} (which applies to
$y_k\in\mathcal D$ by the global $L_f$-smoothness of $f$) and the contraction
of $\mathcal Q$ yield $h(x_{k+1})\le q\delta\le\bar\delta<\delta$ and
$f(x_{k+1})\le\Phi_\rho(x_{k+1})\le\Phi_\rho(x_0)=f(x_0)$, hence
$x_{k+1}\in\mathcal K_0$.
\end{remark}

\subsection{Generalized quadratic constraints}

Let $P\in\R^{p\times p}$ and $Q\in\R^{n\times n}$ be nonsingular matrices with
$P^\top=\varrho P$ and $Q^\top=\varrho Q$ ($\varrho\in\{+1,-1\}$), and consider
$c(X)=X^\top QX-P$ on $\mathcal E=\R^{n\times p}$ and
$\mathcal F=\{Z\in\R^{p\times p}\mid Z^\top=\varrho Z\}$.  This family
unifies the generalized Stiefel
($P,Q\succ0$)~\cite{satoCholeskyQR2019,varyOptimizationRetractionRandom2024},
indefinite Stiefel ($\varrho=+1$, $Q$
indefinite)~\cite{tiepRiemannianGradientIndefinite2026}, and symplectic Stiefel ($\varrho=-1$, $P=J_p$ and $Q=J_n$ for even $p,n$,
where $J_{2m}:=\begin{bsmallmatrix}0&I_m\\-I_m&0\end{bsmallmatrix}$)~\cite{gaoSymplecticEuclidean2021} manifolds, which are closed
embedded submanifolds and compact if and only if $P$ and $Q$ are definite of
the same sign~\cite[Sec.~3]{pengGeneralizedQuadratic2026}.  Direct
differentiation yields, for all $U,V\in\R^{n\times p}$ and
$\Lambda\in\mathcal F$,
\[
  \mathrm{D}c(X)[V]=X^\top QV+V^\top QX,
  \quad
  \mathrm{D}c(X)^*\Lambda=2Q^\top X\Lambda,
  \quad
  \mathrm{D}^2c(X)[U,V]=U^\top QV+V^\top QU.
\]

We first verify constraint regularity.  Fix $0<\delta<\sigma_{\min}(P)$ and
any $R>0$, and consider the compact subset
$\mathcal D:=\mathcal S_\delta\cap\{X\in\R^{n\times p}\mid\normop{X}\le R\}$.
For every $X\in\mathcal S_\delta$, the matrix $M:=X^\top QX$ satisfies
$\normop{M-P}\le\normF{c(X)}\le\delta<\sigma_{\min}(P)$ and is therefore
nonsingular.  If $\mathrm{D}c(X)^*\Lambda=2Q^\top X\Lambda=0$, left-multiplying
by $X^\top$ and using $Q^\top=\varrho Q$ gives $2\varrho M\Lambda=0$, and hence
$\Lambda=0$.  Thus LICQ holds throughout $\mathcal S_\delta$, and since $c$
is smooth on the compact set $\mathcal D$, constraint regularity holds on
$\mathcal D$ (with $L_{c,2}=0$).  When $P$ and $Q$ are definite of the same
sign, every $X\in\mathcal S_\delta$ satisfies
$\sigma_{\min}(Q)\normop{X}^2\le\normop{X^\top QX}\le\normop{P}+\delta$;
hence $\mathcal S_\delta$ is already compact with
$\normop{X}\le\sqrt{(\normop{P}+\delta)/\sigma_{\min}(Q)}$.

Next, we verify the relative descent condition for $d(X):=-2KQ^\top X$, where
$G:=\nabla f(X)$ and $K:=\tfrac12(GX^\top Q-QXG^\top)$.  Since
$(GX^\top Q)^\top=\varrho QXG^\top$, $K$ is the Frobenius-orthogonal projection
of $GX^\top Q$ onto $\{Z\in\R^{n\times n}\mid Z^\top=-\varrho Z\}$ (reducing to
$\myskew(GX^\top Q)$ for $\varrho=+1$ and $\sym(GX^\top Q)$ for $\varrho=-1$),
and hence $K^\top=-\varrho K$ and $\ip{GX^\top Q}{K}=\normF{K}^2$.  Therefore,
\[
  \mathrm{D}c(X)[d]=-2X^\top Q(\varrho K+K^\top)QX=0,
  \qquad
  \mathrm{D}f(X)[d]=-2\ip{GX^\top Q}{K}=-2\normF{K}^2.
\]
For $X\in\mathcal D$, we have $\normop{Q^\top X}\le R\normop{Q}$, which yields
\[
  \normF{d}^2
  =4\normF{KQ^\top X}^2
  \le 4R^2\normop{Q}^2\normF{K}^2
  =-2R^2\normop{Q}^2\,\mathrm{D}f(X)[d],
\]
verifying~\eqref{eq:general-gradient-conditions} on $\mathcal D$ with
$\mu_d=(2R^2\normop{Q}^2)^{-1}$.

For stationarity equivalence at a feasible point ($X^\top QX=P$), the descent
identity and direction formula above give $d(X)=0$ if and only if $K=0$.  If
$K=0$, then $GX^\top Q=QXG^\top$; right-multiplying by $X$ and using
$X^\top QX=P$ yields $GP=QXG^\top X$, and hence $G=QXL$ with
$L:=G^\top XP^{-1}$.  Substituting $G=QXL$ into $GX^\top Q=QXG^\top$ and using
$Q^\top=\varrho Q$ gives
\[
  QX(L-\varrho L^\top)X^\top Q=0.
\]
Since $X^\top(QX)=(X^\top Q)X=P$ is nonsingular, $QX$ has full column rank and
$X^\top Q$ has full row rank; hence $L=\varrho L^\top$, i.e., $L\in\mathcal F$.
Conversely, if $G=QXL$ with $L\in\mathcal F$, then
$(GX^\top Q)^\top=(QXLX^\top Q)^\top=Q^\top XL^\top X^\top Q^\top
=\varrho QXLX^\top Q=\varrho GX^\top Q$, which gives $K=0$.  Since
$\mathrm{D}c(X)^*\Lambda=2Q^\top X\Lambda=2\varrho QX\Lambda$, this shows
$d(X)=0$ if and only if $G\in\operatorname{range}(\mathrm{D}c(X)^*)$.

Finally, substituting $\mathcal A_c(X,d)=-XP^{-1}(d^\top Qd)$ with
$X^\top QX=P+c(X)$ and
$(d^\top Qd)^\top P^{-\top}=(\varrho d^\top Qd)(\varrho P^{-1})=(d^\top Qd)P^{-1}$
yields
\[
  \mathcal D_{\mathcal A_c}(X,d)
  =\mathrm{D}c(X)[\mathcal A_c(X,d)]+\mathrm{D}^2c(X)[d,d]
  =-c(X)P^{-1}(d^\top Qd)-(d^\top Qd)P^{-1}c(X).
\]
Since $\normop{d^\top Qd}\le\normF{d^\top Qd}\le\normop{Q}\normF{d}^2$ and
$\normop{X}\le R$ on $\mathcal D$, $\mathcal A_c$ is a curvature acceleration
on $\mathcal D$ with
$M_A=R\normop{P^{-1}}\normop{Q}$ and $M_D=2\normop{P^{-1}}\normop{Q}$.

\subsection{Oblique manifold}

Consider $c(X)=\diag(X^\top X)-\mathbf{1}_p$ on $\mathcal E=\R^{n\times p}$
and $\mathcal F=\R^p$, where $\mathbf{1}_p\in\R^p$ is the all-ones vector;
its zero level set is the oblique manifold (a product of $p$ unit
spheres)~\cite{absilOptimizationAlgorithmsMatrix2008a,boumalIntroductionOptimizationSmooth2023b}.
Writing $X=[x_1,\ldots,x_p]$, $U=[u_1,\ldots,u_p]$, and
$V=[v_1,\ldots,v_p]$ columnwise gives, for each $j=1,\ldots,p$ and
$\lambda\in\R^p$,
\[
  c_j(X)=\norm{x_j}^2-1,
  \qquad
  \mathrm{D}c_j(X)[V]=2x_j^\top v_j,
  \qquad
  \mathrm{D}^2c_j(X)[U,V]=2u_j^\top v_j,
\]
with adjoint $\mathrm{D}c(X)^*\lambda=2[\lambda_1x_1,\ldots,\lambda_px_p]$.

We first verify constraint regularity.  Fix $0<\delta<1$.  For every
$X\in\mathcal S_\delta$, the bound
$|\norm{x_j}^2-1|\le\norm{c(X)}\le\delta$ yields
$1-\delta\le\norm{x_j}^2\le1+\delta$ for all $j=1,\ldots,p$.  Hence
$\mathcal S_\delta$ is compact and every column $x_j$ is nonzero.  If
$\mathrm{D}c(X)^*\lambda=0$, then $\lambda_jx_j=0$ for each $j$, and hence
$\lambda=0$.  Thus LICQ holds throughout $\mathcal S_\delta$, and since $c$
is smooth on the compact set $\mathcal S_\delta$, constraint regularity
holds on $\mathcal S_\delta$ (with $L_{c,2}=0$).

Next, we derive the relative descent direction.  Since the constraint
decouples across columns, the operator $\mathrm{D}c(X)\mathrm{D}c(X)^*$
acts diagonally with entries $4\norm{x_j}^2$ ($j=1,\ldots,p$).  Hence the
 negative projected gradient
decouples columnwise as
\[
  d_j=-(\nabla f(X))_j+\frac{x_j^\top(\nabla f(X))_j}{\norm{x_j}^2}x_j
  \qquad(j=1,\ldots,p),
\]
where $(\nabla f(X))_j$ denotes the $j$th column of $\nabla f(X)$,
giving a relative descent direction on $\mathcal S_\delta$ with
$\mu_d=1$.

Finally, we derive the curvature acceleration.  For any
$d=[d_1,\ldots,d_p]\in\ker\mathrm{D}c(X)$, the minimum-norm exact curvature
acceleration $\mathcal A_c:=\mathcal A_c^{\mathrm{exact}}$
similarly decouples columnwise as
\[
  (\mathcal A_c(X,d))_j=-\frac{\norm{d_j}^2}{\norm{x_j}^2}x_j
  \qquad(j=1,\ldots,p),
\]
which solves~\eqref{eq:general-II} exactly ($M_D=0$).  Since
$\norm{x_j}^2\ge1-\delta$ on $\mathcal S_\delta$, we have
\[
  \normF{\mathcal A_c(X,d)}^2
  =\sum_{j=1}^p\frac{\norm{d_j}^4}{\norm{x_j}^2}
  \le\frac{1}{1-\delta}\sum_{j=1}^p\norm{d_j}^4
  \le\frac{1}{1-\delta}\normF{d}^4,
\]
yielding a curvature acceleration on $\mathcal S_\delta$ with
$M_A=1/\sqrt{1-\delta}$ and $M_D=0$.

\subsection{\texorpdfstring{$\ell_q$}{lq}-sphere}

Consider $c(x)=\frac1q\sum_{i=1}^n|x_i|^q-\frac1q$ ($q\ge3$) on
$\mathcal E=\R^n$ and $\mathcal F=\R$, whose zero level set is the unit
$\ell_q$-sphere~\cite{satoRiemannianOptimizationUnit2023}.  With
$g(x):=\nabla c(x)=(|x_i|^{q-2}x_i)_{i=1}^n$, direct differentiation yields,
for all $u,v\in\R^n$ and $\alpha\in\R$,
\[
  \mathrm{D}c(x)[v]=g(x)^\top v,
  \qquad
  \mathrm{D}c(x)^*\alpha=\alpha g(x),
  \qquad
  \mathrm{D}^2c(x)[u,v]=(q-1)\sum_{i=1}^n|x_i|^{q-2}u_iv_i.
\]

We first verify constraint regularity.  Fix $0<\delta<1/q$.  Every
$x\in\mathcal S_\delta$ satisfies
$1-q\delta\le\sum_{i=1}^n|x_i|^q\le1+q\delta$; consequently,
$\mathcal S_\delta$ is compact and $x\ne0$, which implies $g(x)\ne0$ and hence
LICQ throughout $\mathcal S_\delta$.  Moreover, since $q\ge3$, the scalar
map $t\mapsto|t|^{q-2}$ is locally Lipschitz on $\R$ (globally $1$-Lipschitz
for $q=3$ and continuously differentiable for $q>3$), and thus $c$ is twice
continuously differentiable with a locally Lipschitz second derivative on
$\R^n$.  By compactness of $\mathcal S_\delta$, constraint regularity holds
on $\mathcal S_\delta$.

Next, we derive the relative descent direction.  Since
$\mathrm{D}c(x)\mathrm{D}c(x)^*=\norm{g(x)}^2$, the negative
projected gradient takes the closed form
\[
  d(x)=-\nabla f(x)+\frac{g(x)^\top\nabla f(x)}{\norm{g(x)}^2}g(x),
\]
giving a relative descent direction on $\mathcal S_\delta$ with
$\mu_d=1$.

Finally, we derive the curvature acceleration.  For any
$d\in\ker\mathrm{D}c(x)=g(x)^\perp$, the minimum-norm exact curvature
acceleration $\mathcal A_c:=\mathcal A_c^{\mathrm{exact}}$
is
\[
  \mathcal A_c(x,d)
  =-\frac{(q-1)\sum_{i=1}^n|x_i|^{q-2}d_i^2}{\norm{g(x)}^2}g(x),
\]
which solves~\eqref{eq:general-II} exactly and is therefore a curvature
acceleration on $\mathcal S_\delta$ with
$M_A=M_{c,2}/\sigma_c$ and $M_D=0$.

\subsection{Special linear group}

Consider the polynomial constraint $c(X)=\det(X)-1$ on
$\mathcal E=\R^{n\times n}$ and $\mathcal F=\R$, which defines the special
linear group $\mathrm{SL}(n)$.
Fix $0<\delta<1$.  Every $X\in\mathcal S_\delta$ satisfies
$\det(X)\ge1-\delta>0$ and is therefore nonsingular.  Applying Jacobi's
formula~\cite[p.~196]{absilOptimizationAlgorithmsMatrix2008a} and $\mathrm{D}(X^{-1})[U]=-X^{-1}UX^{-1}$ gives, for all
$U,V\in\R^{n\times n}$ and $\alpha\in\R$,
\[
  \begin{aligned}
    \mathrm{D}c(X)[V]&=\det(X)\tr(X^{-1}V)=\ip{\det(X)X^{-\top}}{V},
    \quad
    \mathrm{D}c(X)^*\alpha=\alpha\det(X)X^{-\top},\\
    \mathrm{D}^2c(X)[U,V]&=\det(X)\bigl(\tr(X^{-1}U)\tr(X^{-1}V)-\tr(X^{-1}UX^{-1}V)\bigr).
  \end{aligned}
\]

We first verify constraint regularity.  Fix any $R\ge1$ and consider the
compact subset
$\mathcal D:=\mathcal S_\delta\cap\{X\in\R^{n\times n}\mid\normop{X}\le R\}$.
Since $\det(X)\ge1-\delta>0$ and $X^{-\top}\ne0$ on $\mathcal S_\delta$,
$\mathrm{D}c(X)^*\alpha=0$ implies $\alpha=0$; thus LICQ holds throughout
$\mathcal S_\delta$.  Since $c$ is a polynomial on the compact set
$\mathcal D$, constraint regularity holds on $\mathcal D$.

Next, we derive the relative descent direction.  On $\mathcal S_\delta$,
we have $\mathrm{D}c(X)\mathrm{D}c(X)^*=\det(X)^2\normF{X^{-1}}^2$, and the
 negative projected gradient is
\[
  d(X)=-\nabla f(X)+\frac{\tr(X^{-1}\nabla f(X))}{\normF{X^{-1}}^2}X^{-\top},
\]
giving a relative descent direction on $\mathcal D$ with $\mu_d=1$.

Finally, we derive the curvature acceleration.  For any
$d\in\ker\mathrm{D}c(X)$, we have $\tr(X^{-1}d)=0$, and hence
$\mathrm{D}^2c(X)[d,d]=-\det(X)\tr(X^{-1}dX^{-1}d)$.  Since
$\mathrm{D}c(X)[X]=\det(X)\tr(I_n)=n\det(X)$, the radial acceleration
\[
  \mathcal A_c(X,d)=\frac{\tr(X^{-1}dX^{-1}d)}{n}X
\]
satisfies $\mathrm{D}c(X)[\mathcal A_c(X,d)]+\mathrm{D}^2c(X)[d,d]=0$,
solving~\eqref{eq:general-II} exactly ($M_D=0$).  Since
$|\tr((X^{-1}d)^2)|\le\normF{X^{-1}d}^2\le\normop{X^{-1}}^2\normF{d}^2$,
we obtain
$\normF{\mathcal A_c(X,d)}\le\frac{\normF{X}}{n}\normop{X^{-1}}^2\normF{d}^2$;
by continuity of $X\mapsto X^{-1}$ on the compact set $\mathcal D$,
$\mathcal A_c$ is a curvature acceleration on $\mathcal D$ with
$M_A=\max_{X\in\mathcal D}\frac{\normF{X}}{n}\normop{X^{-1}}^2<\infty$ and
$M_D=0$.

\normalsize

\begingroup
\setlength{\emergencystretch}{4em}
\makeatletter
\renewcommand{\@biblabel}[1]{[#1]}
\makeatother
\bibliographystyle{spmpsci}
\bibliography{references}
\endgroup

\end{document}